\documentclass[11pt,a4paper]{article}
\usepackage[T1]{fontenc}
\usepackage{lmodern,amsmath,amssymb,amsthm,mathtools,microtype}
\usepackage[a4paper,margin=28mm]{geometry}
\usepackage[hidelinks]{hyperref}
\InputIfFileExists{glyphtounicode.tex}{}{}
\InputIfFileExists{glyphtounicode-cmr.tex}{}{}
\hypersetup{pdftitle={Non-uniqueness from the rest state for the compressible Navier--Stokes equations with classical viscosity},pdfauthor={}}
\newtheorem{theorem}{Theorem}[section]
\newtheorem{lemma}[theorem]{Lemma}
\newtheorem{proposition}[theorem]{Proposition}
\theoremstyle{definition}
\newtheorem{definition}{Definition}[section]
\theoremstyle{plain}
\numberwithin{equation}{section}
\newcommand{\T}{\mathbb T}
\newcommand{\R}{\mathbb R}
\newcommand{\Z}{\mathbb Z}
\newcommand{\F}{\mathcal F}
\newcommand{\A}{\mathcal R}
\newcommand{\Lc}{\mathcal L}
\newcommand{\av}[1]{\langle #1\rangle}
\DeclareMathOperator{\Div}{div}
\DeclareMathOperator{\tr}{tr}
\DeclareMathOperator{\dist}{dist}
\DeclareMathOperator{\supp}{supp}
\newcommand{\op}{\mathrm{op}}
\newcommand{\ct}{C_t}
\newcommand{\cx}{C_x}
\newcommand{\lt}{L_t}
\title{Non-uniqueness from the rest state for the compressible Navier--Stokes equations with classical viscosity}
\makeatletter
\renewcommand{\@fnsymbol}[1]{}
\makeatother
\author{
	\bfseries\large Xiangdi Huang\textsuperscript{a}\thanks{E-mail addresses: xdhuang@amss.ac.cn (X. Huang); zhouhuitao141@163.com (H. Zhou).}, Huitao Zhou\textsuperscript{a}\\
	\small a. Institute of Mathematics, Academy of Mathematics and Systems Science,\\
	\small Chinese Academy of Sciences, Beijing 100190, China;
}
\date{}
\begin{document}
\maketitle
\begin{abstract}
We prove non-uniqueness from the homogeneous rest state for the unforced
barotropic compressible Navier--Stokes equations with classical viscosity
on \(\mathbb{T}^d\), \(d\ge3\). The result holds for every constant shear
viscosity \(\mu>0\), every constant second viscosity coefficient \(\lambda\)
with nonnegative bulk viscosity \(\lambda+2\mu/d\ge0\), and every
pressure law \(P\in C^2((0,\infty);\mathbb{R})\).
For each finite \(T>0\) and each pair \((s,p)\) with \(0\le s<1\) and
\(1\le p<2/(1+s)\), we construct a countably infinite family of
distributional solutions on \([0,T]\) without imposing a mechanical
energy inequality. Each density \(\rho\) belongs to \(C_tC_x^1\) and
satisfies \(3/4\le\rho\le5/4\), and each momentum belongs to
\(C_tH_x^{-1}\cap L_t^pC_x^s\cap L^2_{t,x}\).
All solutions attain unit density and zero momentum strongly in
\(C_x^1\times H_x^{-1}\) at \(t=0\). On \([T/2,T]\), the
\(H_x^{-1}\) distance between distinct momenta has a positive lower
bound independent of the pair. The convex integration
construction concentrates each shear in a direction orthogonal to its
polarization and wave vector. The leading stresses from viscosity and
time differentiation annihilate this direction, so their sum admits a
divergence-free positive semidefinite majorant whose trace has arbitrarily
small space-time integral.


\end{abstract}

\section{Introduction}\label{sec:intro}

An unforced barotropic fluid of unit density and zero momentum can
remain at rest indefinitely. Do the balance laws alone select this
evolution in the presence of classical viscosity? On a torus of dimension
at least three, we construct a countably infinite family of distributional
solutions from this equilibrium (Theorem \ref{thm:main}). Their densities
stay uniformly positive and have continuous spatial gradients. Their
momenta are square integrable in space and time and tend to zero at the
initial time in a negative Sobolev norm. Since the density fixes the
pressure, the construction must recover the full vector momentum balance,
including its gradient part.

Fix an integer \(d\ge3\) and a time \(0<T<\infty\). Write \(\R\) and \(\Z\)
for the reals and the integers, \(\T=\R/(2\pi\Z)\) for the circle, and
\(Q_T=(0,T)\times\T^d\) for the space-time cylinder. We denote time by
\(t\), position by \(x=(x_1,\ldots,x_d)\), density by \(\rho\), momentum
by \(m\), and velocity by \(u=m/\rho\). The constant shear viscosity
\(\mu\), the constant second viscosity coefficient \(\lambda\), and the
pressure law \(P\) satisfy
\begin{equation}\label{eq:coefficients}
 \mu>0,\qquad \lambda\in\R,\qquad \lambda+2\mu/d\ge0,\qquad
 P\in C^2((0,\infty);\R).
\end{equation}
Thus the bulk viscosity \(\lambda+2\mu/d\) may vanish. We use
\(\partial_t\) for time differentiation and \(\partial_{x_j}\) for the
derivative along the \(j\)-th coordinate vector \(\mathbf e_j\), with
indices from \(1\) to \(d\). All gradients, divergences and Laplacians
are spatial. For a vector field \(v\) and a matrix field \(D\), set
\((\nabla v)_{ij}=\partial_{x_j}v_i\), \(\Div v=\sum_j\partial_{x_j}v_j\)
and \((\Div D)_i=\sum_j\partial_{x_j}D_{ij}\). The Laplacian
\(\Delta=\sum_j\partial_{x_j}^2\) acts componentwise. For vectors \(v,w\),
write \((v\otimes w)_{ij}=v_iw_j\), and let the dot denote their Euclidean
inner product. With the viscous operator
\(\Lc v=\mu\Delta v+(\mu+\lambda)\nabla\Div v\), the unforced periodic
Cauchy problem is
\begin{equation}\label{eq:cns}
\begin{gathered}
 \partial_t\rho+\Div m= 0,\\
 \partial_t m+\Div(m\otimes m/\rho)+\nabla P(\rho)= \Lc(m/\rho),\\
 (\rho,m)|_{t=0}= (1,0).
\end{gathered}
\end{equation}

We normalize spatial measure \(dx\) to have total mass one and write
\(\av f=\int_{\T^d}f\,dx\) for the spatial average, componentwise and at
fixed time. On \(\T\) the same brackets denote the normalized circle
average. For \(1\le q\le\infty\), \(L_x^q\) on \(\T^d\) uses the
normalized spatial measure, and \(L^q(Q_T)\) uses \(dx\,dt\).
The inhomogeneous Sobolev space \(H_x^1\) has squared norm
\(\|v\|_{L_x^2}^2+\|\nabla v\|_{L_x^2}^2\), with Euclidean length for
vectors and Frobenius norm for the gradient. Its dual is \(H_x^{-1}\).
For integers \(l\ge0\), the \(C_x^l\) norm sums the supremum norms of
spatial derivatives through order \(l\). For \(0<s<1\), \(C_x^s\)
carries the supremum norm plus the H\"older seminorm for the periodic
distance. In particular, the order-zero norm used below is the supremum
norm on continuous functions. For a spatial Banach space \(Y\),
\(C_tY=C([0,T];Y)\) carries the supremum norm and \(L_t^qY\) denotes the
Bochner space on \((0,T)\), with essential supremum for \(q=\infty\).
A colon denotes the full contraction of two matrices.

\begin{definition}\label{def:solution}
Let \(\rho\in L^\infty(Q_T)\) have positive essential infimum and let
\(m\in L^2(Q_T;\R^d)\). The pair \((\rho,m)\) is a distributional
solution of \eqref{eq:cns} with initial data \((1,0)\) if every smooth
periodic scalar test \(\varphi\) and vector test \(\zeta\) on
\([0,T]\times\T^d\), both vanishing near \(T\), satisfy
\begin{gather}
 0= \int_{Q_T}\bigl(\rho\,\partial_t\varphi+
                  m\cdot\nabla\varphi\bigr)\,dx\,dt+\av{\varphi(0)},\label{eq:mass-test}\\[0.7ex]
 0= \int_{Q_T}\biggl(m\cdot\partial_t\zeta+
    \frac{m\otimes m}{\rho}:\nabla\zeta+
    P(\rho)\Div\zeta+\frac{m}{\rho}\cdot\Lc\zeta\biggr)\,dx\,dt.\label{eq:mom-test}
\end{gather}
The momentum datum in \eqref{eq:cns} is zero, so the initial pairing
with \(\zeta(0)\) vanishes in \eqref{eq:mom-test}. No mechanical energy inequality is imposed.
\end{definition}

Lemma \ref{lem:integrability} verifies that every term in these identities
is integrable. In particular, the two derivatives in the viscous term
act on the test field. The following statement specifies the topology
in which the common initial data are attained.
\begin{theorem}\label{thm:main}
For every integer \(d\ge3\), every \(0<T<\infty\), and every choice of
coefficients and pressure law satisfying \eqref{eq:coefficients}, fix the
periodic initial state \((1,0)\). For each pair of real exponents \(s,p\) with
\begin{equation}\label{eq:indices}
                 0\le s<1,\qquad 1\le p<\frac{2}{1+s},
\end{equation}
there exists a countably infinite family of solutions of
\eqref{eq:mass-test}--\eqref{eq:mom-test}. For each positive integer \(j\),
denote its \(j\)-th member by \((\rho_j,m_j)\).
For every \(j\),
\begin{gather*}
 \rho_j\in C_t C_x^1,\\
 \tfrac34\le \rho_j(t,x)\le \tfrac54
       \quad ((t,x)\in[0,T]\times\T^d),\\
 m_j\in C_t H_x^{-1}\cap L_t^p C_x^s\cap L^2(Q_T;\R^d),\\
 \rho_j(0)= 1\ \text{in }C_x^1,\\
 m_j(0)= 0\ \text{in }H_x^{-1}.
\end{gather*}
For distinct indices \(j,k\), \(\|m_j-m_k\|_{L^2(Q_T)}>0\).
\end{theorem}

At \(s=0\), for instance, one may prescribe any \(1\le p<2\) and obtain
momenta in \(L_t^p C_x^0\). The square integrability asserted separately
in the theorem is over \(Q_T\). For the family constructed in Section \ref{sec:limit}, the
\(H_x^{-1}\) distance between any two distinct momenta stays at least
\(1/12\) throughout \([T/2,T]\). In particular,
\(\|m_j-m_k\|_{L^2(Q_T)}\ge\sqrt{T/288}\) whenever \(j\ne k\).

The closest comparison for the pure fluid is the construction of
Li, Qu, Zeng and D. Zhang \cite[Theorems 1.2--1.3 and proof of Theorem
1.2]{LQZZ}. For \(0<\alpha<1\), write
\((-\Delta)^\alpha\) for the Fourier power of the nonnegative periodic
Laplacian. They replace the shear term \(\mu\Delta u\) by
\(-\mu(-\Delta)^\alpha u\), keeping the longitudinal viscosity of
second order. In dimension at least two their construction already gives
positive \(C_tC_x^1\) densities and a continuous \(H_x^{-1}\) momentum
trace from the common state \((1,0)\). Its mixed-norm condition is
\(\alpha+s<2\alpha/p\) for \(0\le s<1\) and \(1\le p\le2\).
Their approximation theorem also gives fractional Sobolev regularity of
the momentum in time with values in \(C_x^0\), hence membership in
\(L_t^2C_x^0\). Substituting \(\alpha=1\) into their exponent inequality gives
precisely \eqref{eq:indices}, but their frequency choice requires
\(0<20\varepsilon\le1-\alpha\) for an auxiliary exponent
\(\varepsilon\) \cite[(2.4)]{LQZZ}. Our construction
treats the classical shear operator by concentrating in a third direction,
normal to both the shear and its wave vector. In this direction one can
vary the amplitude of a positive tensor without changing its divergence.
The tensor can then dominate both leading error terms at small integrated
trace cost.

The choice of weak formulation is essential already for the pressure
law \(P(\rho)=\rho^2\). In this case the relative internal energy at
density one is \((\rho-1)^2\). Conservation of mass and the usual
mechanical energy inequality would give, for almost every \(t\),
\[
 \int_{\T^d}\biggl(\frac{|m(t,x)|^2}{2\rho(t,x)}
                      +(\rho(t,x)-1)^2\biggr)\,dx\le 0
\]
from the data in \eqref{eq:cns}, forcing the fluid to stay at rest.
For polytropic pressure, global finite-energy existence is known on
smooth bounded three-dimensional domains for adiabatic exponent greater
than \(3/2\) \cite{FNP}. On the three-torus, Hong, Peng and Zhu obtain
renormalized finite-energy solutions for exponents greater than \(4/3\)
\cite[Theorem 1.2]{HPZ}. The periodic theory also includes classes of
nonmonotone pressures \cite{BJ}. Germain gives weak--strong comparison
criteria for periodic polytropic flows \cite{Ger}. In the finite-energy
theory the relative-energy inequality gives weak--strong uniqueness under
the pressure and regularity hypotheses of \cite{FJN}. Such comparison
principles also hold for certain nonmonotone perturbations of power laws
\cite{FeiRel} and for dissipative measure-valued solutions \cite{FGSW}.
Sufficient regularity conditions for equality in the energy balance
are given in \cite{NNT,YWY,Yu}.

There are also uniqueness theories in which the regularity of the
velocity plays a decisive role. Small perturbations of a stable
equilibrium yield global strong solutions in critical spaces in the
whole space \cite{CD,Dan} and on smooth bounded domains \cite{DanTol}.
Lagrangian coordinates give local well-posedness for critical data away
from vacuum \cite{DanLag} and stability in classes allowing jumps in
density and pressure \cite{Hoff}. In three dimensions, regular
compatible data of small energy can generate global classical solutions
even with vacuum and large oscillations \cite{HLX}. In two dimensions,
Pescatore and Violini prove uniqueness in their energy-equality class on
the torus. Both velocities have divergence locally integrable in time
with values in \(L_x^\infty\), and one solution satisfies the stronger
bounds in \cite[(1.12), Theorem 1.2]{PV}. Vacuum itself can affect
uniqueness in a different way. In the one-dimensional cavity problem of
Hoff and Serre \cite{HS}, positive-density approximations converge to a weak solution distinct
from the physical evolution of the cavity. In Theorem \ref{thm:main} both the
initial and the evolving densities have a uniform positive lower bound.

Removing viscous stress changes even the role of admissibility. For the
isentropic Euler equations, bounded admissible flows can branch from
suitably chosen data \cite{Chiodaroli,DLSadm}. For multidimensional
Riemann problems, results for shock data
\cite{CDK,CKtwo,MKshock} include examples with energy equality
\cite{KMenergy}. For the planar Riemann problem, suppose the pressure
\(P\) is continuous and convex on \([0,\infty)\), with \(P(0)=0\),
and \(P\in C^1((0,\infty))\) with \(P'>0\) on \((0,\infty)\).
A self-similar pure rarefaction whose density stays bounded away from zero
is then unique among bounded admissible weak solutions with the same Riemann
data and the prescribed mass, momentum and energy boundary fluxes on the
transversely periodic strip \cite[Theorem 2.1]{FKrare}.
Compression of smooth initial data
can likewise lead to non-unique admissible continuations \cite{CKMS}.
For dense sets of data, examples range from solutions with energy
bounded by its initial value \cite{CVY} to solutions satisfying a
local energy inequality on a short interval \cite{CFwild} or on every
prescribed finite interval for the same choice of data \cite{BMwild}.
On the three-torus, for smooth pressure and any prescribed smooth
positive initial density, Giri and Kwon
choose an initial momentum admitting several continuous entropy
solutions \cite{GK}. The inviscid comparison
closest to our choice of data is due to Mao and Qu \cite[Theorem 1.2]{MQrest}.
With reference density one and smooth pressure of positive derivative on
\([1/2,3/2]\), they construct three-dimensional H\"older flows that
leave the homogeneous rest state and return to it in finite time.

Another route to non-uniqueness at classical viscosity occurs when a
second field contributes to the momentum flux. For the three-dimensional
compressible Oldroyd system, H. Li, Qu, Zeng and M. Zhang start with
unit density, zero momentum and identity deformation. The evolving
deformation contributes a quadratic stress with the opposite sign to
the momentum square \cite[(1.3), (3.30) and \S5.3]{LQZM}. For hypo-dissipative
compressible magnetohydrodynamics, Li and Qu construct branches from
zero momentum in the presence of a nonzero constant initial magnetic
field \cite{LQMHD}.
In \eqref{eq:cns} the convective flux \(m\otimes m/\rho\) alone must
supply the prescribed quadratic stress. Its quadratic form on
\(\xi\in\R^d\) is \((m\cdot\xi)^2/\rho\ge0\).

A further constraint comes from the longitudinal momentum balance.
At \(\rho\equiv1\) the mass equation enforces \(\Div m=0\) and the
pressure is constant. Taking the divergence of the momentum equation
then gives \(\Div\Div(m\otimes m)=0\) in distributions
(Lemma \ref{lem:constant-density}). For incompressible flow, the
pressure supplies precisely the gradient needed to enforce the
divergence constraint. For the variable-density incompressible system,
X. Li constructs solutions that coincide with rest outside a prescribed
space-time cylinder \cite[Corollary 1.1]{XLi}. Their pressure is an
independent unknown and their velocity is divergence free.
At \(s=0\) the spatial supremum norm provides a point of comparison.
Cheskidov and Luo obtain incompressible non-uniqueness in \(L_t^pL_x^\infty\),
\(1\le p<2\), on tori of dimension at least two for a reference solution
with a regular time interval \cite[Theorems 1.6 and 1.8]{CL}. In
\(\R^3\), Miao, Nie and Ye obtain non-uniqueness in the same mixed
space for every reference solution in that class \cite{MNYMixed}.
On the two-torus non-uniqueness also holds for velocities continuous in
time with values in \(L_x^q\), \(1\le q<2\) \cite{CL2}.

The incompressible examples distinguish control of kinetic energy from
an energy inequality. Buckmaster and Vicol prescribed the kinetic
energy of weak Navier--Stokes flows on the three-torus \cite{BV}.
On \(\T^3\) one can glue two mean-zero smooth flows with a
singular set of times of Hausdorff dimension less than one \cite{BCV}, or obtain multiple flows continuous
in spatial \(L^2\) from arbitrary divergence-free \(L^2\) data
\cite{CZZ}. Common-data solutions with different prescribed energy
profiles also exist in the whole space \cite{MNY}. With weak fractional
dissipation there is non-uniqueness even for Leray solutions
\cite{CDR,DeRosa}. At classical viscosity, Albritton, Bru\'e and
Colombo construct distinct Leray--Hopf solutions from zero with the
same body force in the whole space \cite{ABC} and in bounded domains
\cite{ABCG}. For the unforced equation on \(\R^3\), Hou, Wang and Yang
obtain Leray--Hopf non-uniqueness from a common singular initial velocity
\cite[Theorem 1]{HWY}. Here the data are smooth, the force vanishes
and the solution class is specified by Definition \ref{def:solution}.

Our proof uses convex integration in the full momentum equation. Early
examples of incompressible Euler flows with compact time support are due
to Scheffer \cite{Scheffer} and Shnirelman \cite{Shnirelman}. The
differential-inclusion formulation of De Lellis and Sz\'ekelyhidi
\cite{EulerDI} treats oscillations in the velocity as a means of
realizing a stress. This viewpoint also yields continuous flows with
prescribed energy \cite{EulerCont} and H\"older flows of compact time
support \cite{Isett}. For a barotropic fluid the pressure is already
fixed at every stage once the density has been chosen. We therefore
keep the entire error in the momentum equation as the divergence of a
positive definite symmetric tensor.

For a matrix \(D\), let \(D^{\mathsf T}\), \(\tr D\) and \(\|D\|_{\op}\)
denote its transpose, trace and operator norm, respectively. Write
\(I\) for the identity and \(D\succeq0\) for positive semidefiniteness
when \(D\) is symmetric. Unless the Sobolev norm is specified, integral
and supremum norms of matrix fields use the operator norm. We use
vertical bars for Euclidean length or Frobenius norm. For a smooth
positive density \(r\), a smooth momentum \(m\), and a smooth vector
field \(v\), define the viscous stress \(V\) and the momentum residual
\(\F\) by
\begin{equation}\label{eq:operator}
\begin{gathered}
 V(v)= \mu(\nabla v+(\nabla v)^{\mathsf T})+\lambda(\Div v)I,\\
 \Div V(v)= \Lc v,\\
 \F(r,m)= \partial_t m+\Div(m\otimes m/r)+\nabla P(r)-\Div V(m/r).
\end{gathered}
\end{equation}
\begin{definition}\label{def:relaxed}
A relaxed triple consists of a smooth positive density \(r\), a smooth
momentum \(m\), and a strictly positive definite symmetric \(C^2\)
tensor \(S\), all periodic in space on \([0,T]\times\T^d\), such that
\begin{equation}\label{eq:relaxed}
 \partial_t r+\Div m=0,\qquad \F(r,m)=-\Div S.
\end{equation}
\end{definition}

For a positive semidefinite symmetric tensor field \(S\), denote its
integrated trace by \(\mathcal M(S)\). For a general tensor field \(E\),
write \(X=L_t^1C_x^0\) for the space with integrable spatial supremum.
\begin{equation}\label{in:stress-norms}
 \mathcal M(S)=\int_0^T\av{\tr S}\,dt,\qquad
 \|E\|_X=\int_0^T\max_x\|E(t,x)\|_{\op}\,dt.
\end{equation}

A prime on a triple denotes the next iterate, and a prime on a scalar
function of one variable denotes its derivative. Superscripts \((n)\)
with integers \(n\ge0\) count iterates from the seed at level zero, and
subscripts \(j\) on iterates label solution branches. A norm with just
an exponent as subscript uses the domain of its argument, spatial at a
fixed time. Extrema of a density with no domain indicated are taken on
the closed space-time cylinder. We write \(C_c^\infty\) for smooth
functions with compact support and \(\nabla^2 f\) for the Hessian of
a scalar field \(f\). The letter \(C\) denotes a positive constant
whose value may change. Subscripts indicate dependence on the parameters
shown. In a single perturbation the input triple, its chosen finite
decomposition, the cutoff functions, pulse centers and parameters of the problem
are held fixed as the frequency increases.

For a smooth periodic vector field \(f\), let \(v\) be the mean-zero
periodic solution of \(\Delta v=f-\av f\). For \(e\in\Z^d\setminus\{0\}\)
and \(\gamma\in\R^d\), define the symmetric tensors
\begin{equation}\label{eq:symmetric-maps}
\begin{gathered}
 \A f= \nabla v+(\nabla v)^{\mathsf T}-(\Div v)I,\\
 D_e(\gamma)= \frac{\gamma\otimes e+e\otimes\gamma}{|e|^2}
              -\frac{(\gamma\cdot e)e\otimes e}{|e|^4}.
\end{gathered}
\end{equation}
The second map acts pointwise on vector fields. The identities
\(\Div\A f=f-\av f\) and \(D_e(\gamma)e=\gamma\) give symmetric
primitives for the row divergence. Their bounds are proved in
Lemma \ref{lem:primitive}.

To reduce a stress \(S\), fix a tolerance \(\delta>0\).
Lemma \ref{lem:rank} approximates \(S\), within \(\delta\) in supremum
norm, by a finite sum of rank-one tensors. For the ordered summands let \(d_i\) denote the
smooth amplitudes and \(k_i\) the unit vectors parallel to integer
directions. Set \(B_i=d_i^2 k_i\otimes k_i\) and \(B=\sum_i B_i\). An exact
three-dimensional decomposition on compact subsets of the positive
definite cone is given in \cite[Lemma 2.4]{DS}. Here the difference
\(B-S\) enters the new stress undifferentiated, so a uniform
approximation suffices. For each \(i\) we choose nonzero integer vectors
\(e_i,b_i\) such that \(k_i,e_i,b_i\) are pairwise orthogonal. A shear
parallel to \(k_i\) oscillates along \(e_i\) at integer frequency \(N\). Its nonnegative spatial envelope \(\phi_i\) varies only along \(b_i\).
Spatial concentration has been used for viscous flows
\cite{BVSurvey,BV}, for intermittent Euler flows \cite{NovackVicol}
and for transport by Sobolev fields \cite{MSTransport}. Here the choice
of the concentration direction also determines the divergence of the
tensor used to restore positivity.

Indeed, let \(g_i\) be the time pulse of the \(i\)-th shear, let \(A\)
denote its amplitude scale, \(M\) the number of time cells and spatial
repetitions, and \(R\) the inverse width of the envelope in one spatial
period. The \(H_x^{-1}\) estimate for the fast momentum increment
contains the factor \(A/N\) by \eqref{pr:negative}. In the viscous part
of \eqref{st:leading}, the coefficient of \(\phi_i F_i L_i\) is
\(\mu N|e_i|^2 g_i a_i/r'\). Its \(L_t^1L_x^\infty\) norm is at most
\(CN/A\), since \(a_i/r'\) is uniformly bounded and
\(\|g_i\|_{L_t^1}\le C/A\) by Lemmas \ref{lem:mass} and \ref{lem:profiles}.
The bound for the full viscous carrier in \(X=L_t^1C_x^0\) is
\(CR^{1/2}N/A\), using \(\|\phi_i\|_\infty\le CR^{1/2}\).
Changing the pulse width alone cannot make both \(A/N\) and \(N/A\) small. The symmetric
tensor \(J_i\) formed by the leading time derivative and viscous terms
annihilates \(b_i\) (see \eqref{st:leading}). Moreover,
\eqref{eq:plane} bounds \(\|J_i\|_{\op}\) by
\(C\phi_i(|g_i'|/N+N|g_i|)\). With \(\Pi_i\) the orthogonal projection
onto \(b_i^\perp\), we can thus choose a smooth positive function \(q_i\)
of time such that \(q_i\phi_i\Pi_i-J_i\succeq0\).
Since \(\nabla\phi_i\) is parallel to \(b_i\),
\[
  \Div(q_i\phi_i\Pi_i)=0,\qquad
  \mathcal M(q_i\phi_i\Pi_i)=(d-1)\av{\phi_i}\int_0^T q_i(t)\,dt.
\]
The majorant leaves the momentum balance intact. Its trace involves
\(\av{\phi_i}\le C R^{-1/2}\), whereas the flux produced by the shear
involves \(\av{\phi_i^2}=1\). The time integral of \(q_i\) is at most
\(C(MA/N+N/A+N^{-1})\). Choosing a small exponent \(a>0\) and taking
\(A=N^{1-a}\), \(M=\lfloor N^a\rfloor\), \(R=\lfloor N^{4a}\rfloor\)
makes the integrated trace at most \(C N^{-a}\)
by \eqref{st:trace-cover}, where $\lfloor y\rfloor$ denotes the greatest integer less than or equal to $ y$. The mixed-norm estimate of
Lemma \ref{lem:increments} then contains the power
\(N^{s+2a-(1-a)(2/p-1)}\). At \(a=0\) the exponent is \(s+1-2/p<0\),
which permits the choice of \(a>0\) in \eqref{eq:choose}.

It remains to recover the full flux while preserving mass. Pulses for
different directions have disjoint time supports. After the fast spatial
oscillations in the flux have been removed (Lemma \ref{lem:flux}), the
\(i\)-th shear contributes \(g_i^2 B_i\). The factor \(g_i^2\) has
average one in each time cell. Primitives of time profiles with their means
removed occur in intermittent transport constructions
\cite{CLTransport,CLExtreme}. Set \(H_i(t)=\int_0^t(g_i(t')^2-1)\,dt'\). The slow momentum correction
\(z=-\sum_i H_i\Div B_i\) has time derivative
\(-\sum_i(g_i^2-1)\Div B_i-\sum_iH_i\,\partial_t\Div B_i\).
The first term cancels the difference between the divergences of
\(\sum_i g_i^2 B_i\) and \(B\). The second is the divergence
of a small tensor since \(\max_t|H_i(t)|\le2T/M\) and the \(B_i\) are
fixed. The correction \(z\) need not be divergence free. Following
\cite[(3.34) and (3.41)]{LQZZ}, the accompanying
density correction is the negative time primitive of \(\Div z\).
This preserves the mass equation and both initial values at every step
(Lemmas \ref{lem:mass} and \ref{lem:flux}).

Given a tolerance \(\epsilon>0\), Proposition \ref{prop:step} reduces the
new integrated trace below \(\epsilon\) with a momentum increment of
\(L^2(Q_T)\) norm at most \((\|r\|_\infty\mathcal M(S))^{1/2}+\epsilon\).
Choosing the successive tolerances with summable square roots gives
strong convergence of the momenta in
\(L^2(Q_T)\). The uniform positive lower bound and uniform convergence
of the densities then give strong \(L^1(Q_T)\) convergence of the
convective flux. Section \ref{sec:step} proves the stress reduction,
convergence and separation estimates. Section \ref{sec:limit} applies
them to distinct multiples of a smooth shear path issuing from rest.
Appendix \ref{sec:tools} proves the auxiliary tensor estimates and the
properties of the distributional formulation used above.

\section{Stress reduction and convergence}\label{sec:step}
The momentum square must replace the current stress even as the density
and momentum increments tend to zero in the prescribed trace and mixed norms. The following estimate
keeps track of the \(L^2\) cost of this replacement.
\begin{proposition}\label{prop:step}
Fix \(d\ge3\), \(0<T<\infty\), coefficients satisfying
\eqref{eq:coefficients}, and exponents satisfying \eqref{eq:indices}.
Let \((r,m,S)\)
be a relaxed triple in the sense of \eqref{eq:relaxed}. For every
\(\epsilon>0\) there is a relaxed triple \((r',m',S')\) with
\((r',m')(0)=(r,m)(0)\) and
\begin{gather}
 \|r'-r\|_{\ct\cx^1}+\|m'-m\|_{\ct H_x^{-1}}
              +\|m'-m\|_{\lt^p\cx^s}< \epsilon,\label{eq:small-inc}\\[0.7ex]
 \mathcal M(S')< \epsilon,\label{eq:small-stress}\\[0.7ex]
 \|m'-m\|_{L^2(Q_T)}\le \bigl(\|r\|_\infty\mathcal M(S)\bigr)^{1/2}+\epsilon.\label{eq:l2-inc}
\end{gather}
\end{proposition}
For the \hyperlink{proof:step}{proof}, see the end of Section \ref{sec:momentum-residual}.
\subsection{Oscillatory perturbations}

To prove Proposition \ref{prop:step}, fix a relaxed triple \((r,m,S)\)
as in Definition \ref{def:relaxed} and exponents \(p,s\) satisfying
\eqref{eq:indices}. Given \(\delta>0\), take the finite rank-one approximation
of Lemma \ref{lem:rank} and enumerate its summands by consecutive positive
integers \(i\). For each \(i\), let \(d_i,k_i,B_i\) be the amplitude, unit
direction and tensor in \eqref{pr:rank}, and let \(e_i,b_i\) be nonzero
integer vectors such that \(k_i,e_i,b_i\) are pairwise orthogonal. Thus
\(B=\sum_i B_i\), with all sums over shear directions taken over this
finite family. Let \(N\) be a positive integer carrier frequency.
In taking \(N\to\infty\) we keep the decomposition fixed.
Constants may depend on the input triple, the decomposition, the fixed
pulse centers and cutoff functions, and \(d,T,P,\mu,\lambda,p,s\),
and are independent of \(N\).

Condition \eqref{eq:indices} gives \(2/p-1-s>0\). Take
\(0<a<\min\{1/10,(2/p-1-s)/(1+2/p)\}\). Then \(10a<1\) and
\begin{equation}\label{eq:choose}
\begin{gathered}
 \begin{aligned}
  s+2a-(1-a)(2/p-1) &= -(2/p-1-s)+a(1+2/p)\\
  &< -(2/p-1-s)+(2/p-1-s)\\
  &= 0,
 \end{aligned}\\[0.7ex]
 10a< 1.
\end{gathered}
\end{equation}
For each sufficiently large \(N\), take
\begin{equation}\label{eq:scales}
   A=N^{1-a},\qquad R=\lfloor N^{4a}\rfloor,\qquad M=\lfloor N^a\rfloor.
\end{equation}
Since \(y/2\le\lfloor y\rfloor\le y\) for every \(y\ge2\),
\eqref{eq:scales} gives \(N^{4a}/2\le R\le N^{4a}\) and
\(N^a/2\le M\le N^a\) for all sufficiently large \(N\).
Fix a nonnegative, nonzero \(\chi\in C_c^\infty((-1,1))\).
Choose the positive normalization constant \(c\), the \(2\pi\)-periodic
envelope \(\phi_R\), and the function \(G_R\) on \(\R\) by
\begin{equation}\label{pr:bump}
\begin{gathered}
 c= \left(\frac{2\pi}{\int_\R\chi(y)^2\,dy}\right)^{1/2},\\
 \phi_R(y)= cR^{1/2}\chi(Ry)\quad(-\pi\le y\le\pi),\\
 G_R(y)= \int_0^y(\phi_R(\theta)^2-1)\,d\theta.
\end{gathered}
\end{equation}
Define the corresponding spatial factors \(\phi_i,\psi_i,F_i\)
on \(\T^d\) by
\begin{equation}\label{pr:fixed-space}
 \phi_i(x)=\phi_R(Mb_i\cdot x),\qquad
 \psi_i(x)=\sqrt2\cos(Ne_i\cdot x),\qquad
 F_i(x)=\sqrt2\sin(Ne_i\cdot x).
\end{equation}
Partition \([0,T]\) into \(M\) cells of length \(\ell=T/M\). Once and
for all choose distinct centers \(\tau_i\in(0,1)\) and a pulse shape
\(h\in C_c^\infty((-1,1))\) with \(\int_\R h(y)^2\,dy=1\).
In a cell with left endpoint \(t_0\), let \(\tau=(t-t_0)/\ell\) be the
normalized time. Define the pulse \(g_i\) on each cell and the primitive
\(H_i\) of \(g_i^2-1\) on \([0,T]\) by
\begin{equation}\label{pr:fixed-time}
 g_i(t)=A h(A^2(\tau-\tau_i)),\qquad
 H_i(t)=\int_0^t\bigl(g_i(t')^2-1\bigr)\,dt'.
\end{equation}

The perturbation uses the first spatial moment to control the trace of
a positive stress and the second moment to recover the prescribed flux.
In time it uses the primitive of the squared pulse on each cell.

\begin{lemma}\label{lem:profiles}
For the scales \eqref{eq:scales} and the profiles
\eqref{pr:fixed-space}--\eqref{pr:fixed-time}, the following bounds hold
for all sufficiently large \(N\) and every \(i\).
\[
 \av{\phi_i^2}=1,\quad 0\le\av{\phi_i}\le C R^{-1/2},\quad
 \|\phi_R\|_\infty\le C R^{1/2},\quad
 \|\phi_R'\|_\infty\le C R^{3/2}.
\]
The primitive \(G_R\) is \(2\pi\)-periodic and \(\|G_R\|_\infty\le4\pi\).
The smooth pulses \(g_i\) have disjoint supports for distinct indices,
and each has squared integral \(\ell\) in every cell. For \(1\le q\le\infty\),
with \(1/\infty=0\), one has
\[
 \|g_i\|_{L_t^q}\le C A^{1-2/q},\qquad
 \|g_i'\|_{L_t^1}\le C M A,\qquad
 \|H_i\|_\infty\le 2T/M.
\]
Both \(g_i\) and \(H_i\) vanish at all cell endpoints.
\end{lemma}

\begin{proof}
For \(R\ge1\) as in \eqref{eq:scales}, \eqref{pr:bump} gives
\(\phi_R(y)=0\) for \(R^{-1}\le|y|\le\pi\). A change of variables,
the chain rule, and the Cauchy--Schwarz inequality then give
\begin{equation}\label{eq:profile}
\begin{gathered}
 \begin{aligned}
  \av{\phi_R^2} &= \frac{c^2R}{2\pi}\int_{-\pi}^{\pi}\chi(Ry)^2\,dy\\
  &= \frac{c^2}{2\pi}\int_{-\pi R}^{\pi R}\chi(y)^2\,dy\\
  &= \frac{c^2}{2\pi}\int_\R\chi(y)^2\,dy\\
  &= 1,
 \end{aligned}\\[0.7ex]
 \begin{aligned}
  0 &\le \av{\phi_R}\\
  &= \frac{cR^{1/2}}{2\pi}\int_{-\pi}^{\pi}\chi(Ry)\,dy\\
  &= \frac{c}{2\pi R^{1/2}}\int_{-1}^{1}\chi(y)\,dy\\
  &\le \frac{c}{2\pi R^{1/2}}
         \left(2\int_{-1}^{1}\chi(y)^2\,dy\right)^{1/2}\\
  &= \frac{1}{\sqrt{\pi R}},
 \end{aligned}\\[0.7ex]
 \|\phi_R\|_\infty= cR^{1/2}\sup_{|y|\le\pi}|\chi(Ry)|= cR^{1/2}\|\chi\|_\infty\le CR^{1/2},\\
 \|\phi_R'\|_\infty= cR^{1/2}\sup_{|y|\le\pi}|R\chi'(Ry)|= cR^{3/2}\|\chi'\|_\infty\le CR^{3/2}.
\end{gathered}
\end{equation}
By \eqref{pr:bump}, periodicity of \(\phi_R\), and \eqref{eq:profile},
\begin{align*}
 G_R(y+2\pi)-G_R(y) &= \int_y^{y+2\pi}\bigl(\phi_R(\theta)^2-1\bigr)\,d\theta\\
 &= \int_{-\pi}^{\pi}\phi_R(\theta)^2\,d\theta-2\pi\\
 &= 2\pi\bigl(\av{\phi_R^2}-1\bigr)\\
 &= 0.
\end{align*}
Consequently,
\begin{equation}\label{pr:envprimitive}
\begin{aligned}
 \|G_R\|_\infty &= \sup_{0\le y\le2\pi}
    \left|\int_0^y\bigl(\phi_R(\theta)^2-1\bigr)\,d\theta\right|\\
 &\le \int_0^{2\pi}|\phi_R(\theta)^2-1|\,d\theta\\
 &\le \int_0^{2\pi}\bigl(\phi_R(\theta)^2+1\bigr)\,d\theta\\
 &= 2\pi\bigl(\av{\phi_R^2}+1\bigr)\\
 &= 4\pi.
\end{aligned}
\end{equation}

By Lemma \ref{lem:rank} and \eqref{eq:scales},
\(Mb_i\in\Z^d\setminus\{0\}\). Using \eqref{pr:fixed-space},
translation invariance on \(\T^d\), and Fubini's theorem, we obtain
for \(q=1,2\)
\begin{align*}
 \av{\phi_i^q} &= \frac{1}{2\pi}\int_{-\pi}^{\pi}\int_{\T^d}\phi_i(x)^q\,dx\,dy\\
 &= \frac{1}{2\pi}\int_{-\pi}^{\pi}\int_{\T^d}
    \phi_i\biggl(x+\frac{yb_i}{M|b_i|^2}\biggr)^q\,dx\,dy\\
 &= \int_{\T^d}\frac{1}{2\pi}\int_{-\pi}^{\pi}
    \phi_R(Mb_i\cdot x+y)^q\,dy\,dx\\
 &= \int_{\T^d}\frac{1}{2\pi}\int_{Mb_i\cdot x-\pi}^{Mb_i\cdot x+\pi}
    \phi_R(\theta)^q\,d\theta\,dx\\
 &= \int_{\T^d}\av{\phi_R^q}\,dx\\
 &= \av{\phi_R^q}.
\end{align*}
Combining the two cases with \eqref{eq:profile} yields
\begin{equation}\label{pr:pulled-means}
\begin{gathered}
 \|\phi_i\|_2^2= \av{\phi_i^2}= \av{\phi_R^2}= 1,\\
 0\le \av{\phi_i}= \av{\phi_R}\le \frac{1}{\sqrt{\pi R}}\le CR^{-1/2}.
\end{gathered}
\end{equation}

By \eqref{eq:choose} and \eqref{eq:scales},
\(A^{-2}=N^{-2(1-a)}\to0\). For the finitely many distinct centers
\(\tau_i\in(0,1)\), this gives, for all sufficiently large \(N\),
\begin{equation}\label{pr:pulse-spacing}
\begin{gathered}
 0< \tau_i-A^{-2}< \tau_i+A^{-2}< 1,\\
 (\tau_j-A^{-2})-(\tau_i+A^{-2})= \tau_j-\tau_i-2A^{-2}> 0\qquad(\tau_i<\tau_j).
\end{gathered}
\end{equation}
Using \eqref{pr:fixed-time} and \eqref{pr:pulse-spacing} on each cell,
we obtain
\begin{gather*}
 \begin{aligned}
  \supp g_i\cap[t_0,t_0+\ell] &\subset \{t\in[t_0,t_0+\ell]:|A^2(\tau-\tau_i)|\le1\}\\
  &= [t_0+\ell(\tau_i-A^{-2}),\,t_0+\ell(\tau_i+A^{-2})]\\
  &\subset (t_0,t_0+\ell),
 \end{aligned}\\[0.7ex]
 \begin{aligned}
  \supp g_i\cap\supp g_j\cap[t_0,t_0+\ell] &\subset \{t\in[t_0,t_0+\ell]:\tau_j-A^{-2}\le\tau\le\tau_i+A^{-2}\}\\
  &= \varnothing\qquad(\tau_i<\tau_j).
 \end{aligned}
\end{gather*}
Thus the pulses are smooth, have pairwise disjoint supports, and satisfy
\begin{align*}
 g_i(t_0)=Ah(-A^2\tau_i)=0,\qquad
 g_i(t_0+\ell)=Ah(A^2(1-\tau_i))=0.
\end{align*}

For \(1\le q<\infty\), substituting \(y=A^2(\tau-\tau_i)\) in
\eqref{pr:fixed-time} and using \eqref{pr:pulse-spacing}, we obtain
\begin{gather*}
 \begin{aligned}
  \int_{t_0}^{t_0+\ell}|g_i(t)|^q\,dt &= \ell A^q\int_0^1|h(A^2(\tau-\tau_i))|^q\,d\tau\\
  &= \ell A^{q-2}\int_{-A^2\tau_i}^{A^2(1-\tau_i)}|h(y)|^q\,dy\\
  &= \ell A^{q-2}\int_\R|h(y)|^q\,dy,
 \end{aligned}\\[0.7ex]
 \begin{aligned}
  \int_{t_0}^{t_0+\ell}|g_i'(t)|\,dt &= \ell\int_0^1\biggl|Ah'(A^2(\tau-\tau_i))
                   \frac{A^2}{\ell}\biggr|\,d\tau\\
  &= A\int_{-A^2\tau_i}^{A^2(1-\tau_i)}|h'(y)|\,dy\\
  &= A\int_\R|h'(y)|\,dy.
 \end{aligned}
\end{gather*}
Summing over the \(M\) cells and using \(M\ell=T\), we deduce
\begin{equation}\label{eq:pulses}
\begin{gathered}
 \begin{aligned}
  \|g_i\|_{L_t^q} &= \left(M\int_{t_0}^{t_0+\ell}|g_i(t)|^q\,dt\right)^{1/q}\\
  &= T^{1/q}A^{1-2/q}\|h\|_{L^q(\R)}\\
  &\le (2T)^{1/q}\|h\|_\infty A^{1-2/q}\\
  &\le \max\{1,2T\}\|h\|_\infty A^{1-2/q}\\
  &\le CA^{1-2/q},
 \end{aligned}\\[0.7ex]
 \|g_i\|_{L_t^\infty}= A\sup_{0\le\tau\le1}|h(A^2(\tau-\tau_i))|= A\|h\|_\infty\le CA,\\
 \|g_i'\|_{L_t^1}= M\int_{t_0}^{t_0+\ell}|g_i'(t)|\,dt= MA\int_\R|h'(y)|\,dy\le CMA.
\end{gathered}
\end{equation}
Taking \(q=2\) in \eqref{eq:pulses} and using \(\int_\R h^2=1\), we get
\begin{align}\label{pr:cell-mass}
 \int_{t_0}^{t_0+\ell}g_i(t)^2\,dt
 =\frac{1}{M}\|g_i\|_{L_t^2}^2
 =\frac{T}{M}\int_\R h(y)^2\,dy=\ell.
\end{align}

Finally, for \(t=t_0+\ell\tau\), splitting the integral in
\eqref{pr:fixed-time} at the cell endpoints and using
\eqref{pr:cell-mass} and \eqref{pr:pulse-spacing}, we obtain
\begin{align*}
 H_i(t) &= \sum_{j=0}^{t_0/\ell-1}
    \int_{j\ell}^{(j+1)\ell}\bigl(g_i(t')^2-1\bigr)\,dt'
    +\int_{t_0}^{t}\bigl(g_i(t')^2-1\bigr)\,dt'\\
 &= \sum_{j=0}^{t_0/\ell-1}(\ell-\ell)
    +\ell A^2\int_0^\tau h(A^2(\theta-\tau_i))^2\,d\theta-\ell\tau\\
 &= \ell\int_{-A^2\tau_i}^{A^2(\tau-\tau_i)}h(y)^2\,dy-\ell\tau\\
 &= \ell\left(\int_{-\infty}^{A^2(\tau-\tau_i)}h(y)^2\,dy-\tau\right).
\end{align*}
Evaluating at \(\tau=0,1\) and taking the supremum over \(0\le\tau\le1\),
we conclude that
\begin{equation}\label{pr:clock}
\begin{gathered}
 H_i(t_0)= \ell\int_{-\infty}^{-A^2\tau_i}h(y)^2\,dy= 0,\\
 H_i(t_0+\ell)= \ell\left(\int_{-\infty}^{A^2(1-\tau_i)}h(y)^2\,dy-1\right)= \ell\left(\int_\R h(y)^2\,dy-1\right)= 0,\\[0.7ex]
 \begin{aligned}
  \|H_i\|_\infty &= \ell\sup_{0\le\tau\le1}
     \left|\int_{-\infty}^{A^2(\tau-\tau_i)}h(y)^2\,dy-\tau\right|\\
  &\le \ell\left(\int_\R h(y)^2\,dy+1\right)\\
  &= 2\ell\\
  &= \frac{2T}{M}.
 \end{aligned}
\end{gathered}
\end{equation}
\end{proof}

The factor \(g_i^2-1\) in the quadratic flux requires a correction
to the full momentum, including its longitudinal component. We use the
time primitive for momentum and the corresponding density correction of
\cite[(3.34) and (3.41)]{LQZZ}. With the slow stress
\(B_i\) fixed, define the momentum increment \(z\), the corrected density
\(r'\), and, once \(r'>0\), the amplitudes \(a_i\) by
\begin{equation}\label{eq:z}
\begin{gathered}
 z(t,x)= -\sum_i H_i(t)\Div B_i(t,x),\\
 r'(t,x)= r(t,x)-\int_0^t\Div z(t',x)\,dt',\\
 a_i(t,x)= \sqrt{r'(t,x)}\,d_i(t,x).
\end{gathered}
\end{equation}

Use the constant matrices
\begin{equation}\label{pr:fixed-matrices}
 K_i=\frac{k_i\otimes e_i-e_i\otimes k_i}{|e_i|^2},\qquad
 L_i=\frac{k_i\otimes e_i+e_i\otimes k_i}{|e_i|^2}.
\end{equation}

Whenever \(r'>0\), define the oscillatory momentum increment \(w_i\)
and the corrected momentum \(m'\) by
\begin{equation}\label{pr:fixed-momentum}
 w_i=\frac{g_i}{N}\Div(a_i\phi_i F_iK_i),\qquad
 m'=m+z+\sum_iw_i.
\end{equation}
The carrier and amplitude terms of \(w_i\) will be denoted by
\(v_i=g_i a_i\phi_i\psi_i k_i\) and
\(c_i=(g_i/N)\phi_i F_i K_i\nabla a_i\), respectively.
The density correction in \eqref{eq:z} involves the primitive estimated
in \eqref{pr:clock}, so that it can be controlled uniformly in time.

\begin{lemma}\label{lem:mass}
Let \((r,m,S)\) be a relaxed triple as in Definition \ref{def:relaxed}. For the profiles of
Lemma \ref{lem:profiles} and the corrections
\eqref{eq:z}, \eqref{pr:fixed-momentum}, all sufficiently large \(N\)
give smooth fields with \(\frac12\min r\le r'\le2\max r\).
Each \(w_i=v_i+c_i\) has zero spatial divergence. Moreover,
\[
 \partial_t r'+\Div m'=0,\qquad
 (r',m')(0)=(r,m)(0).
\]
For every integer \(l\ge0\), with constants independent of \(N\),
\[
\begin{gathered}
 \|z\|_{\ct\cx^l}+\|r'-r\|_{\ct\cx^l}
      +\|\partial_t(r'-r)\|_{\ct\cx^l}\le C_l M^{-1},\\
 \|a_i\|_{\ct\cx^l}+\|\partial_t a_i\|_{\ct\cx^l}\le C_l.
\end{gathered}
\]
\end{lemma}

\begin{proof}
Write \(\partial_x^\beta=\prod_{j=1}^d\partial_{x_j}^{\beta_j}\)
for spatial derivatives. For the fixed \(d_i,k_i\) of
Lemma \ref{lem:rank} and the smooth \(g_i\) of Lemma \ref{lem:profiles},
\eqref{pr:rank}, \eqref{pr:fixed-time}, and \eqref{eq:z} give
\begin{gather*}
 \Div B_i= \Div(d_i^2 k_i\otimes k_i)= (k_i\otimes k_i)\nabla(d_i^2)= 2d_i(k_i\cdot\nabla d_i)k_i,\\
 \partial_t H_i(t)= \frac{d}{dt}\int_0^t\bigl(g_i(t')^2-1\bigr)\,dt'= g_i(t)^2-1,\\
 \partial_x^\beta z(t,x)= -\sum_i H_i(t)\,\partial_x^\beta\Div B_i(t,x),\\
 \partial_x^\beta(r'-r)(t,x)= -\int_0^t\partial_x^\beta\Div z(t',x)\,dt',\\
 \partial_t\partial_x^\beta(r'-r)(t,x)= -\partial_x^\beta\Div z(t,x).
\end{gather*}
With \(r\) smooth by Definition \ref{def:relaxed}, these formulas
give \(z,r'\in C^\infty([0,T]\times\T^d)\). Taking spatial norms and
using \eqref{pr:clock}, we obtain for each integer \(l\ge0\), with
\(C_l\) depending only on \(l\) and the fixed data,
\begin{equation}\label{pr:density-error}
\begin{gathered}
 \begin{aligned}
  \|z\|_{\ct\cx^{l+1}} &= \sup_{0\le t\le T}
     \left\|\sum_iH_i(t)\Div B_i(t)\right\|_{\cx^{l+1}}\\
  &\le \sum_i\|H_i\|_\infty\|\Div B_i\|_{\ct\cx^{l+1}}\\
  &\le \frac{2T}{M}\sum_i\|\Div B_i\|_{\ct\cx^{l+1}}\\
  &\le \frac{C_l}{M},
 \end{aligned}\\[0.7ex]
 \|\partial_t(r'-r)\|_{\ct\cx^l}= \|\Div z\|_{\ct\cx^l}\le \sum_{j=1}^d\|\partial_{x_j}z_j\|_{\ct\cx^l}\le d\|z\|_{\ct\cx^{l+1}}\le \frac{C_l}{M},\\[0.7ex]
 \begin{aligned}
  \|r'-r\|_{\ct\cx^l} &= \sup_{0\le t\le T}
     \left\|\int_0^t\Div z(t')\,dt'\right\|_{\cx^l}\\
  &\le \sup_{0\le t\le T}\int_0^t\|\Div z(t')\|_{\cx^l}\,dt'\\
  &\le T\|\Div z\|_{\ct\cx^l}\\
  &\le \frac{C_l}{M}.
 \end{aligned}
\end{gathered}
\end{equation}
By Definition \ref{def:relaxed}, \(\min r>0\). Since \(a>0\),
\eqref{eq:scales} gives \(M=\lfloor N^a\rfloor\to\infty\). Thus
\eqref{pr:density-error} at \(l=0\) gives, for all sufficiently large \(N\),
\begin{equation}\label{pr:density}
\begin{gathered}
 \|r'-r\|_\infty\le \frac{C}{M}= \frac{C}{\lfloor N^a\rfloor}< \tfrac12\min r,\\
 r'(t,x)\ge r(t,x)-\|r'-r\|_\infty\ge \min r-\tfrac12\min r= \tfrac12\min r> 0,\\
 r'(t,x)\le r(t,x)+\|r'-r\|_\infty\le \max r+\tfrac12\min r\le 2\max r.
\end{gathered}
\end{equation}

By \eqref{pr:density-error} and \eqref{pr:density},
\begin{gather*}
 \|r'\|_{\ct\cx^l}\le \|r\|_{\ct\cx^l}+\|r'-r\|_{\ct\cx^l}\le \|r\|_{\ct\cx^l}+\frac{C_l}{M}\le C_l,\\
 \|\sqrt{r'}\|_\infty= \sqrt{\max r'}\le \sqrt{2\max r},\\
 \|(r')^{-1/2}\|_\infty= (\min r')^{-1/2}\le (\min r/2)^{-1/2}.
\end{gather*}
Use the componentwise order on nonnegative multi-indices. For the
induction step, let \(|\beta|=l\ge1\) and assume
\(\|\sqrt{r'}\|_{\ct\cx^{l-1}}+\|(r')^{-1/2}\|_{\ct\cx^{l-1}}
\le C_{l-1}\). The binomial coefficients in the product rule satisfy
\begin{align*}
 \sum_{\beta'\le\beta}\binom{\beta}{\beta'}
 &=\prod_{j=1}^d\sum_{\beta_j'=0}^{\beta_j}
     \binom{\beta_j}{\beta_j'}
 =\prod_{j=1}^d 2^{\beta_j}=2^l.
\end{align*}
Applying that rule to \((\sqrt{r'})^2=r'\) and using
\eqref{pr:density}, we obtain
\begin{equation}\label{pr:sqrt-recursion}
\begin{gathered}
 \begin{aligned}
  \partial_x^\beta r' &= \sum_{\beta'\le\beta}\binom{\beta}{\beta'}
     (\partial_x^{\beta'}\sqrt{r'})
     (\partial_x^{\beta-\beta'}\sqrt{r'})\\
  &= 2\sqrt{r'}\,\partial_x^\beta\sqrt{r'}
     +\sum_{\substack{\beta'\le\beta\\0<|\beta'|<l}}
       \binom{\beta}{\beta'}
       (\partial_x^{\beta'}\sqrt{r'})
       (\partial_x^{\beta-\beta'}\sqrt{r'}),
 \end{aligned}\\[0.7ex]
 \begin{aligned}
  \|\partial_x^\beta\sqrt{r'}\|_\infty &\le \frac{1}{2\sqrt{\min r/2}}
     \biggl(\|\partial_x^\beta r'\|_\infty
      +\sum_{\substack{\beta'\le\beta\\0<|\beta'|<l}}
        \binom{\beta}{\beta'}
        \|\partial_x^{\beta'}\sqrt{r'}\|_\infty
        \|\partial_x^{\beta-\beta'}\sqrt{r'}\|_\infty\biggr)\\
  &\le \frac{\|r'\|_{\ct\cx^l}
               +(2^l-2)\|\sqrt{r'}\|_{\ct\cx^{l-1}}^2}
              {2\sqrt{\min r/2}}\\
  &\le C_l,
 \end{aligned}\\[0.7ex]
 \|\sqrt{r'}\|_{\ct\cx^l}\le \|\sqrt{r'}\|_{\ct\cx^{l-1}}
      +\sum_{|\beta|=l}\|\partial_x^\beta\sqrt{r'}\|_\infty\le C_l.
\end{gathered}
\end{equation}
Applying the product rule to \(\sqrt{r'}(r')^{-1/2}=1\) and using
\eqref{pr:density} and \eqref{pr:sqrt-recursion}, we get
\begin{equation}\label{pr:invroot-recursion}
\begin{gathered}
 0= \partial_x^\beta 1= \sqrt{r'}\,\partial_x^\beta(r')^{-1/2}
    +\sum_{\substack{\beta'\le\beta\\|\beta'|>0}}
     \binom{\beta}{\beta'}(\partial_x^{\beta'}\sqrt{r'})
     \biggl(\partial_x^{\beta-\beta'}(r')^{-1/2}\biggr),\\[0.7ex]
 \begin{aligned}
  \|\partial_x^\beta(r')^{-1/2}\|_\infty &\le \frac{1}{\sqrt{\min r/2}}
     \sum_{\substack{\beta'\le\beta\\|\beta'|>0}}
     \binom{\beta}{\beta'}\|\partial_x^{\beta'}\sqrt{r'}\|_\infty
     \|\partial_x^{\beta-\beta'}(r')^{-1/2}\|_\infty\\
  &\le \frac{(2^l-1)\|\sqrt{r'}\|_{\ct\cx^l}
                      \|(r')^{-1/2}\|_{\ct\cx^{l-1}}}
              {\sqrt{\min r/2}}\\
  &\le C_l,
 \end{aligned}\\[0.7ex]
 \|(r')^{-1/2}\|_{\ct\cx^l}\le \|(r')^{-1/2}\|_{\ct\cx^{l-1}}
    +\sum_{|\beta|=l}\|\partial_x^\beta(r')^{-1/2}\|_\infty\le C_l.
\end{gathered}
\end{equation}

Differentiating \eqref{eq:z} in space and time gives
\begin{gather*}
 a_i= \sqrt{r'}\,d_i\in C^\infty([0,T]\times\T^d),\\
 \partial_x^\beta a_i= \sum_{\beta'\le\beta}\binom{\beta}{\beta'}
    (\partial_x^{\beta'}\sqrt{r'})(\partial_x^{\beta-\beta'}d_i),\\[0.7ex]
 \begin{aligned}
  \|a_i\|_{\ct\cx^l} &\le \sum_{|\beta|\le l}\sum_{\beta'\le\beta}\binom{\beta}{\beta'}
     \|\partial_x^{\beta'}\sqrt{r'}\|_\infty
     \|\partial_x^{\beta-\beta'}d_i\|_\infty\\
  &\le \left(\sum_{|\beta|\le l}2^{|\beta|}\right)
     \|\sqrt{r'}\|_{\ct\cx^l}\|d_i\|_{\ct\cx^l},
 \end{aligned}\\[0.7ex]
 \begin{aligned}
  \partial_t a_i &= \sqrt{r'}\,\partial_t d_i+\frac{d_i}{2\sqrt{r'}}\,\partial_t r'\\
  &= \sqrt{r'}\,\partial_t d_i
     +\tfrac12 d_i(r')^{-1/2}(\partial_t r-\Div z).
 \end{aligned}
\end{gather*}
Applying the same product bound and substituting \eqref{pr:density-error},
\eqref{pr:sqrt-recursion}, and \eqref{pr:invroot-recursion}, we obtain
for every \(l\ge0\)
\begin{equation}\label{pr:slow}
\begin{gathered}
 \begin{aligned}
  \|z\|_{\ct\cx^l}+\|r'-r\|_{\ct\cx^l}
         +\|\partial_t(r'-r)\|_{\ct\cx^l} &\le \|z\|_{\ct\cx^{l+1}}+(T+1)\|\Div z\|_{\ct\cx^l}\\
  &\le C_l M^{-1},
 \end{aligned}\\[0.7ex]
 \begin{aligned}
  \|a_i\|_{\ct\cx^l}+\|\partial_t a_i\|_{\ct\cx^l} &\le \|\sqrt{r'}\,d_i\|_{\ct\cx^l}
     +\|\sqrt{r'}\,\partial_t d_i\|_{\ct\cx^l}
     +\tfrac12\|d_i(r')^{-1/2}(\partial_t r-\Div z)\|_{\ct\cx^l}\\
  &\le C_l\|\sqrt{r'}\|_{\ct\cx^l}
     \Bigl(\|d_i\|_{\ct\cx^l}+\|\partial_t d_i\|_{\ct\cx^l}\Bigr)\\
  &\quad+C_l\|d_i\|_{\ct\cx^l}\|(r')^{-1/2}\|_{\ct\cx^l}
         \Bigl(\|\partial_t r\|_{\ct\cx^l}+\|\Div z\|_{\ct\cx^l}\Bigr)\\
  &\le C_l.
 \end{aligned}
\end{gathered}
\end{equation}

By \eqref{pr:fixed-matrices} and the orthogonality in
Lemma \ref{lem:rank},
\begin{equation}\label{pr:matrices}
\begin{gathered}
 K_i e_i= \frac{(e_i\cdot e_i)k_i-(k_i\cdot e_i)e_i}{|e_i|^2}= k_i,\\
 L_i e_i= \frac{(e_i\cdot e_i)k_i+(k_i\cdot e_i)e_i}{|e_i|^2}= k_i,\\
 K_i b_i= \frac{(e_i\cdot b_i)k_i-(k_i\cdot b_i)e_i}{|e_i|^2}= 0,\\
 L_i b_i= \frac{(e_i\cdot b_i)k_i+(k_i\cdot b_i)e_i}{|e_i|^2}= 0,\\
 K_i^{\mathsf T}= \frac{e_i\otimes k_i-k_i\otimes e_i}{|e_i|^2}= -K_i,\\
 L_i^{\mathsf T}= \frac{e_i\otimes k_i+k_i\otimes e_i}{|e_i|^2}= L_i.
\end{gathered}
\end{equation}
Using row divergence, \eqref{pr:fixed-space}, and \eqref{pr:matrices},
we have
\begin{gather*}
 \begin{aligned}
  \bigl(\Div(a_i\phi_iF_iK_i)\bigr)_j &= \sum_{l=1}^d\partial_{x_l}\Bigl(a_i\phi_iF_i(K_i)_{jl}\Bigr)\\
  &= \sum_{l=1}^d(K_i)_{jl}\partial_{x_l}(a_i\phi_iF_i)\\
  &= \bigl(K_i\nabla(a_i\phi_iF_i)\bigr)_j,
 \end{aligned}\\[0.7ex]
 K_i\nabla\phi_i= \phi_R'(Mb_i\cdot x)K_i\nabla(Mb_i\cdot x)= M\phi_R'(Mb_i\cdot x)K_i b_i= 0,\\
 K_i\nabla F_i= \sqrt{2}\cos(Ne_i\cdot x)K_i\nabla(Ne_i\cdot x)= N\psi_i K_i e_i= N\psi_i k_i.
\end{gather*}
Substitution in \eqref{pr:fixed-momentum} gives
\begin{equation}\label{eq:w}
\begin{gathered}
 \begin{aligned}
  w_i &= \frac{g_i}{N}\Div(a_i\phi_iF_iK_i)\\
  &= \frac{g_i}{N}K_i\nabla(a_i\phi_iF_i)\\
  &= \frac{g_i}{N}\Bigl(\phi_iF_iK_i\nabla a_i
              +a_iF_iK_i\nabla\phi_i+a_i\phi_iK_i\nabla F_i\Bigr)\\
  &= \underbrace{g_i a_i\phi_i\psi_i k_i}_{v_i}
     +\underbrace{\frac{g_i}{N}\phi_iF_iK_i\nabla a_i}_{c_i}\\
  &= v_i+c_i\in C^\infty([0,T]\times\T^d),
 \end{aligned}\\[0.7ex]
 m'= m+z+\sum_i w_i\in C^\infty([0,T]\times\T^d).
\end{gathered}
\end{equation}
Taking the divergence in \eqref{eq:w}, interchanging \(j,l\) in the
sum, and using commutation of mixed derivatives and \eqref{pr:matrices},
we obtain
\begin{equation}\label{pr:solenoidal}
\begin{aligned}
 \Div w_i &= \sum_{j=1}^d\partial_{x_j}(w_i)_j\\
 &= \frac{g_i}{N}\sum_{j,l=1}^d(K_i)_{jl}
       \partial_{x_j}\partial_{x_l}(a_i\phi_iF_i)\\
 &= \frac{g_i}{2N}\sum_{j,l=1}^d
    \Bigl((K_i)_{jl}\partial_{x_j}\partial_{x_l}
         +(K_i)_{lj}\partial_{x_l}\partial_{x_j}\Bigr)(a_i\phi_iF_i)\\
 &= \frac{g_i}{2N}\sum_{j,l=1}^d
    \Bigl((K_i)_{jl}+(K_i)_{lj}\Bigr)
    \partial_{x_j}\partial_{x_l}(a_i\phi_iF_i)\\
 &= 0.
\end{aligned}
\end{equation}

Finally, using \eqref{eq:relaxed}, \eqref{eq:z},
\eqref{pr:fixed-momentum}, \eqref{pr:solenoidal}, and
\(g_i(0)=H_i(0)=0\) from Lemma \ref{lem:profiles}, we get
\begin{equation}\label{pr:mass}
\begin{gathered}
 \begin{aligned}
  \partial_t r'+\Div m' &= \partial_t r-\partial_t\int_0^t\Div z(t',x)\,dt'
     +\Div\left(m+z+\sum_iw_i\right)\\
  &= \partial_t r-\Div z+\Div m+\Div z+\sum_i\Div w_i\\
  &= \partial_t r+\Div m\\
  &= 0,
 \end{aligned}\\[0.7ex]
 z(0)= -\sum_iH_i(0)\Div B_i(0)= 0,\\
 w_i(0)= \frac{g_i(0)}{N}\Div(a_i\phi_iF_iK_i)(0)= 0,\\[0.7ex]
 \begin{aligned}
  (r',m')(0) &= \left(r(0)-\int_0^0\Div z(t')\,dt',\,
            m(0)+z(0)+\sum_iw_i(0)\right)\\
  &= \bigl(r(0),m(0)\bigr)\\
  &= (r,m)(0).
 \end{aligned}
\end{gathered}
\end{equation}
\end{proof}

The skew potential in \eqref{pr:fixed-momentum} gains one carrier
derivative in \(H^{-1}_x\). Its spatial derivatives need only be
controlled on the time supports of the pulses.

\begin{lemma}\label{lem:increments}
Assume \eqref{eq:indices} and use the scales
\eqref{eq:choose}--\eqref{eq:scales}. For the corrected fields of
Lemma \ref{lem:mass}, each oscillatory increment satisfies
\[
 \|w_i\|_{\ct H_x^{-1}}\le C A/N,\qquad
 \|w_i\|_{\lt^p\cx^s}\le C R^{1/2}N^s A^{1-2/p}.
\]
With the decomposition in Lemma \ref{lem:rank} fixed, the sum of the
three increment norms in \eqref{eq:small-inc} tends to zero as
\(N\to\infty\).
\end{lemma}

\begin{proof}
Fix \(t\in[0,T]\) and take spatial norms at this time.
For the smooth fields of Lemma \ref{lem:mass} and a smooth periodic
vector field \(\zeta\), periodicity and \eqref{eq:w} give
\begin{gather*}
 \frac{1}{2\pi}\int_0^{2\pi}
     \partial_{x_l}(a_i\phi_i F_i\zeta_j)\,dx_l= \frac{1}{2\pi}\Bigl[a_i\phi_i F_i\zeta_j\Bigr]_{x_l=0}^{x_l=2\pi}= 0,\\[0.7ex]
 \begin{aligned}
  \av{w_i(t)\cdot\zeta} &= \frac{g_i(t)}{N}\sum_{j,l=1}^d (K_i)_{jl}
       \int_{\T^d} \partial_{x_l}(a_i\phi_i F_i)\,\zeta_j\,dx\\
  &= \frac{g_i(t)}{N}\sum_{j,l=1}^d (K_i)_{jl}
       \int_{\T^d}\Bigl(\partial_{x_l}(a_i\phi_i F_i\zeta_j)
                       - a_i\phi_i F_i\,\partial_{x_l}\zeta_j\Bigr)\,dx\\
  &= -\frac{g_i(t)}{N}
        \int_{\T^d} a_i\phi_i F_i\,K_i \mathbin{:} \nabla\zeta\,dx.
 \end{aligned}
\end{gather*}
By \eqref{pr:fixed-space} and \eqref{pr:pulled-means},
\(\|F_i\|_\infty=\sqrt{2}\,\sup_{x\in\T^d}|\sin(Ne_i\cdot x)|\le\sqrt{2}\)
and \(\int_{\T^d}\phi_i^2\,dx=1\). Applying Cauchy--Schwarz,
\eqref{pr:slow}, and \eqref{eq:pulses}, and using density of smooth
periodic fields in \(H_x^1\), we obtain
\begin{equation}\label{pr:negative}
\begin{gathered}
 \begin{aligned}
  |\av{w_i(t)\cdot\zeta}| &\le \frac{|g_i(t)|}{N}\,|K_i|\,\|a_i(t)\|_\infty\,\|F_i\|_\infty
         \int_{\T^d} |\phi_i|\,|\nabla\zeta|\,dx \\
  &\le \frac{\sqrt{2}\,|g_i(t)|}{N}\,|K_i|\,\|a_i(t)\|_\infty
         \left(\int_{\T^d}\phi_i^2\,dx\right)^{1/2}
         \left(\int_{\T^d}|\nabla\zeta|^2\,dx\right)^{1/2} \\
  &\le C\frac{|g_i(t)|}{N}\|\nabla\zeta\|_2 \\
  &\le C\frac{|g_i(t)|}{N}
         \Bigl(\|\zeta\|_2^2+\|\nabla\zeta\|_2^2\Bigr)^{1/2}\\
  &= C\frac{|g_i(t)|}{N}\|\zeta\|_{H_x^1}, \end{aligned}\\[0.7ex]
 \begin{aligned}
  \|w_i\|_{\ct H_x^{-1}} &= \sup_{0\le t\le T}\,\sup_{\|\zeta\|_{H_x^1}\le 1}
       |\av{w_i(t)\cdot\zeta}| \\
  &\le \frac{C}{N}\|g_i\|_{L_t^\infty}\\
  &= \frac{CA}{N}\|h\|_\infty\\
  &\le C\frac{A}{N}.
 \end{aligned}
\end{gathered}
\end{equation}

Differentiating \eqref{pr:fixed-space} and using \eqref{eq:profile}
and \eqref{pr:slow} with \(l=2\), we have
\begin{gather*}
 \nabla\phi_i= \phi_R'(Mb_i\cdot x)\nabla(Mb_i\cdot x)= M\phi_R'(Mb_i\cdot x)b_i,\\
 \|\phi_i\|_\infty\le \|\phi_R\|_\infty\le C R^{1/2},\\
 \|\nabla\phi_i\|_\infty\le M|b_i|\,\|\phi_R'\|_\infty\le C M R^{3/2},\\[0.7ex]
 \nabla F_i= \sqrt{2}\,N\cos(Ne_i\cdot x)e_i= N\psi_i e_i,\\
 \nabla\psi_i= -\sqrt{2}\,N\sin(Ne_i\cdot x)e_i= -N F_i e_i,\\[0.7ex]
 \|\nabla F_i\|_\infty + \|\nabla\psi_i\|_\infty= N|e_i|\bigl(\|\psi_i\|_\infty + \|F_i\|_\infty\bigr)\le 2\sqrt{2}\,N|e_i|,\\
 \|a_i\|_\infty + \|\nabla a_i\|_\infty + \|\nabla^2 a_i\|_\infty\le C\|a_i\|_{\ct\cx^2}\le C.
\end{gather*}
The spatial product rule in \eqref{eq:w} gives
\begin{gather*}
 \begin{aligned}
  \nabla v_i &= g_i k_i\otimes\nabla(a_i\phi_i\psi_i)\\
  &= g_i k_i\otimes
       \Bigl(\phi_i\psi_i\nabla a_i
           + a_i\psi_i\nabla\phi_i
           + a_i\phi_i\nabla\psi_i\Bigr),
 \end{aligned}\\[0.7ex]
 \begin{aligned}
  \nabla c_i &= \frac{g_i}{N}\nabla\Bigl(\phi_i F_i K_i\nabla a_i\Bigr)\\
  &= \frac{g_i}{N}
       \Bigl[(K_i\nabla a_i)\otimes(F_i\nabla\phi_i + \phi_i\nabla F_i)
           + \phi_i F_i K_i\nabla^2 a_i\Bigr].
 \end{aligned}
\end{gather*}
Taking spatial suprema, with \(k_i\) and \(K_i\) fixed, yields
\begin{subequations}\label{pr:spatial-products}
\begin{gather}
 \begin{aligned}
  \|v_i(t)\|_\infty + N\|c_i(t)\|_\infty &= |g_i(t)|\bigl(\|a_i\phi_i\psi_i k_i\|_\infty
                          + \|\phi_i F_i K_i\nabla a_i\|_\infty\bigr)\\
  &\le |g_i(t)|\,\|\phi_i\|_\infty
                \bigl(|k_i|\,\|a_i\|_\infty\,\|\psi_i\|_\infty
                    + |K_i|\,\|F_i\|_\infty\,\|\nabla a_i\|_\infty\bigr)\\
  &\le C|g_i(t)|R^{1/2},
 \end{aligned}\\[0.7ex]
 \begin{aligned}
  \|\nabla v_i(t)\|_\infty &\le |g_i(t)|\,|k_i|\Bigl[
                  \|\phi_i\|_\infty\,\|\psi_i\|_\infty\,\|\nabla a_i\|_\infty\\
  &\quad+ \|a_i\|_\infty
                  \bigl(\|\psi_i\|_\infty\,\|\nabla\phi_i\|_\infty
                      + \|\phi_i\|_\infty\,\|\nabla\psi_i\|_\infty\bigr)\Bigr]\\
  &\le C|g_i(t)|\biggl(R^{1/2}+MR^{3/2}+NR^{1/2}\biggr),
 \end{aligned}\\[0.7ex]
 \begin{aligned}
  \|\nabla c_i(t)\|_\infty &\le \frac{|g_i(t)|}{N}\,|K_i|\Bigl[
                  \|\nabla a_i\|_\infty
                  \bigl(\|F_i\|_\infty\,\|\nabla\phi_i\|_\infty
                      + \|\phi_i\|_\infty\,\|\nabla F_i\|_\infty\bigr)\\
  &\quad+ \|\phi_i\|_\infty\,\|F_i\|_\infty\,\|\nabla^2 a_i\|_\infty\Bigr]\\
  &\le C\frac{|g_i(t)|}{N}\biggl(MR^{3/2}+NR^{1/2}+R^{1/2}\biggr).
 \end{aligned}
\end{gather}
\end{subequations}
By \eqref{eq:choose} and \eqref{eq:scales},
\(MR=\lfloor N^a\rfloor\lfloor N^{4a}\rfloor\le N^{5a}\le N\).
Substituting \eqref{pr:spatial-products} into \eqref{eq:w} gives
\begin{subequations}\label{pr:spatial-shear}
\begin{gather}
 \begin{aligned}
  \|w_i(t)\|_\infty &\le \|v_i(t)\|_\infty + \|c_i(t)\|_\infty\\
  &\le \|v_i(t)\|_\infty + N\|c_i(t)\|_\infty\\
  &\le C|g_i(t)|R^{1/2},
 \end{aligned}\\[0.7ex]
 \begin{aligned}
  \|\nabla w_i(t)\|_\infty &\le \|\nabla v_i(t)\|_\infty + \|\nabla c_i(t)\|_\infty\\
  &\le C|g_i(t)|R^{1/2}(1+N^{-1})(1+MR+N)\\
  &\le C|g_i(t)|R^{1/2}(1+N^{-1})(1+2N)\\
  &\le C|g_i(t)|R^{1/2}N.
 \end{aligned}
\end{gather}
\end{subequations}

For distinct \(x,y\in\T^d\), choose representatives with
\(|x_j-y_j|\le\pi\) for \(1\le j\le d\), so that
\(|x-y|=\dist(x,y)\le\pi\sqrt{d}\).
Integrating along the segment between these representatives and using
\(|Dh|\le\|D\|_{\op}|h|\) with \(D=\nabla w_i\) and \(h=x-y\) gives
\begin{gather*}
 \begin{aligned}
  |w_i(t,x)-w_i(t,y)| &= \left|\int_0^1 \frac{d}{d\theta}
              w_i\bigl(t,y+\theta(x-y)\bigr)\,d\theta\right|\\
  &= \left|\int_0^1 \nabla w_i\bigl(t,y+\theta(x-y)\bigr)(x-y)\,d\theta\right|\\
  &\le \dist(x,y)
         \int_0^1 \|\nabla w_i\bigl(t,y+\theta(x-y)\bigr)\|_{\op}\,d\theta\\
  &\le \dist(x,y)\|\nabla w_i(t)\|_\infty,
 \end{aligned}\\[0.7ex]
 |w_i(t,x)-w_i(t,y)|\le |w_i(t,x)| + |w_i(t,y)|\le 2\|w_i(t)\|_\infty.
\end{gather*}
For \(0<s<1\), combining these bounds with \eqref{pr:spatial-shear}
yields
\begin{equation}\label{pr:holder-quotient}
\begin{aligned}
 \frac{|w_i(t,x)-w_i(t,y)|}{\dist(x,y)^s} &= |w_i(t,x)-w_i(t,y)|^{1-s}
             \biggl(\frac{|w_i(t,x)-w_i(t,y)|}{\dist(x,y)}\biggr)^s\\
 &\le \bigl(2\|w_i(t)\|_\infty\bigr)^{1-s}\,\|\nabla w_i(t)\|_\infty^s\\
 &\le C\biggl(|g_i(t)|R^{1/2}\biggr)^{1-s}
                \biggl(|g_i(t)|R^{1/2}N\biggr)^s\\
 &= C|g_i(t)|R^{1/2}N^s.
\end{aligned}
\end{equation}
Taking the supremum in \eqref{pr:holder-quotient} and using
\eqref{pr:spatial-shear} gives
\begin{gather*}
 \begin{aligned}
  \|w_i(t)\|_{\cx^s} &= \|w_i(t)\|_\infty
     + \sup_{x\ne y}\frac{|w_i(t,x)-w_i(t,y)|}{\dist(x,y)^s}\\
  &\le C|g_i(t)|R^{1/2}(1+N^s)\\
  &\le C|g_i(t)|R^{1/2}N^s \qquad (0<s<1),
 \end{aligned}\\[0.7ex]
 \|w_i(t)\|_{\cx^0}= \|w_i(t)\|_\infty\le C|g_i(t)|R^{1/2} \qquad (s=0).
\end{gather*}
Using \eqref{eq:pulses} with \(q=p\) and then \eqref{eq:scales}, we
obtain throughout \eqref{eq:indices}
\begin{equation}\label{eq:holder}
\begin{aligned}
 \|w_i\|_{\lt^p\cx^s} &= \left(\int_0^T \|w_i(t)\|_{\cx^s}^p\,dt\right)^{1/p}\\
 &\le C R^{1/2}N^s \left(\int_0^T |g_i(t)|^p\,dt\right)^{1/p}\\
 &= C R^{1/2}N^s T^{1/p}A^{1-2/p}\|h\|_{L^p(\R)}\\
 &\le C R^{1/2}N^s A^{1-2/p}\\
 &\le C N^{2a}N^s N^{(1-a)(1-2/p)}\\
 &= C N^{s+2a-(1-a)(2/p-1)}.
\end{aligned}
\end{equation}

For the slow field \(z\), the same representatives give
\begin{gather*}
 \begin{aligned}
  \frac{|z(t,x)-z(t,y)|}{\dist(x,y)^s} &= \frac{1}{|x-y|^s}
       \left|\int_0^1 \nabla z\bigl(t,y+\theta(x-y)\bigr)(x-y)\,d\theta\right|\\
  &\le |x-y|^{1-s}\|\nabla z(t)\|_\infty\\
  &\le (\pi\sqrt{d})^{1-s}\|\nabla z(t)\|_\infty \qquad (0<s<1),
 \end{aligned}\\[0.7ex]
 \|z(t)\|_{\cx^s}\le \|z(t)\|_\infty + (\pi\sqrt{d})^{1-s}\|\nabla z(t)\|_\infty\le C\|z(t)\|_{\cx^1} \qquad (0<s<1),\\
 \|z(t)\|_{\cx^0}= \|z(t)\|_\infty\le \|z(t)\|_{\cx^1}.
\end{gather*}
By Cauchy--Schwarz, normalization of \(dx\), and \eqref{pr:slow} at
\(l=1\),
\begin{equation}\label{pr:slow-norms}
\begin{gathered}
 \begin{aligned}
  \|z(t)\|_{H_x^{-1}} &= \sup_{\|\zeta\|_{H_x^1}\le 1}
       \left|\int_{\T^d} z(t,x)\cdot\zeta(x)\,dx\right| \\
  &\le \left(\int_{\T^d}|z(t,x)|^2\,dx\right)^{1/2}
         \sup_{\|\zeta\|_{H_x^1}\le 1}
         \left(\int_{\T^d}|\zeta(x)|^2\,dx\right)^{1/2} \\
  &\le \|z(t)\|_{L_x^2}, \end{aligned}\\[0.7ex]
 \|z(t)\|_{L_x^2}\le \|z(t)\|_\infty \left(\int_{\T^d} 1\,dx\right)^{1/2}= \|z(t)\|_\infty, \\[0.7ex]
 \begin{aligned}
  \|z\|_{\ct H_x^{-1}} + \|z\|_{\lt^p\cx^s} &\le \|z\|_{\ct L_x^2}
       + C\left(\int_0^T \|z\|_{\ct\cx^1}^p\,dt\right)^{1/p} \\
  &\le \biggl(1+CT^{1/p}\biggr)\|z\|_{\ct\cx^1}\\
  &\le CM^{-1}.
 \end{aligned}
\end{gathered}
\end{equation}

For \(N^a\ge 2\), \eqref{eq:scales} and \eqref{eq:choose} give
\begin{gather*}
 M^{-1}= \frac{1}{\lfloor N^a\rfloor}\le \frac{1}{N^a-1}\le 2N^{-a},\\
 \frac{A}{N}= \frac{N^{1-a}}{N}= N^{-a},\\[0.7ex]
 \begin{aligned}
  s+2a-(1-a)(2/p-1) &= -(2/p-1-s) + a(1+2/p)\\
  &< -(2/p-1-s) + (2/p-1-s)\\
  &= 0.
 \end{aligned}
\end{gather*}
With the finite family of Lemma \ref{lem:rank} fixed, insert
\eqref{pr:fixed-momentum} into the three norms in \eqref{eq:small-inc}.
By \eqref{pr:density-error}, \eqref{pr:slow-norms}, \eqref{pr:negative},
and \eqref{eq:holder},
\begin{equation}\label{pr:increments}
\begin{aligned}
 \MoveEqLeft[2] \|r'-r\|_{\ct\cx^1} + \|m'-m\|_{\ct H_x^{-1}} + \|m'-m\|_{\lt^p\cx^s}\\
 &= \|r'-r\|_{\ct\cx^1}
           + \left\|z+\sum_i w_i\right\|_{\ct H_x^{-1}}
           + \left\|z+\sum_i w_i\right\|_{\lt^p\cx^s}\\
 &\le \|r'-r\|_{\ct\cx^1}
             + \|z\|_{\ct H_x^{-1}} + \|z\|_{\lt^p\cx^s}
             + \sum_i\Bigl(\|w_i\|_{\ct H_x^{-1}} + \|w_i\|_{\lt^p\cx^s}\Bigr)\\
 &\le CM^{-1}
             + C\sum_i\biggl(\frac{A}{N} + R^{1/2}N^s A^{1-2/p}\biggr)\\
 &\le C\biggl(M^{-1} + \frac{A}{N} + R^{1/2}N^s A^{1-2/p}\biggr)\\
 &\le C\biggl(N^{-a} + N^{s+2a-(1-a)(2/p-1)}\biggr)\\
 &\longrightarrow 0 \qquad (N\to\infty).
\end{aligned}
\end{equation}
\end{proof}

Temporal disjointness removes all mixed products of principal
shears. The squared amplitude of each shear can then be averaged in
its two transverse spatial directions and over each time cell.

\begin{lemma}\label{lem:energy}
Let \(B=\sum_iB_i\) approximate \(S\) to tolerance \(\delta\) as in
Lemma \ref{lem:rank}. Keep this decomposition fixed and use the momenta
of Lemma \ref{lem:mass} with the profiles of Lemma \ref{lem:profiles}.
For all sufficiently large \(N\),
\[
 \left|\|m'-m\|_{L^2(Q_T)}^2-\int_0^T\av{r\tr B}\,dt\right|
       \le C(M^{-1}+N^{-1}).
\]
In particular the squared increment converges to
\(\int_0^T\av{r\tr B}\,dt\), which is at most
\(\|r\|_\infty(\mathcal M(S)+dT\delta)\).
\end{lemma}

\begin{proof}
For sufficiently large \(N\), \eqref{eq:w}, \eqref{eq:z}, and
Lemmas \ref{lem:profiles} and \ref{lem:rank} give
\begin{equation}\label{pr:square}
\begin{aligned}
 \left\|\sum_i v_i\right\|_{L^2(Q_T)}^2 &= \int_0^T\int_{\T^d}\sum_{i,j}v_i\cdot v_j\,dx\,dt\\
 &= \sum_i\int_0^T g_i^2
        \av{a_i^2\phi_i^2\psi_i^2\underbrace{|k_i|^2}_{=1}}\,dt\\
 &\quad+2\sum_{i<j}\int_0^T\underbrace{g_i g_j}_{=0}
        \av{a_i a_j\phi_i\phi_j\psi_i\psi_j(k_i\cdot k_j)}\,dt\\
 &= \sum_i\int_0^Tg_i^2\av{(\sqrt{r'}\,d_i)^2\phi_i^2\psi_i^2}\,dt\\
 &= \sum_i\int_0^Tg_i^2\av{r'd_i^2\phi_i^2\psi_i^2}\,dt.
\end{aligned}
\end{equation}
For fixed \(r,d_i\) and \(M\ge1\), the product rule and
\eqref{pr:density-error} with \(l=1\) give
\begin{equation}\label{pr:slow-weight}
\begin{aligned}
 \|\nabla(r'd_i^2)\|_\infty &= \|d_i^2\nabla r'+2r'd_i\nabla d_i\|_\infty\\
 &\le \|d_i\|_\infty^2
        \bigl(\|\nabla r\|_\infty+\|\nabla(r'-r)\|_\infty\bigr)\\
 &\quad+2\|d_i\|_\infty\|\nabla d_i\|_\infty
        \bigl(\|r\|_\infty+\|r'-r\|_\infty\bigr)\\
 &\le C(1+M^{-1})\\
 &\le C.
\end{aligned}
\end{equation}

Using \eqref{pr:fixed-space}, the orthogonality in Lemma \ref{lem:rank},
and periodicity for \(Ne_i,Mb_i\in\Z^d\), we have
\begin{gather*}
 \begin{aligned}
  \psi_i^2-1 &= 2\cos^2(Ne_i\cdot x)-1\\
  &= \cos(2Ne_i\cdot x)\\
  &= \frac{e_i\cdot\nabla\sin(2Ne_i\cdot x)}{2N|e_i|^2},
 \end{aligned}\\[0.7ex]
 \begin{aligned}
  e_i\cdot\nabla(r'd_i^2\phi_i^2) &= \phi_i^2 e_i\cdot\nabla(r'd_i^2)
     +2M r'd_i^2\phi_i\phi_R'(Mb_i\cdot x)
            \underbrace{(e_i\cdot b_i)}_{=0}\\
  &= \phi_i^2 e_i\cdot\nabla(r'd_i^2),
 \end{aligned}\\[0.7ex]
 \int_{\T^d}e_i\cdot\nabla
      \bigl(r'd_i^2\phi_i^2\sin(2Ne_i\cdot x)\bigr)\,dx= 0.
\end{gather*}
Integrating by parts and using \eqref{pr:slow-weight} and
\eqref{pr:pulled-means}, we obtain
\begin{equation}\label{pr:carrier-mean}
\begin{aligned}
 |\av{r'd_i^2\phi_i^2(\psi_i^2-1)}| &= \frac{1}{2N|e_i|^2}
    \left|\int_{\T^d}r'd_i^2\phi_i^2\,e_i\cdot\nabla\sin(2Ne_i\cdot x)\,dx\right|\\
 &= \frac{1}{2N|e_i|^2}
    \left|-\int_{\T^d}\sin(2Ne_i\cdot x)\,e_i\cdot\nabla(r'd_i^2\phi_i^2)\,dx\right|\\
 &= \frac{1}{2N|e_i|^2}
    \left|\int_{\T^d}\sin(2Ne_i\cdot x)\,\phi_i^2 e_i\cdot\nabla(r'd_i^2)\,dx\right|\\
 &\le \frac{\|\nabla(r'd_i^2)\|_\infty}{2N|e_i|}
             \int_{\T^d}\phi_i^2\,dx\\
 &= \frac{\|\nabla(r'd_i^2)\|_\infty}{2N|e_i|}\\
 &\le \frac{C}{N}.
\end{aligned}
\end{equation}
By \eqref{pr:bump}, \eqref{pr:fixed-space}, and the periodicity of \(G_R\)
in Lemma \ref{lem:profiles},
\begin{gather*}
 b_i\cdot\nabla[G_R(Mb_i\cdot x)]= M|b_i|^2G_R'(Mb_i\cdot x)= M|b_i|^2(\phi_i^2-1),\\
 \int_{\T^d}b_i\cdot\nabla
      \bigl(r'd_i^2G_R(Mb_i\cdot x)\bigr)\,dx= 0.
\end{gather*}
Integrating by parts and using \eqref{pr:envprimitive} and
\eqref{pr:slow-weight}, we get
\begin{equation}\label{pr:envelope-mean}
\begin{aligned}
 |\av{r'd_i^2(\phi_i^2-1)}| &= \frac{1}{M|b_i|^2}
    \left|\int_{\T^d}r'd_i^2\,b_i\cdot\nabla[G_R(Mb_i\cdot x)]\,dx\right|\\
 &= \frac{1}{M|b_i|^2}
    \left|-\int_{\T^d}G_R(Mb_i\cdot x)\,b_i\cdot\nabla(r'd_i^2)\,dx\right|\\
 &\le \frac{\|G_R\|_\infty\|\nabla(r'd_i^2)\|_\infty}{M|b_i|}
        \int_{\T^d}1\,dx\\
 &\le \frac{4\pi\|\nabla(r'd_i^2)\|_\infty}{M|b_i|}\\
 &\le \frac{C}{M}.
\end{aligned}
\end{equation}

Taking \(q=2\) in \eqref{eq:pulses} and using \eqref{pr:fixed-time}, we have
\begin{gather*}
 \int_0^T g_i(t)^2\,dt= \|g_i\|_{L_t^2}^2= T\int_\R h(y)^2\,dy= T,\\
 H_i(0)= \int_0^0\bigl(g_i(t')^2-1\bigr)\,dt'= 0,\\
 H_i(T)= \int_0^Tg_i(t')^2\,dt'-T= T-T= 0.
\end{gather*}
Integrating by parts in time and using \eqref{pr:clock}, we obtain
\begin{equation}\label{pr:time-mean}
\begin{aligned}
 \left|\int_0^T(g_i^2-1)\av{rd_i^2}\,dt\right| &= \left|\int_0^T H_i'(t)\av{rd_i^2}\,dt\right|\\
 &= \left|\bigl[H_i\av{rd_i^2}\bigr]_0^T
         -\int_0^T H_i\,\frac{d}{dt}\av{rd_i^2}\,dt\right|\\
 &= \left|\int_0^T H_i
        \av{(\partial_t r)d_i^2+2rd_i\,\partial_t d_i}\,dt\right|\\
 &\le \|H_i\|_\infty\int_0^T
        \av{|\partial_t r|d_i^2+2r|d_i|\,|\partial_t d_i|}\,dt\\
 &\le \frac{2T^2}{M}\bigl(\|\partial_t r\|_\infty\|d_i\|_\infty^2
        +2\|r\|_\infty\|d_i\|_\infty\|\partial_t d_i\|_\infty\bigr)\\
 &\le \frac{C}{M}.
\end{aligned}
\end{equation}

By \eqref{pr:rank} and \eqref{pr:density-error},
\begin{gather*}
 \tr B= \sum_i d_i^2\tr(k_i\otimes k_i)= \sum_i d_i^2|k_i|^2= \sum_i d_i^2,\\
 |\av{(r'-r)d_i^2}|\le \|r'-r\|_\infty\int_{\T^d}d_i^2\,dx\le \frac{C}{M}\|d_i\|_\infty^2.
\end{gather*}
Subtracting the trace integral in \eqref{pr:square} gives
\begin{equation}\label{pr:average-expansion}
\begin{aligned}
 \left\|\sum_i v_i\right\|_{L^2(Q_T)}^2-\int_0^T\av{r\tr B}\,dt &= \sum_i\int_0^T\av{d_i^2\bigl(g_i^2r'\phi_i^2\psi_i^2-r\bigr)}\,dt\\
 &= \sum_i\int_0^T\av{d_i^2\bigl[g_i^2r'(\phi_i^2\psi_i^2-1)
                          +g_i^2(r'-r)+(g_i^2-1)r\bigr]}\,dt\\
 &= \sum_i\int_0^T g_i^2\av{r'd_i^2\phi_i^2(\psi_i^2-1)}\,dt
    +\sum_i\int_0^T g_i^2\av{r'd_i^2(\phi_i^2-1)}\,dt\\
 &\quad+\sum_i\int_0^T g_i^2\av{(r'-r)d_i^2}\,dt
    +\sum_i\int_0^T(g_i^2-1)\av{rd_i^2}\,dt.
\end{aligned}
\end{equation}
Inserting \eqref{pr:carrier-mean}, \eqref{pr:envelope-mean}, and
\eqref{pr:time-mean} into \eqref{pr:average-expansion}, we obtain
\begin{equation}\label{pr:average}
\begin{aligned}
 \MoveEqLeft[2] \left|\left\|\sum_i v_i\right\|_{L^2(Q_T)}^2
                     -\int_0^T\av{r\tr B}\,dt\right|\\
 &\le \sum_i\int_0^T g_i^2
        \biggl(\frac{C}{N}+\frac{C}{M}
                       +|\av{(r'-r)d_i^2}|\biggr)\,dt
     +\sum_i\left|\int_0^T(g_i^2-1)\av{rd_i^2}\,dt\right|\\
 &\le \sum_i\left[
       \biggl(\frac{C}{N}+\frac{C}{M}+\frac{C}{M}\|d_i\|_\infty^2\biggr)
                       \int_0^Tg_i^2\,dt+\frac{C}{M}\right]\\
 &= \sum_i\left[T\biggl(\frac{C}{N}+\frac{C}{M}
             +\frac{C}{M}\|d_i\|_\infty^2\biggr)+\frac{C}{M}\right]\\
 &\le C(M^{-1}+N^{-1}).
\end{aligned}
\end{equation}

Using \eqref{eq:w} and \eqref{pr:fixed-space} with the fixed matrices
\eqref{pr:fixed-matrices} and the bounds \eqref{pr:pulled-means} and
\eqref{pr:slow}, we obtain
\begin{gather*}
 \begin{aligned}
  \|c_i\|_{L^2(Q_T)}^2 &= \int_0^T\int_{\T^d}
         \biggl|\frac{g_i}{N}\phi_i F_iK_i\nabla a_i\biggr|^2\,dx\,dt\\
  &= \frac{2}{N^2}\int_0^Tg_i^2
         \av{\phi_i^2\sin^2(Ne_i\cdot x)|K_i\nabla a_i|^2}\,dt\\
  &\le \frac{2\|K_i\|_{\op}^2\|\nabla a_i\|_\infty^2}{N^2}
          \int_0^T g_i^2\left(\int_{\T^d}\phi_i^2\,dx\right)\,dt\\
  &\le \frac{CT}{N^2},
 \end{aligned}\\[0.7ex]
 \|z\|_{L^2(Q_T)}^2= \int_0^T\int_{\T^d}|z|^2\,dx\,dt\le T\|z\|_\infty^2\le \frac{CT}{M^2}.
\end{gather*}
The reverse triangle inequality, \eqref{pr:fixed-momentum}, and
\eqref{eq:w} now give
\begin{equation}\label{pr:energy-correction}
\begin{aligned}
 \left|\|m'-m\|_{L^2(Q_T)}-\left\|\sum_i v_i\right\|_{L^2(Q_T)}\right| &\le \left\|m'-m-\sum_i v_i\right\|_{L^2(Q_T)}\\
 &= \left\|z+\sum_i(w_i-v_i)\right\|_{L^2(Q_T)}\\
 &= \left\|z+\sum_i c_i\right\|_{L^2(Q_T)}\\
 &\le \|z\|_{L^2(Q_T)}+\sum_i\|c_i\|_{L^2(Q_T)}\\
 &\le \frac{C\sqrt T}{M}+\sum_i\frac{C\sqrt T}{N}\\
 &\le C(M^{-1}+N^{-1}).
\end{aligned}
\end{equation}
By \eqref{pr:average} and \eqref{pr:energy-correction},
\begin{gather*}
 \begin{aligned}
  \left\|\sum_i v_i\right\|_{L^2(Q_T)}^2 &\le \int_0^T\av{r\tr B}\,dt+C(M^{-1}+N^{-1})\\
  &\le T\|r\|_\infty\sum_i\|d_i\|_\infty^2+C(M^{-1}+N^{-1})\\
  &\le C,
 \end{aligned}\\[0.7ex]
 \|m'-m\|_{L^2(Q_T)}\le \left\|\sum_i v_i\right\|_{L^2(Q_T)}+C(M^{-1}+N^{-1})\le C.
\end{gather*}
For \(a>0\) and \(N^a\ge2\), \eqref{eq:scales} gives
\(M=\lfloor N^a\rfloor\ge N^a-1\ge N^a/2\).
Factoring the difference of squares in the triangle inequality gives
\begin{equation}\label{pr:energy-approx}
\begin{aligned}
 \MoveEqLeft[2] \left|\|m'-m\|_{L^2(Q_T)}^2-\int_0^T\av{r\tr B}\,dt\right|\\
 &\le \left|\|m'-m\|_{L^2(Q_T)}^2-\left\|\sum_i v_i\right\|_{L^2(Q_T)}^2\right|
     +\left|\left\|\sum_i v_i\right\|_{L^2(Q_T)}^2-\int_0^T\av{r\tr B}\,dt\right|\\
 &= \left(\|m'-m\|_{L^2(Q_T)}+\left\|\sum_i v_i\right\|_{L^2(Q_T)}\right)
     \left|\|m'-m\|_{L^2(Q_T)}-\left\|\sum_i v_i\right\|_{L^2(Q_T)}\right|\\
 &\quad+\left|\left\|\sum_i v_i\right\|_{L^2(Q_T)}^2-\int_0^T\av{r\tr B}\,dt\right|\\
 &\le C(M^{-1}+N^{-1})\\
 &\le C(2N^{-a}+N^{-1})\\
 &\longrightarrow 0.
\end{aligned}
\end{equation}

By the Cauchy--Schwarz inequality and \eqref{pr:rank},
\begin{align*}
 |\tr(B-S)| &= \left|\sum_{j=1}^d\mathbf e_j\cdot(B-S)\mathbf e_j\right|\\
 &\le \sum_{j=1}^d|\mathbf e_j|\,|(B-S)\mathbf e_j|\\
 &\le \sum_{j=1}^d\|B-S\|_{\op}|\mathbf e_j|^2\\
 &= d\|B-S\|_{\op}\\
 &< d\delta.
\end{align*}
Using \(r>0\) and \(\tr S>0\) from Definition \ref{def:relaxed},
\eqref{pr:energy-approx}, and \eqref{in:stress-norms}, we conclude that
\begin{equation}\label{eq:energy}
\begin{aligned}
 \lim_{N\to\infty}\|m'-m\|_{L^2(Q_T)}^2 &= \int_0^T\av{r\tr B}\,dt\\
 &= \int_0^T\av{r\tr S}\,dt+\int_0^T\av{r\tr(B-S)}\,dt\\
 &\le \|r\|_\infty\int_0^T\av{\tr S}\,dt
     +\|r\|_\infty\int_0^T\av{|\tr(B-S)|}\,dt\\
 &\le \|r\|_\infty\left(\mathcal M(S)
               +d\delta\int_0^T\int_{\T^d}1\,dx\,dt\right)\\
 &= \|r\|_\infty\bigl(\mathcal M(S)+dT\delta\bigr).
\end{aligned}
\end{equation}
\end{proof}

\subsection{The momentum residual and the positive stress}\label{sec:momentum-residual}

The symmetric tensor representing \(\partial_t w_i\) has a principal
part in the same matrix direction \(L_i\) as the viscous carrier term.
For the fields constructed in Lemma \ref{lem:mass}, define the
corresponding principal stress in the momentum residual by
\begin{equation}\label{st:leading}
 J_i=\phi_i F_i
 \biggl(\frac{g_i'}{N}a_i+\mu N |e_i|^2 g_i\frac{a_i}{r'}\biggr)L_i.
\end{equation}
The remainder from time differentiation of the \(i\)-th shear will
be denoted by \(E_{t,i}\). We estimate this tensor and the remaining
viscous stress in \(X=L_t^1C_x^0\), integrating the spatial supremum
of their operator norms. In estimates at a fixed time we suppress
the time argument of the fields inside spatial norms.

\begin{lemma}\label{lem:linear}
Fix the decomposition in Lemma \ref{lem:rank} and take the profiles of
Lemma \ref{lem:profiles} and the corrected fields of Lemma \ref{lem:mass}.
For all sufficiently large \(N\) and each \(i\), there is a smooth
periodic symmetric tensor \(E_{t,i}\) such that
\begin{gather*}
 \partial_t w_i= \Div\biggl(\frac{g_i'}N a_i\phi_i F_i L_i+E_{t,i}\biggr),\\
 \|E_{t,i}\|_X\le C\frac{MA}{N^2}(R^{1/2}+MR^{3/2})
                +C(1+N^{-1})R^{1/2}/A.
\end{gather*}
The viscous and pressure increments satisfy
\begin{align*}
 \MoveEqLeft[2] \left\|V(m'/r')-V(m/r)
           +\mu N\sum_i|e_i|^2g_i(a_i/r')\phi_iF_iL_i\right\|_X
      +\|[P(r')-P(r)]I\|_X\\
 &\le C M^{-1}+C A^{-1}(1+N^{-1})(R^{1/2}+MR^{3/2}).
\end{align*}
\end{lemma}
\begin{proof}
For sufficiently large \(N\), \eqref{pr:fixed-space} gives
\begin{gather*}
 \nabla F_i= \sqrt{2}\cos(Ne_i\cdot x)\,Ne_i= N\psi_i e_i,\\
 \nabla\psi_i= -\sqrt{2}\sin(Ne_i\cdot x)\,Ne_i= -NF_i e_i,\\
 \nabla\phi_i= \phi_R'(Mb_i\cdot x)\,Mb_i.
\end{gather*}
Applying the product rule to \eqref{eq:w} and using \eqref{pr:matrices}, we obtain
\begin{equation}\label{st:time-products}
\begin{gathered}
 \begin{aligned}
  \partial_t w_i &= \partial_t(g_i a_i)\phi_i\psi_i k_i
     +\frac{\phi_iF_i}{N}K_i\partial_t(g_i\nabla a_i)\\
  &= g_i'a_i\phi_i\psi_i k_i+\frac{g_i'}{N}\phi_iF_iK_i\nabla a_i\\
  &\quad+g_i(\partial_t a_i)\phi_i\psi_i k_i
     +\frac{g_i}{N}\phi_iF_iK_i\nabla\partial_t a_i,
 \end{aligned}\\[0.7ex]
 \begin{aligned}
  \Div\biggl(\frac{g_i'}{N}a_i\phi_iF_iL_i\biggr) &= \frac{g_i'}{N}L_i\nabla(a_i\phi_iF_i)\\
  &= \frac{g_i'}{N}\phi_iF_iL_i\nabla a_i
     +\frac{g_i'}{N}a_iF_iM\phi_R'(Mb_i\cdot x)\underbrace{L_i b_i}_{=0}\\
  &\quad+g_i'a_i\phi_i\psi_i\underbrace{L_i e_i}_{=k_i}\\
  &= \frac{g_i'}{N}\phi_iF_iL_i\nabla a_i+g_i'a_i\phi_i\psi_i k_i.
 \end{aligned}
\end{gathered}
\end{equation}
Subtracting in \eqref{st:time-products} gives
\begin{equation}\label{st:time-div}
\begin{aligned}
 \partial_t w_i-\Div\biggl(\frac{g_i'}{N}a_i\phi_iF_iL_i\biggr) &= \frac{g_i'}{N}\phi_iF_i(K_i-L_i)\nabla a_i
    +\underbrace{g_i'a_i\phi_i\psi_i k_i-g_i'a_i\phi_i\psi_i k_i}_{=0}\\
 &\quad+g_i(\partial_t a_i)\phi_i\psi_i k_i
        +\frac{g_i}{N}\phi_iF_iK_i\nabla\partial_t a_i\\
 &= \frac{g_i'}{N}\phi_iF_i(K_i-L_i)\nabla a_i
    +g_i\biggl[(\partial_t a_i)\phi_i\psi_i k_i
        +\frac{1}{N}\phi_iF_iK_i\nabla\partial_t a_i\biggr].
\end{aligned}
\end{equation}
Using \(\nabla(-\psi_i/N)=F_i e_i\), \eqref{ap:osc-div}, and periodic integration by parts, we have
\begin{gather*}
 \begin{aligned}
  \Div\biggl[-\frac{\psi_i}{N}
            D_{e_i}\Bigl(\phi_i(K_i-L_i)\nabla a_i\Bigr)\biggr] &= F_iD_{e_i}\Bigl(\phi_i(K_i-L_i)\nabla a_i\Bigr)e_i
      -\frac{\psi_i}{N}\Div D_{e_i}\Bigl(\phi_i(K_i-L_i)\nabla a_i\Bigr)\\
  &= F_i\phi_i(K_i-L_i)\nabla a_i
      -\frac{\psi_i}{N}\Div D_{e_i}\Bigl(\phi_i(K_i-L_i)\nabla a_i\Bigr),
 \end{aligned}\\[0.7ex]
 \begin{aligned}
  \frac{1}{N}\int_{\T^d}\psi_i\Div D_{e_i}
                     \Bigl(\phi_i(K_i-L_i)\nabla a_i\Bigr)\,dx &= -\frac{1}{N}\int_{\T^d}D_{e_i}\Bigl(\phi_i(K_i-L_i)\nabla a_i\Bigr)
                                    \nabla\psi_i\,dx\\
  &= \av{F_i\phi_i(K_i-L_i)\nabla a_i}.
 \end{aligned}
\end{gather*}
Using \eqref{ap:osc-inverse} and \eqref{ap:ordinary} in \eqref{st:time-div},
we obtain the following tensor, symmetric and smooth by
\eqref{eq:symmetric-maps} and Lemma \ref{lem:primitive}.
\begin{equation}\label{st:time-tensor}
\begin{gathered}
 \begin{aligned}
  E_{t,i} &= -\frac{g_i'}{N^2}\psi_iD_{e_i}\Bigl(\phi_i(K_i-L_i)\nabla a_i\Bigr)\\
  &\quad+\frac{g_i'}{N^2}\A\Bigl[
        \psi_i\Div D_{e_i}\Bigl(\phi_i(K_i-L_i)\nabla a_i\Bigr)\Bigr]\\
  &\quad+g_i\A\biggl[(\partial_t a_i)\phi_i\psi_i k_i
                      +\frac{1}{N}\phi_iF_iK_i\nabla\partial_t a_i\biggr],
 \end{aligned}\\[0.7ex]
 E_{t,i}^{\mathsf T}= E_{t,i}\in C^\infty([0,T]\times\T^d).
\end{gathered}
\end{equation}
By \eqref{pr:fixed-momentum} and spatial periodicity,
\begin{align*}
 \left\langle\partial_t w_i
        -\Div\biggl(\frac{g_i'}{N}a_i\phi_iF_iL_i\biggr)\right\rangle &= \partial_t\left[\frac{g_i}{N}
        \underbrace{\int_{\T^d}\Div(a_i\phi_iF_iK_i)\,dx}_{=0}\right]
        -\frac{g_i'}{N}\underbrace{\int_{\T^d}\Div(a_i\phi_iF_iL_i)\,dx}_{=0}\\
 &= 0.
\end{align*}
Taking the row divergence in \eqref{st:time-tensor} and applying
\eqref{ap:osc-inverse}, \eqref{ap:ordinary}, and \eqref{st:time-div}, we get
\begin{equation}\label{st:time-divergence}
\begin{gathered}
 \begin{aligned}
  \Div E_{t,i} &= \frac{g_i'}{N}\phi_iF_i(K_i-L_i)\nabla a_i
     -\frac{g_i'}{N^2}\Bigl\langle\psi_i\Div D_{e_i}
                    \Bigl(\phi_i(K_i-L_i)\nabla a_i\Bigr)\Bigr\rangle\\
  &\quad+g_i\Div\A\biggl[(\partial_t a_i)\phi_i\psi_i k_i
                  +\frac{1}{N}\phi_iF_iK_i\nabla\partial_t a_i\biggr]\\
  &= \frac{g_i'}{N}[\phi_iF_i(K_i-L_i)\nabla a_i
               -\av{\phi_iF_i(K_i-L_i)\nabla a_i}]\\
  &\quad+g_i\biggl[(\partial_t a_i)\phi_i\psi_i k_i
                 +\frac{1}{N}\phi_iF_iK_i\nabla\partial_t a_i\biggr]\\
  &\quad-g_i\biggl\langle(\partial_t a_i)\phi_i\psi_i k_i
                 +\frac{1}{N}\phi_iF_iK_i\nabla\partial_t a_i\biggr\rangle\\
  &= \partial_t w_i-\Div\biggl(\frac{g_i'}{N}a_i\phi_iF_iL_i\biggr)
     -\left\langle\partial_t w_i
            -\Div\biggl(\frac{g_i'}{N}a_i\phi_iF_iL_i\biggr)\right\rangle\\
  &= \partial_t w_i-\Div\biggl(\frac{g_i'}{N}a_i\phi_iF_iL_i\biggr),
 \end{aligned}\\[0.7ex]
 \partial_t w_i= \Div\biggl(\frac{g_i'}{N}a_i\phi_iF_iL_i+E_{t,i}\biggr).
\end{gathered}
\end{equation}

At fixed \(t\), the product rule, \eqref{eq:profile}, and \eqref{pr:slow} give
\begin{equation}\label{st:time-amplitude}
\begin{aligned}
 \|\phi_i(K_i-L_i)\nabla a_i\|_{C_x^1} &= \|\phi_i(K_i-L_i)\nabla a_i\|_\infty\\
 &\quad+\sum_{j=1}^d\biggl\|M(b_i)_j\phi_R'(Mb_i\cdot x)(K_i-L_i)\nabla a_i
                  +\phi_i(K_i-L_i)\nabla\partial_{x_j}a_i\biggr\|_\infty\\
 &\le \|K_i-L_i\|_{\op}\left(\|\phi_R\|_\infty\|\nabla a_i\|_{C_x^1}
        +M\|\phi_R'\|_\infty\|\nabla a_i\|_\infty\sum_{j=1}^d|(b_i)_j|\right)\\
 &\le C(R^{1/2}+MR^{3/2}).
\end{aligned}
\end{equation}
By \eqref{pr:fixed-space}, \eqref{eq:profile}, and \eqref{pr:slow},
\begin{equation}\label{st:time-inputs}
\begin{gathered}
 \|(\partial_t a_i)\phi_i\psi_i k_i\|_\infty\le \|\partial_t a_i\|_\infty\|\phi_R\|_\infty\sqrt{2}\,|k_i|\le CR^{1/2},\\
 \biggl\|\frac{1}{N}\phi_iF_iK_i\nabla\partial_t a_i\biggr\|_\infty\le \frac{\sqrt{2}}{N}\|\phi_R\|_\infty\|K_i\|_{\op}
                 \|\nabla\partial_t a_i\|_\infty\le \frac{C}{N}R^{1/2}.
\end{gathered}
\end{equation}
By \eqref{ap:ordinary-bound} and \eqref{ap:directional-bounds},
\begin{align*}
 \MoveEqLeft[2] \biggl\|-\psi_iD_{e_i}\Bigl(\phi_i(K_i-L_i)\nabla a_i\Bigr)
     +\A\Bigl[\psi_i\Div D_{e_i}\Bigl(\phi_i(K_i-L_i)\nabla a_i\Bigr)\Bigr]
        \biggr\|_\infty\\
 &\le \|\psi_i\|_\infty\Bigl(
         \|D_{e_i}\Bigl(\phi_i(K_i-L_i)\nabla a_i\Bigr)\|_\infty
         +C_d\|\Div D_{e_i}\Bigl(\phi_i(K_i-L_i)\nabla a_i\Bigr)\|_\infty
                      \Bigr)\\
 &\le C\|\psi_i\|_\infty\|\phi_i(K_i-L_i)\nabla a_i\|_{C_x^1}.
\end{align*}
Taking \(q=1\) in \eqref{eq:pulses} gives
\begin{align*}
 \int_0^T|g_i(t)|\,dt
 &=\frac{T}{A}\int_\R|h(y)|\,dy,\qquad
 \int_0^T|g_i'(t)|\,dt=MA\int_\R|h'(y)|\,dy.
\end{align*}
Inserting these bounds in \eqref{st:time-tensor} and using
\eqref{in:stress-norms}, \eqref{st:time-amplitude}, and \eqref{st:time-inputs}, we obtain
\begin{equation}\label{eq:time-error}
\begin{aligned}
 \|E_{t,i}\|_X &= \int_0^T\max_x\|E_{t,i}(t,x)\|_{\op}\,dt\\
 &\le \frac{C}{N^2}\int_0^T |g_i'|\,\|\psi_i\|_\infty
                    \|\phi_i(K_i-L_i)\nabla a_i\|_{C_x^1}\,dt\\
 &\quad+C\int_0^T|g_i|\left(\|(\partial_t a_i)\phi_i\psi_i k_i\|_\infty
        +\biggl\|\frac{1}{N}\phi_iF_iK_i\nabla\partial_t a_i\biggr\|_\infty\right)\,dt\\
 &\le \frac{C}{N^2}(R^{1/2}+MR^{3/2})\int_0^T|g_i'|\,dt
       +C(1+N^{-1})R^{1/2}\int_0^T|g_i|\,dt\\
 &\le C\frac{MA}{N^2}(R^{1/2}+MR^{3/2})
        +C\frac{1+N^{-1}}{A}R^{1/2}.
\end{aligned}
\end{equation}

Using \eqref{eq:w} and \(\nabla\psi_i=-NF_i e_i\), we have
\begin{equation}\label{st:gradient}
\begin{aligned}
 \nabla(v_i/r') &= g_i k_i\otimes\nabla\Bigl((a_i/r')\phi_i\psi_i\Bigr)\\
 &= g_i k_i\otimes\Bigl[\phi_i\psi_i\nabla(a_i/r')
           +(a_i/r')\psi_i\nabla\phi_i+(a_i/r')\phi_i\nabla\psi_i\Bigr]\\
 &= g_i\phi_i\psi_i k_i\otimes\nabla(a_i/r')
    +g_i(a_i/r')\psi_i k_i\otimes\nabla\phi_i\\
 &\quad-Ng_i(a_i/r')\phi_iF_i k_i\otimes e_i.
\end{aligned}
\end{equation}
Taking the trace in \eqref{st:gradient} and using Lemma \ref{lem:rank} gives
\begin{equation}\label{st:shear-divergence}
\begin{aligned}
 \Div(v_i/r') &= \tr\nabla(v_i/r')\\
 &= g_i\phi_i\psi_i\,k_i\cdot\nabla(a_i/r')
    +g_i(a_i/r')\psi_i M\phi_R'(Mb_i\cdot x)\underbrace{(k_i\cdot b_i)}_{=0}\\
 &\quad-Ng_i(a_i/r')\phi_iF_i\underbrace{(k_i\cdot e_i)}_{=0}\\
 &= g_i\phi_i\psi_i\,k_i\cdot\nabla(a_i/r').
\end{aligned}
\end{equation}
Substituting \eqref{st:gradient} and \eqref{st:shear-divergence} into
\eqref{eq:operator} and using \eqref{pr:fixed-matrices}, we obtain
\begin{equation}\label{st:shear-viscosity}
\begin{aligned}
 \MoveEqLeft[2] V(v_i/r')+\mu N|e_i|^2g_i(a_i/r')\phi_iF_iL_i\\
 &= \mu\biggl[\nabla(v_i/r')+\bigl(\nabla(v_i/r')\bigr)^{\mathsf T}\biggr]
     +\lambda\Div(v_i/r')I+\mu N|e_i|^2g_i(a_i/r')\phi_iF_iL_i\\
 &= \mu Ng_i(a_i/r')\phi_iF_i
        \underbrace{\Bigl(|e_i|^2L_i-k_i\otimes e_i-e_i\otimes k_i\Bigr)}_{=0}\\
 &\quad+\mu g_i\phi_i\psi_i
        \Bigl[k_i\otimes\nabla(a_i/r')+\nabla(a_i/r')\otimes k_i\Bigr]\\
 &\quad+\mu g_i(a_i/r')\psi_i
        \Bigl[k_i\otimes\nabla\phi_i+\nabla\phi_i\otimes k_i\Bigr]\\
 &\quad+\lambda g_i\phi_i\psi_i\,[k_i\cdot\nabla(a_i/r')]I.
\end{aligned}
\end{equation}
By \eqref{pr:density-error}, \eqref{pr:density}, \eqref{pr:slow}, and \eqref{eq:profile},
\begin{equation}\label{st:shear-coefficients}
\begin{gathered}
 \|a_i/r'\|_\infty\le \frac{\|a_i\|_\infty}{\min r'}\le \frac{2\|a_i\|_\infty}{\min r}\le C,\\[0.7ex]
 \begin{aligned}
  \|\nabla(a_i/r')\|_\infty &= \biggl\|\frac{\nabla a_i}{r'}-\frac{a_i\nabla r'}{(r')^2}\biggr\|_\infty\\
  &\le \frac{2\|\nabla a_i\|_\infty}{\min r}
      +\frac{4\|a_i\|_\infty}{(\min r)^2}
         \bigl(\|\nabla r\|_\infty+\|\nabla(r'-r)\|_\infty\bigr)\\
  &\le C,
 \end{aligned}\\[0.7ex]
 \|\nabla\phi_i\|_\infty= M|b_i|\sup_x|\phi_R'(Mb_i\cdot x)|\le M|b_i|\|\phi_R'\|_\infty\le CMR^{3/2}.
\end{gathered}
\end{equation}
Using \(\|v\otimes w\|_{\op}=|v|\,|w|\), \(|k_i|=1\), and
\eqref{st:shear-coefficients} in \eqref{st:shear-viscosity}, we get
\begin{equation}\label{st:shear-gradient-cost}
\begin{aligned}
 \|V(v_i/r')+\mu N|e_i|^2g_i(a_i/r')\phi_iF_iL_i\|_\infty &\le (2\mu+|\lambda|)|g_i|\|\phi_i\|_\infty\|\psi_i\|_\infty
                              \|\nabla(a_i/r')\|_\infty\\
 &\quad+2\mu|g_i|\|a_i/r'\|_\infty\|\psi_i\|_\infty\|\nabla\phi_i\|_\infty\\
 &\le C|g_i|R^{1/2}+C|g_i|MR^{3/2}.
\end{aligned}
\end{equation}

Differentiating the corrector in \eqref{eq:w} and using \(\nabla F_i=N\psi_i e_i\), we obtain
\begin{equation}\label{st:corrector-product}
\begin{aligned}
 \nabla(c_i/r') &= \frac{g_i}{N}\nabla\biggl(\phi_iF_i\frac{K_i\nabla a_i}{r'}\biggr)\\
 &= \frac{g_i}{N}\frac{K_i\nabla a_i}{r'}\otimes
              (F_i\nabla\phi_i+\phi_i\nabla F_i)
    +\frac{g_i}{N}\phi_iF_i\nabla\biggl(\frac{K_i\nabla a_i}{r'}\biggr)\\
 &= \frac{g_i}{N}F_i\frac{K_i\nabla a_i}{r'}\otimes\nabla\phi_i
    +g_i\phi_i\psi_i\frac{K_i\nabla a_i}{r'}\otimes e_i\\
 &\quad+\frac{g_i}{N}\phi_iF_i
    \biggl(\frac{K_i\nabla^2a_i}{r'}
          -\frac{(K_i\nabla a_i)\otimes\nabla r'}{(r')^2}\biggr).
\end{aligned}
\end{equation}
Taking spatial suprema in \eqref{st:corrector-product} and using
\eqref{pr:density}, \eqref{pr:slow}, and \eqref{st:shear-coefficients} gives
\begin{equation}\label{st:corrector-grad}
\begin{aligned}
 \|\nabla(c_i/r')\|_\infty &\le \frac{|g_i|}{N}\|K_i\|_{\op}\frac{\|\nabla a_i\|_\infty}{\min r'}
        \bigl(\|F_i\|_\infty\|\nabla\phi_i\|_\infty
               +N|e_i|\|\phi_i\|_\infty\|\psi_i\|_\infty\bigr)\\
 &\quad+\frac{|g_i|}{N}\|\phi_i\|_\infty\|F_i\|_\infty\|K_i\|_{\op}
        \biggl(\frac{\|\nabla^2a_i\|_\infty}{\min r'}
          +\frac{\|\nabla a_i\|_\infty\|\nabla r'\|_\infty}{(\min r')^2}\biggr)\\
 &\le \frac{C|g_i|}{N}\biggl(MR^{3/2}+NR^{1/2}+R^{1/2}\biggr)\\
 &= C|g_i|\biggl[R^{1/2}+N^{-1}(MR^{3/2}+R^{1/2})\biggr].
\end{aligned}
\end{equation}
For the slow velocity, the quotient rule gives
\begin{gather*}
 \frac{m+z}{r'}-\frac{m}{r}= \frac{rz+(r-r')m}{rr'}= \frac{z+(r-r')m/r}{r'},\\[0.7ex]
 \begin{aligned}
  \partial_{x_j}\biggl(\frac{m+z}{r'}-\frac{m}{r}\biggr) &= \frac{\partial_{x_j}z+\partial_{x_j}(r-r')\,m/r
                     +(r-r')\partial_{x_j}(m/r)}{r'}\\
  &\quad-\frac{\partial_{x_j}r'}{(r')^2}\bigl[z+(r-r')m/r\bigr].
 \end{aligned}
\end{gather*}
Summing the spatial suprema and using \eqref{pr:density-error} and \eqref{pr:density}, we get
\begin{equation}\label{st:slow-velocity}
\begin{aligned}
 \biggl\|\frac{m+z}{r'}-\frac mr\biggr\|_{C_x^1} &\le \left(\frac{1}{\min r'}+
        \frac{\sum_{j=1}^d\|\partial_{x_j}r'\|_\infty}{(\min r')^2}\right)
        \Bigl(\|z\|_{C_x^1}+\|m/r\|_{C_x^1}\|r-r'\|_{C_x^1}\Bigr)\\
 &\le C\Bigl(\|z\|_{C_x^1}+\|r'-r\|_{C_x^1}\Bigr)\\
 &\le CM^{-1}.
\end{aligned}
\end{equation}

By \eqref{eq:operator},
\begin{gather*}
 |\Div v|= \left|\sum_{j=1}^d\mathbf e_j\cdot(\nabla v)\mathbf e_j\right|\le \sum_{j=1}^d|\mathbf e_j|^2\|\nabla v\|_{\op}= d\|\nabla v\|_{\op},\\
 \|V(v)\|_\infty\le \mu\biggl(\|\nabla v\|_\infty+\|(\nabla v)^{\mathsf T}\|_\infty\biggr)
        +|\lambda|\|\Div v\|_\infty\le (2\mu+d|\lambda|)\|\nabla v\|_\infty.
\end{gather*}
Inserting \eqref{eq:w} and using \eqref{st:shear-gradient-cost},
\eqref{st:corrector-grad}, \eqref{st:slow-velocity}, and \eqref{eq:pulses}, we obtain
\begin{equation}\label{eq:visc-error}
\begin{aligned}
 \MoveEqLeft[2] \left\|V(m'/r')-V(m/r)
        +\mu N\sum_i |e_i|^2g_i(a_i/r')\phi_iF_iL_i\right\|_X\\
 &= \int_0^T\biggl\|V\biggl(\frac{m+z}{r'}-\frac mr\biggr)
           +\sum_i V(c_i/r')\\
 &\quad+\sum_i\Bigl[V(v_i/r')+
               \mu N |e_i|^2g_i(a_i/r')\phi_iF_iL_i\Bigr]\biggr\|_\infty\,dt\\
 &\le (2\mu+d|\lambda|)\int_0^T
        \left(\biggl\|\frac{m+z}{r'}-\frac mr\biggr\|_{C_x^1}
                     +\sum_i\|\nabla(c_i/r')\|_\infty\right)\,dt\\
 &\quad+\sum_i\int_0^T
       \|V(v_i/r')+\mu N |e_i|^2g_i(a_i/r')\phi_iF_iL_i\|_\infty\,dt\\
 &\le \frac{CT}{M}
      +C\sum_i\biggl[2R^{1/2}+MR^{3/2}
                 +N^{-1}(MR^{3/2}+R^{1/2})\biggr]\int_0^T |g_i|\,dt\\
 &\le CM^{-1}+CA^{-1}(1+N^{-1})(R^{1/2}+MR^{3/2}).
\end{aligned}
\end{equation}

For \(0\le\theta\le1\), \eqref{pr:density} and the fundamental theorem of calculus give
\begin{gather*}
 \tfrac12\min r\le (1-\theta)r+\theta r'\le 2\max r,\\[0.7ex]
 \begin{aligned}
  P(r')-P(r) &= \bigl[P(r+\theta(r'-r))\bigr]_{\theta=0}^{\theta=1}\\
  &= \int_0^1\frac{d}{d\theta}P\bigl(r+\theta(r'-r)\bigr)\,d\theta\\
  &= (r'-r)\int_0^1 P'\bigl((1-\theta)r+\theta r'\bigr)\,d\theta.
 \end{aligned}
\end{gather*}
Using \eqref{eq:coefficients}, \eqref{in:stress-norms}, and \eqref{pr:density-error}, we obtain
\begin{equation}\label{st:pressure}
\begin{aligned}
 \|[P(r')-P(r)]I\|_X &= \int_0^T\max_x |P(r')-P(r)|\,\|I\|_{\op}\,dt\\
 &= \int_0^T\max_x\left|(r'-r)\int_0^1
                   P'\bigl((1-\theta)r+\theta r'\bigr)\,d\theta\right|\,dt\\
 &\le \max_{[\frac12\min r,\,2\max r]}|P'|
          \int_0^T\|r'-r\|_\infty\left(\int_0^1 1\,d\theta\right)\,dt\\
 &\le T\max_{[\frac12\min r,\,2\max r]}|P'|\,
                   \|r'-r\|_{\ct\cx^0}\\
 &\le CM^{-1}.
\end{aligned}
\end{equation}
Adding \eqref{eq:visc-error} and \eqref{st:pressure} gives
\begin{align*}
 \MoveEqLeft[2] \left\|V(m'/r')-V(m/r)
        +\mu N\sum_i |e_i|^2g_i(a_i/r')\phi_iF_iL_i\right\|_X
        +\|[P(r')-P(r)]I\|_X\\
 &\le CM^{-1}+CA^{-1}(1+N^{-1})(R^{1/2}+MR^{3/2})+CM^{-1}\\
 &\le CM^{-1}+CA^{-1}(1+N^{-1})(R^{1/2}+MR^{3/2}).
\end{align*}
\end{proof}

The principal shear square carries two spatial oscillations and one time
oscillation. We denote by \(E_{o,i}\) the symmetric tensor used to
recover the divergence of the spatially oscillating part of the \(i\)-th square.
The correction \(z\) removes the remaining time oscillation without
projecting the momentum equation.

\begin{lemma}\label{lem:flux}
Let the amplitudes and directions be fixed as in \eqref{pr:rank}, and
let \(r',m',z\) and the profiles be those of Lemmas \ref{lem:mass}
and \ref{lem:profiles}. For all sufficiently large \(N\), each direction
admits a smooth periodic symmetric tensor \(E_{o,i}\) with
\begin{gather*}
 \Div E_{o,i}= g_i^2\Div[B_i(\phi_i^2\psi_i^2-1)],\\
 \|E_{o,i}\|_X\le C\Bigl((R+MR^2)/N+M^{-1}\Bigr).
\end{gather*}
The flux after subtracting the principal squares satisfies
\[
 \left\|\frac{m'\otimes m'}{r'}-\frac{m\otimes m}{r}
                 -\sum_i g_i^2B_i\phi_i^2\psi_i^2\right\|_X
 \le C(M^{-1}+R^{1/2}/A+R/N+R/N^2).
\]
The time derivative of the slow correction satisfies
\[
 \partial_t z+\sum_i(g_i^2-1)\Div B_i
            =-\Div\left(\sum_i H_i\partial_tB_i\right).
\]
\end{lemma}
\begin{proof}
For sufficiently large \(N\), \(M,R\ge1\) by \eqref{eq:scales}.
Using \eqref{eq:z}, \eqref{eq:w}, \eqref{pr:rank}, and the disjoint pulse
supports in Lemma \ref{lem:profiles}, we have
\begin{gather*}
 \frac{v_i\otimes v_i}{r'}= g_i^2\phi_i^2\psi_i^2\frac{(\sqrt{r'}\,d_i)^2}{r'}\,k_i\otimes k_i= g_i^2 B_i\phi_i^2\psi_i^2,\\
 w_i\otimes w_j= \frac{\underbrace{g_i g_j}_{=0}}{N^2}
     \Div(a_i\phi_iF_iK_i)\otimes\Div(a_j\phi_jF_jK_j)= 0\\
 (i\ne j),\\[0.7ex]
 \begin{aligned}
  w_i\otimes w_i-v_i\otimes v_i &= (v_i+c_i)\otimes(v_i+c_i)-v_i\otimes v_i\\
  &= v_i\otimes c_i+c_i\otimes v_i+c_i\otimes c_i.
 \end{aligned}
\end{gather*}
Expanding \eqref{pr:fixed-momentum}, we obtain
\begin{equation}\label{st:flux-expansion}
\begin{aligned}
 \MoveEqLeft[2] \frac{m'\otimes m'}{r'}-\frac{m\otimes m}{r}
                   -\sum_i g_i^2 B_i\phi_i^2\psi_i^2\\
 &= \frac{(m+z+\sum_i w_i)\otimes(m+z+\sum_j w_j)}{r'}
       -\frac{m\otimes m}{r}-\frac{1}{r'}\sum_i v_i\otimes v_i\\
 &= \frac{(m+z)\otimes(m+z)}{r'}-\frac{m\otimes m}{r}
       +\frac{1}{r'}\sum_i\bigl[(m+z)\otimes w_i+w_i\otimes(m+z)\bigr]\\
 &\quad+\frac{1}{r'}\left(\sum_{i,j}w_i\otimes w_j-\sum_i v_i\otimes v_i\right)\\
 &= \underbrace{\biggl(\frac{1}{r'}-\frac{1}{r}\biggr)}_{=(r-r')/(rr')}\,m\otimes m
       +\frac{m\otimes z+z\otimes m+z\otimes z}{r'}\\
 &\quad+\sum_i\frac{(m+z)\otimes w_i+w_i\otimes(m+z)}{r'}
       +\sum_i\frac{v_i\otimes c_i+c_i\otimes v_i+c_i\otimes c_i}{r'}.
\end{aligned}
\end{equation}
Using \(\|v\otimes w\|_{\op}=|v|\,|w|\), \eqref{in:stress-norms},
\eqref{pr:density}, and \eqref{pr:density-error}, we get
\begin{equation}\label{st:slow-flux}
\begin{gathered}
 \begin{aligned}
  \biggl\|\frac{r-r'}{rr'}m\otimes m\biggr\|_X &= \int_0^T\max_x\frac{|r'-r|\,|m|^2}{rr'}\,dt\\
  &\le \frac{2\|m\|_{\ct\cx^0}^2}{(\min r)^2}\int_0^T\|r'(t)-r(t)\|_\infty\,dt\\
  &\le \frac{2T\|m\|_{\ct\cx^0}^2}{(\min r)^2}\|r'-r\|_{\ct\cx^0}\\
  &\le CM^{-1},
 \end{aligned}\\[0.7ex]
 \begin{aligned}
  \biggl\|\frac{m\otimes z+z\otimes m+z\otimes z}{r'}\biggr\|_X &= \int_0^T\max_x\frac{\|m\otimes z+z\otimes m+z\otimes z\|_{\op}}{r'}\,dt\\
  &\le \frac{2}{\min r}\int_0^T
         \Bigl(2\|m(t)\|_\infty\|z(t)\|_\infty+\|z(t)\|_\infty^2\Bigr)\,dt\\
  &\le CT(M^{-1}+M^{-2})\\
  &\le CM^{-1}.
 \end{aligned}
\end{gathered}
\end{equation}
By \eqref{pr:spatial-products} and \eqref{eq:pulses} at \(q=1,2\),
\begin{gather*}
 \|v_i(t)\|_\infty= |g_i(t)|\,\|a_i\phi_i\psi_i k_i\|_\infty\le C|g_i(t)|R^{1/2},\\
 \|c_i(t)\|_\infty= \frac{|g_i(t)|}{N}\|\phi_iF_iK_i\nabla a_i\|_\infty\le \frac{C|g_i(t)|R^{1/2}}{N},\\
 \int_0^T |g_i(t)|\,dt= \|g_i\|_{L_t^1}= \frac{T}{A}\int_\R|h(y)|\,dy\le \frac{C}{A},\\
 \int_0^T g_i(t)^2\,dt= \|g_i\|_{L_t^2}^2= T\int_\R h(y)^2\,dy= T.
\end{gather*}
Substituting \(w_i=v_i+c_i\) and using \eqref{pr:density-error}, we obtain
\begin{equation}\label{st:mixed-flux}
\begin{aligned}
 \biggl\|\frac{(m+z)\otimes w_i+w_i\otimes(m+z)}{r'}\biggr\|_X &= \int_0^T\max_x\frac{\|(m+z)\otimes w_i+w_i\otimes(m+z)\|_{\op}}{r'}\,dt\\
 &\le \frac{2(\|m\|_{\ct\cx^0}+\|z\|_{\ct\cx^0})}{\min r'}
        \int_0^T\bigl(\|v_i(t)\|_\infty+\|c_i(t)\|_\infty\bigr)\,dt\\
 &\le CR^{1/2}(1+N^{-1})\int_0^T|g_i(t)|\,dt\\
 &\le C\frac{R^{1/2}}{A}.
\end{aligned}
\end{equation}
For the two products containing \(c_i\), we have
\begin{equation}\label{st:corrector-flux}
\begin{gathered}
 \begin{aligned}
  \biggl\|\frac{v_i\otimes c_i+c_i\otimes v_i}{r'}\biggr\|_X &= \int_0^T\max_x\frac{\|v_i\otimes c_i+c_i\otimes v_i\|_{\op}}{r'}\,dt\\
  &\le \frac{2}{\min r'}\int_0^T\|v_i(t)\|_\infty\|c_i(t)\|_\infty\,dt\\
  &\le C\int_0^T |g_i(t)|R^{1/2}\frac{|g_i(t)|R^{1/2}}{N}\,dt\\
  &= \frac{CR}{N}\int_0^T g_i(t)^2\,dt\\
  &= \frac{CTR}{N},
 \end{aligned}\\[0.7ex]
 \begin{aligned}
  \biggl\|\frac{c_i\otimes c_i}{r'}\biggr\|_X &= \int_0^T\max_x\frac{|c_i|^2}{r'}\,dt\\
  &\le \frac{1}{\min r'}\int_0^T\|c_i(t)\|_\infty^2\,dt\\
  &\le C\int_0^T\biggl(\frac{|g_i(t)|R^{1/2}}{N}\biggr)^2\,dt\\
  &= \frac{CR}{N^2}\int_0^T g_i(t)^2\,dt\\
  &= \frac{CTR}{N^2}.
 \end{aligned}
\end{gathered}
\end{equation}
For fixed \(T\) and the finite family in \eqref{pr:rank},
\eqref{st:flux-expansion}, \eqref{st:slow-flux}, \eqref{st:mixed-flux},
and \eqref{st:corrector-flux} give
\begin{equation}\label{eq:conv-error}
\begin{aligned}
 \left\|\frac{m'\otimes m'}{r'}-\frac{m\otimes m}{r}
                  -\sum_i g_i^2B_i\phi_i^2\psi_i^2\right\|_X &\le \biggl\|\frac{r-r'}{rr'}m\otimes m\biggr\|_X
      +\biggl\|\frac{m\otimes z+z\otimes m+z\otimes z}{r'}\biggr\|_X\\
 &\quad+\sum_i\biggl\|\frac{(m+z)\otimes w_i+w_i\otimes(m+z)}{r'}\biggr\|_X\\
 &\quad+\sum_i\left(\biggl\|\frac{v_i\otimes c_i+c_i\otimes v_i}{r'}\biggr\|_X
                     +\biggl\|\frac{c_i\otimes c_i}{r'}\biggr\|_X\right)\\
 &\le CM^{-1}+\sum_i C\biggl(\frac{R^{1/2}}{A}+\frac{TR}{N}+\frac{TR}{N^2}\biggr)\\
 &\le C\biggl(M^{-1}+\frac{R^{1/2}}{A}+\frac{R}{N}+\frac{R}{N^2}\biggr).
\end{aligned}
\end{equation}

By \eqref{pr:fixed-space} and the orthogonality in Lemma \ref{lem:rank},
\begin{gather*}
 k_i\cdot\nabla\phi_i= M\phi_R'(Mb_i\cdot x)(k_i\cdot b_i)= 0,\\
 k_i\cdot\nabla\psi_i= -\sqrt{2}N\sin(Ne_i\cdot x)(k_i\cdot e_i)= 0.
\end{gather*}
Applying the product rule to \(B_i=d_i^2 k_i\otimes k_i\) in \eqref{pr:rank} gives
\begin{equation}\label{eq:quad}
\begin{aligned}
 \Div[B_i(\phi_i^2\psi_i^2-1)] &= (\Div B_i)(\phi_i^2\psi_i^2-1)+B_i\nabla(\phi_i^2\psi_i^2)\\
 &= (\Div B_i)(\phi_i^2\psi_i^2-1)
     +2d_i^2 k_i\bigl[\phi_i\psi_i^2(k_i\cdot\nabla\phi_i)
                      +\phi_i^2\psi_i(k_i\cdot\nabla\psi_i)\bigr]\\
 &= (\Div B_i)(\phi_i^2\psi_i^2-\phi_i^2+\phi_i^2-1)\\
 &= (\Div B_i)\phi_i^2(\psi_i^2-1)+(\Div B_i)(\phi_i^2-1).
\end{aligned}
\end{equation}
Using \eqref{pr:fixed-space}, \eqref{pr:bump}, and \eqref{eq:profile}, we have
\begin{equation}\label{st:primitive-gradients}
\begin{gathered}
 \nabla\biggl(\frac{\sin(2Ne_i\cdot x)}{2N}\biggr)= \frac{\cos(2Ne_i\cdot x)}{2N}\,2Ne_i= \bigl(2\cos^2(Ne_i\cdot x)-1\bigr)e_i= (\psi_i^2-1)e_i,\\[0.7ex]
 \begin{aligned}
  G_R(y+2\pi)-G_R(y) &= \int_y^{y+2\pi}\bigl(\phi_R(\theta)^2-1\bigr)\,d\theta\\
  &= \int_{-\pi}^{\pi}\bigl(\phi_R(\theta)^2-1\bigr)\,d\theta\\
  &= 2\pi\bigl(\av{\phi_R^2}-1\bigr)\\
  &= 0,
 \end{aligned}\\[0.7ex]
 \nabla\biggl(\frac{G_R(Mb_i\cdot x)}{M}\biggr)= \frac{G_R'(Mb_i\cdot x)}{M}\,Mb_i= \bigl(\phi_R(Mb_i\cdot x)^2-1\bigr)b_i= (\phi_i^2-1)b_i.
\end{gathered}
\end{equation}
Using \eqref{st:primitive-gradients}, the contraction in \eqref{ap:osc-div},
and periodic integration by parts for \(2Ne_i,Mb_i\in\Z^d\), we obtain
\begin{equation}\label{st:carrier-product}
\begin{gathered}
 \begin{aligned}
  \MoveEqLeft[2] \Div\biggl[\frac{\sin(2Ne_i\cdot x)}{2N}
                         D_{e_i}\Bigl((\Div B_i)\phi_i^2\Bigr)\biggr]\\
  &= D_{e_i}\Bigl((\Div B_i)\phi_i^2\Bigr)
            \nabla\biggl(\frac{\sin(2Ne_i\cdot x)}{2N}\biggr)
     +\frac{\sin(2Ne_i\cdot x)}{2N}\Div D_{e_i}\Bigl((\Div B_i)\phi_i^2\Bigr)\\
  &= (\Div B_i)\phi_i^2(\psi_i^2-1)
     +\frac{\sin(2Ne_i\cdot x)}{2N}\Div D_{e_i}\Bigl((\Div B_i)\phi_i^2\Bigr),
 \end{aligned}\\[0.7ex]
 \begin{aligned}
  \MoveEqLeft[2] \frac{1}{2N}\int_{\T^d}\sin(2Ne_i\cdot x)
                           \Div D_{e_i}\Bigl((\Div B_i)\phi_i^2\Bigr)\,dx\\
  &= -\int_{\T^d}(\psi_i^2-1)D_{e_i}\Bigl((\Div B_i)\phi_i^2\Bigr)e_i\,dx\\
  &= -\av{(\Div B_i)\phi_i^2(\psi_i^2-1)}.
 \end{aligned}
\end{gathered}
\end{equation}
In the \(b_i\) direction, \eqref{st:primitive-gradients} and periodic integration by parts give
\begin{equation}\label{st:envelope-product}
\begin{gathered}
 \begin{aligned}
  \Div\biggl[\frac{G_R(Mb_i\cdot x)}{M}D_{b_i}(\Div B_i)\biggr] &= D_{b_i}(\Div B_i)\nabla\biggl(\frac{G_R(Mb_i\cdot x)}{M}\biggr)
        +\frac{G_R(Mb_i\cdot x)}{M}\Div D_{b_i}(\Div B_i)\\
  &= (\Div B_i)(\phi_i^2-1)+\frac{G_R(Mb_i\cdot x)}{M}\Div D_{b_i}(\Div B_i),
 \end{aligned}\\[0.7ex]
 \begin{aligned}
  \frac{1}{M}\int_{\T^d}G_R(Mb_i\cdot x)\Div D_{b_i}(\Div B_i)\,dx &= -\int_{\T^d}(\phi_i^2-1)D_{b_i}(\Div B_i)b_i\,dx\\
  &= -\av{(\Div B_i)(\phi_i^2-1)}.
 \end{aligned}
\end{gathered}
\end{equation}
With the symmetric maps in \eqref{eq:symmetric-maps} and the time regularity in
Lemma \ref{lem:primitive}, take
\begin{gather*}
 \begin{aligned}
  E_{o,i} &= \frac{g_i^2}{2N}\sin(2Ne_i\cdot x)D_{e_i}\Bigl((\Div B_i)\phi_i^2\Bigr)\\
  &\quad-\frac{g_i^2}{2N}\A\Bigl[\sin(2Ne_i\cdot x)
                                \Div D_{e_i}\Bigl((\Div B_i)\phi_i^2\Bigr)\Bigr]\\
  &\quad+\frac{g_i^2}{M}G_R(Mb_i\cdot x)D_{b_i}(\Div B_i)
         -\frac{g_i^2}{M}\A[G_R(Mb_i\cdot x)\Div D_{b_i}(\Div B_i)],
 \end{aligned}\\[0.7ex]
 E_{o,i}^{\mathsf T}= E_{o,i}\in C^\infty([0,T]\times\T^d).
\end{gather*}
Using \(f-\Div\A f=\av f\) from \eqref{ap:ordinary} in
\eqref{st:carrier-product} and \eqref{st:envelope-product}, then using
\eqref{eq:quad} and spatial periodicity, we get
\begin{equation}\label{st:quadratic-divergence}
\begin{aligned}
 \Div E_{o,i} &= g_i^2\bigl[(\Div B_i)\phi_i^2(\psi_i^2-1)+(\Div B_i)(\phi_i^2-1)\bigr]\\
 &\quad+\frac{g_i^2}{2N}\av{\sin(2Ne_i\cdot x)\Div D_{e_i}\Bigl((\Div B_i)\phi_i^2\Bigr)}
        +\frac{g_i^2}{M}\av{G_R(Mb_i\cdot x)\Div D_{b_i}(\Div B_i)}\\
 &= g_i^2\bigl[(\Div B_i)\phi_i^2(\psi_i^2-1)
                          -\av{(\Div B_i)\phi_i^2(\psi_i^2-1)}\bigr]\\
 &\quad+g_i^2\bigl[(\Div B_i)(\phi_i^2-1)-\av{(\Div B_i)(\phi_i^2-1)}\bigr]\\
 &= g_i^2\Div[B_i(\phi_i^2\psi_i^2-1)]
        -g_i^2\underbrace{\int_{\T^d}\Div[B_i(\phi_i^2\psi_i^2-1)]\,dx}_{=0}\\
 &= g_i^2\Div[B_i(\phi_i^2\psi_i^2-1)].
\end{aligned}
\end{equation}

For the fixed smooth \(B_i\) in \eqref{pr:rank}, \eqref{pr:fixed-space}
and \eqref{eq:profile} give, at each \(t\),
\begin{equation}\label{st:quadratic-amplitude}
\begin{aligned}
 \|(\Div B_i)\phi_i^2\|_{C_x^1} &= \|(\Div B_i)\phi_i^2\|_\infty
    +\sum_{j=1}^d\biggl\|\phi_i^2\partial_{x_j}\Div B_i
        +2M(b_i)_j\phi_i\phi_R'(Mb_i\cdot x)\Div B_i\biggr\|_\infty\\
 &\le \|\phi_R\|_\infty^2\|\Div B_i\|_{C_x^1}
      +2M\|\phi_R\|_\infty\|\phi_R'\|_\infty\|\Div B_i\|_\infty
                              \sum_{j=1}^d|(b_i)_j|\\
 &\le C\biggl((R^{1/2})^2+MR^{1/2}R^{3/2}\biggr)\\
 &= C(R+MR^2).
\end{aligned}
\end{equation}
Applying \eqref{ap:ordinary-bound} and \eqref{ap:directional-bounds} to \(E_{o,i}\),
then using \eqref{st:quadratic-amplitude}, \eqref{pr:envprimitive}, and
\eqref{eq:pulses} at \(q=2\), we obtain
\begin{equation}\label{eq:osc-error}
\begin{aligned}
 \|E_{o,i}\|_X &= \int_0^T\max_x\|E_{o,i}(t,x)\|_{\op}\,dt\\
 &\le \frac{\|\sin(2Ne_i\cdot x)\|_\infty}{2N}\int_0^Tg_i^2\Bigl(
        \|D_{e_i}\Bigl((\Div B_i)\phi_i^2\Bigr)\|_\infty
        +C_d\|\Div D_{e_i}\Bigl((\Div B_i)\phi_i^2\Bigr)\|_\infty\Bigr)\,dt\\
 &\quad+\frac{\|G_R\|_\infty}{M}\int_0^Tg_i^2
        (\|D_{b_i}(\Div B_i)\|_\infty
                          +C_d\|\Div D_{b_i}(\Div B_i)\|_\infty)\,dt\\
 &\le C\int_0^Tg_i^2\biggl(
        \frac{\|(\Div B_i)\phi_i^2\|_{C_x^1}}{2N}
                 +\frac{4\pi}{M}\|\Div B_i\|_{C_x^1}\biggr)\,dt\\
 &\le \biggl(\frac{C(R+MR^2)}{2N}+\frac{C}{M}\biggr)\int_0^Tg_i(t)^2\,dt\\
 &= T\biggl(\frac{C(R+MR^2)}{2N}+\frac{C}{M}\biggr)\\
 &\le C\biggl(\frac{R+MR^2}{N}+M^{-1}\biggr).
\end{aligned}
\end{equation}

Since \(H_i=H_i(t)\), differentiating \eqref{eq:z} and using \eqref{pr:fixed-time} gives
\begin{equation}\label{st:clock-cancellation}
\begin{aligned}
 \partial_t z+\sum_i(g_i^2-1)\Div B_i &= -\sum_i\partial_t\Bigl(H_i\Div B_i\Bigr)+\sum_i(g_i^2-1)\Div B_i\\
 &= \sum_i\left[g_i(t)^2-1
       -\frac{d}{dt}\int_0^t\bigl(g_i(t')^2-1\bigr)\,dt'\right]\Div B_i
       -\sum_i H_i\,\partial_t\Div B_i\\
 &= -\sum_i H_i\,\Div(\partial_t B_i)\\
 &= -\Div\left(\sum_i H_i\partial_t B_i\right).
\end{aligned}
\end{equation}
Using \eqref{st:clock-cancellation} and \(B=\sum_i B_i\) from \eqref{pr:rank}, we find
\begin{equation}\label{eq:cancel}
\begin{aligned}
 -\Div S+\partial_t z+\sum_i g_i^2\Div B_i &= -\Div S+\sum_i\Div B_i+\partial_t z+\sum_i(g_i^2-1)\Div B_i\\
 &= \Div(B-S)-\Div\left(\sum_i H_i\partial_t B_i\right)\\
 &= \Div\left(B-S-\sum_i H_i\partial_t B_i\right).
\end{aligned}
\end{equation}
By \eqref{pr:rank}, \(\partial_t B_i=2d_i(\partial_t d_i)k_i\otimes k_i\).
Using \eqref{in:stress-norms} and \eqref{pr:clock}, we conclude that
\begin{equation}\label{st:slow-remainder}
\begin{aligned}
 \left\|B-S-\sum_i H_i\partial_t B_i\right\|_X &= \int_0^T\max_x\left\|B-S-\sum_i H_i\partial_t B_i\right\|_{\op}\,dt\\
 &\le \int_0^T\max_x\|B-S\|_{\op}\,dt
     +\sum_i\int_0^T|H_i(t)|\max_x\|\partial_t B_i\|_{\op}\,dt\\
 &\le \int_0^T\delta\,dt+\frac{2T}{M}\sum_i\int_0^T
          2\|d_i(t)\|_\infty\|\partial_t d_i(t)\|_\infty |k_i|^2\,dt\\
 &\le T\delta+\frac{4T^2}{M}\sum_i\|d_i\|_{\ct\cx^0}
                                 \|\partial_t d_i\|_{\ct\cx^0}\\
 &\le T\delta+\frac{C}{M}.
\end{aligned}
\end{equation}
\end{proof}

The fixed pressure law requires an estimate of the entire vector
residual. The tensor \(B-S\) in \eqref{eq:cancel} already has the uniform
bound \eqref{pr:rank}, so the residual estimate requires no smallness
of its spatial derivatives.

\begin{lemma}\label{lem:residual}
Let \((r,m,S)\) be a relaxed triple as in Definition \ref{def:relaxed},
choose a rank-one
approximation with \(\|B-S\|_\infty<\delta\) as in Lemma \ref{lem:rank},
and fix the exponents and scales in \eqref{eq:choose}--\eqref{eq:scales}.
For the corrected fields of Lemma \ref{lem:mass} and the tensors \(J_i\)
of \eqref{st:leading}, all sufficiently large \(N\) admit a periodic
symmetric \(C^2\) tensor \(E\) such that
\[
 \F(r',m')=\Div\left(E+\sum_i J_i\right),
 \qquad \|E\|_X\le T\delta+C N^{-a}.
\]
The constant \(C\) may depend on the fixed decomposition. The coefficient
\(T\) of \(\delta\) is independent of that choice.
\end{lemma}
\begin{proof}
For sufficiently large \(N\), take \(E_{t,i}\) and \(E_{o,i}\) from
Lemmas \ref{lem:linear} and \ref{lem:flux}, respectively.
By \eqref{pr:fixed-momentum}, \eqref{pr:fixed-time}, and the row divergence convention,
\begin{gather*}
 \partial_t(m'-m)= \partial_t\left(z+\sum_iw_i\right)= \partial_t z+\sum_i\partial_t w_i,\\
 \bigl(\Div([P(r')-P(r)]I)\bigr)_j= \sum_{l=1}^d I_{jl}\partial_{x_l}[P(r')-P(r)]= \partial_{x_j}[P(r')-P(r)],\\[0.7ex]
 \begin{aligned}
  \Div(g_i^2B_i\phi_i^2\psi_i^2) &= g_i^2\Div(B_i\phi_i^2\psi_i^2)
         +B_i\phi_i^2\psi_i^2\underbrace{\nabla(g_i^2)}_{=0}\\
  &= g_i^2\Div\bigl[B_i+B_i(\phi_i^2\psi_i^2-1)\bigr]\\
  &= g_i^2\Div B_i+g_i^2\Div[B_i(\phi_i^2\psi_i^2-1)].
 \end{aligned}
\end{gather*}
Expanding \eqref{eq:operator} and inserting \eqref{eq:relaxed}, we obtain
\begin{equation}\label{st:unreduced}
\begin{aligned}
 \F(r',m') &= \partial_t m'+\Div\biggl(\frac{m'\otimes m'}{r'}\biggr)
                 +\nabla P(r')-\Div V(m'/r')\\
 &= \F(r,m)+\partial_t(m'-m)
     +\Div\biggl(\frac{m'\otimes m'}{r'}-\frac{m\otimes m}{r}\biggr)\\
 &\quad+\nabla[P(r')-P(r)]-\Div[V(m'/r')-V(m/r)]\\
 &= -\Div S+\partial_t z+\sum_i\partial_t w_i
               +\Div\left(\sum_i g_i^2B_i\phi_i^2\psi_i^2\right)\\
 &\quad+\Div\left(\frac{m'\otimes m'}{r'}-\frac{m\otimes m}{r}
                         -\sum_i g_i^2B_i\phi_i^2\psi_i^2\right)\\
 &\quad+\Div([P(r')-P(r)]I-[V(m'/r')-V(m/r)])\\
 &= -\Div S+\partial_t z+\sum_i g_i^2\Div B_i+\sum_i\partial_t w_i\\
 &\quad+\Div\left(\frac{m'\otimes m'}{r'}-\frac{m\otimes m}{r}
                         -\sum_i g_i^2B_i\phi_i^2\psi_i^2\right)\\
 &\quad+\sum_i g_i^2\Div[B_i(\phi_i^2\psi_i^2-1)]\\
 &\quad+\Div([P(r')-P(r)]I-[V(m'/r')-V(m/r)]).
\end{aligned}
\end{equation}
Using the sign of \(-\Div V\) in \eqref{eq:operator} and \(J_i\) from
\eqref{st:leading}, we have
\begin{align*}
 \MoveEqLeft[2] \sum_i\frac{g_i'}{N}a_i\phi_iF_iL_i-[V(m'/r')-V(m/r)]-\sum_iJ_i\\
 &= -[V(m'/r')-V(m/r)]
     +\sum_i\phi_iF_i\left[\frac{g_i'}{N}a_i
        -\biggl(\frac{g_i'}{N}a_i+\mu N|e_i|^2g_i\frac{a_i}{r'}\biggr)\right]L_i\\
 &= -\left[V(m'/r')-V(m/r)
        +\mu N\sum_i |e_i|^2g_i(a_i/r')\phi_iF_iL_i\right].
\end{align*}
Set
\begin{equation}\label{st:remainder}
\begin{aligned}
 E &= B-S-\sum_iH_i\partial_tB_i+\sum_i(E_{t,i}+E_{o,i})+[P(r')-P(r)]I\\
 &\quad+\frac{m'\otimes m'}{r'}-\frac{m\otimes m}{r}
                     -\sum_i g_i^2B_i\phi_i^2\psi_i^2\\
 &\quad-\left[V(m'/r')-V(m/r)
        +\mu N\sum_i |e_i|^2g_i(a_i/r')\phi_iF_iL_i\right].
\end{aligned}
\end{equation}
Substituting \eqref{eq:cancel}, \eqref{st:time-divergence}, and
\eqref{st:quadratic-divergence} into \eqref{st:unreduced}, and using
\eqref{st:remainder} and \eqref{st:leading}, we get
\begin{equation}\label{eq:residual}
\begin{aligned}
 \F(r',m') &= \Div\left(B-S-\sum_iH_i\partial_t B_i\right)
       +\sum_i\Div\biggl(E_{t,i}+\frac{g_i'}{N}a_i\phi_iF_iL_i\biggr)
       +\sum_i\Div E_{o,i}\\
 &\quad+\Div\left(\frac{m'\otimes m'}{r'}-\frac{m\otimes m}{r}
                       -\sum_i g_i^2B_i\phi_i^2\psi_i^2\right)\\
 &\quad+\Div([P(r')-P(r)]I-[V(m'/r')-V(m/r)])\\
 &= \Div E+\sum_i\Div\biggl(\frac{g_i'}{N}a_i\phi_iF_iL_i
                        +\mu N|e_i|^2g_i(a_i/r')\phi_iF_iL_i\biggr)\\
 &= \Div\left[E+\sum_i\phi_iF_i
        \biggl(\frac{g_i'}{N}a_i+\mu N|e_i|^2g_i\frac{a_i}{r'}\biggr)L_i\right]\\
 &= \Div\left(E+\sum_i J_i\right).
\end{aligned}
\end{equation}

By Definition \ref{def:relaxed}, Lemmas \ref{lem:linear} and \ref{lem:flux},
\eqref{pr:rank}, \eqref{pr:matrices}, and \eqref{eq:operator},
\begin{gather*}
 S^{\mathsf T}= S,\\
 E_{t,i}^{\mathsf T}= E_{t,i},\\
 E_{o,i}^{\mathsf T}= E_{o,i},\\
 L_i^{\mathsf T}= L_i,\\
 B_i^{\mathsf T}= d_i^2(k_i\otimes k_i)^{\mathsf T}= B_i,\\
 (\partial_t B_i)^{\mathsf T}= \partial_t B_i,\\
 (v\otimes v)^{\mathsf T}= v\otimes v,\\
 V(v)^{\mathsf T}= \mu\biggl((\nabla v)^{\mathsf T}+\nabla v\biggr)
                       +\lambda(\Div v)I= V(v).
\end{gather*}
By \eqref{pr:density}, \(r,r'\) take values in
\([\tfrac12\min r,2\max r]\subset(0,\infty)\).
The chain rule and \eqref{eq:coefficients} give
\begin{gather*}
 \partial_t^2[P(r')-P(r)]= P''(r')(\partial_t r')^2+P'(r')\partial_t^2r'
    -P''(r)(\partial_t r)^2-P'(r)\partial_t^2r,\\[0.7ex]
 \begin{aligned}
  \partial_t\nabla[P(r')-P(r)] &= P''(r')(\partial_t r')\nabla r'+P'(r')\partial_t\nabla r'\\
  &\quad-P''(r)(\partial_t r)\nabla r-P'(r)\partial_t\nabla r,
 \end{aligned}\\[0.7ex]
 \begin{aligned}
  \nabla^2[P(r')-P(r)] &= P''(r')\nabla r'\otimes\nabla r'+P'(r')\nabla^2r'\\
  &\quad-P''(r)\nabla r\otimes\nabla r-P'(r)\nabla^2r.
 \end{aligned}
\end{gather*}
Using Lemmas \ref{lem:profiles} and \ref{lem:mass} in \eqref{st:remainder}, we obtain
\begin{gather*}
 r^{-1},\ (r')^{-1},\ m/r,\ m'/r'\in C^\infty([0,T]\times\T^d),\\
 P(r')-P(r),\ S\in C^2([0,T]\times\T^d),\\
 E+S-[P(r')-P(r)]I\in C^\infty([0,T]\times\T^d),\\
 E^{\mathsf T}= E\in C^2([0,T]\times\T^d).
\end{gather*}

For the fixed family in \eqref{pr:rank}, \eqref{pr:clock} and \eqref{eq:scales} give
\begin{gather*}
 \begin{aligned}
  \left\|B-S-\sum_iH_i\partial_tB_i\right\|_X &\le \int_0^T\max_x\|B-S\|_{\op}\,dt
         +\sum_i\int_0^T|H_i(t)|\max_x\|\partial_t B_i\|_{\op}\,dt\\
  &\le \int_0^T\delta\,dt+\frac{2T}{M}\sum_i\int_0^T\max_x\|\partial_t B_i\|_{\op}\,dt\\
  &\le T\delta+\frac{2T^2}{M}\sum_i\|\partial_t B_i\|_{\ct\cx^0}\\
  &\le T\delta+\frac{C}{M},
 \end{aligned}\\[0.7ex]
 \frac{R^{1/2}}{A}\le \frac{1+N^{-1}}{A}R^{1/2}\le \frac{1+N^{-1}}{A}(R^{1/2}+MR^{3/2}).
\end{gather*}
Applying the triangle inequality in \eqref{in:stress-norms} to \eqref{st:remainder}
and using \eqref{st:slow-remainder}, \eqref{eq:time-error}, \eqref{eq:osc-error},
\eqref{st:pressure}, \eqref{eq:conv-error}, and \eqref{eq:visc-error}, we obtain
\begin{equation}\label{st:before-powers}
\begin{aligned}
 \|E\|_X &= \int_0^T\max_x\|E(t,x)\|_{\op}\,dt\\
 &\le \left\|B-S-\sum_iH_i\partial_t B_i\right\|_X
        +\sum_i\Bigl(\|E_{t,i}\|_X+\|E_{o,i}\|_X\Bigr)
        +\|[P(r')-P(r)]I\|_X\\
 &\quad+\left\|\frac{m'\otimes m'}{r'}-\frac{m\otimes m}{r}
                      -\sum_i g_i^2B_i\phi_i^2\psi_i^2\right\|_X\\
 &\quad+\left\|V(m'/r')-V(m/r)
                  +\mu N\sum_i |e_i|^2g_i(a_i/r')\phi_iF_iL_i\right\|_X\\
 &\le T\delta+\frac{C}{M}
        +\sum_i C\biggl[\frac{MA}{N^2}(R^{1/2}+MR^{3/2})
                 +\frac{1+N^{-1}}{A}R^{1/2}
                 +\frac{R+MR^2}{N}+\frac1M\biggr]\\
 &\quad+\frac{C}{M}
        +C\biggl(\frac1M+\frac{R^{1/2}}{A}+\frac{R}{N}+\frac{R}{N^2}\biggr)
        +\frac{C}{M}+\frac{C(1+N^{-1})}{A}(R^{1/2}+MR^{3/2})\\
 &\le T\delta+C\biggl[\frac1M+\frac{MA}{N^2}(R^{1/2}+MR^{3/2})
                        +\frac{1+N^{-1}}{A}(R^{1/2}+MR^{3/2})\biggr]\\
 &\quad+C\biggl(\frac R N+\frac R{N^2}+\frac{R+MR^2}{N}\biggr).
\end{aligned}
\end{equation}
For \(N^a\ge2\), \eqref{eq:scales} gives
\begin{gather*}
 \tfrac12 N^a\le N^a-1\le \lfloor N^a\rfloor= M\le N^a,\\
 M^{-1}\le 2N^{-a},\\
 R= \lfloor N^{4a}\rfloor\le N^{4a},\\
 A= N^{1-a},\\
 A^{-1}= N^{a-1},\\
 1+N^{-1}\le 2.
\end{gather*}
Substituting these bounds into the three frequency terms of \eqref{st:before-powers} yields
\begin{equation}\label{st:powers}
\begin{gathered}
 \begin{aligned}
  \frac{MA}{N^2}(R^{1/2}+MR^{3/2}) &\le \frac{N^aN^{1-a}}{N^2}
          \biggl((N^{4a})^{1/2}+N^a(N^{4a})^{3/2}\biggr)\\
  &= N^{-1}(N^{2a}+N^{7a})\\
  &= N^{7a-1}(N^{-5a}+1)\\
  &\le 2N^{7a-1},
 \end{aligned}\\[0.7ex]
 \begin{aligned}
  \frac{1+N^{-1}}{A}(R^{1/2}+MR^{3/2}) &\le 2N^{a-1}\biggl((N^{4a})^{1/2}+N^a(N^{4a})^{3/2}\biggr)\\
  &= 2(N^{3a-1}+N^{8a-1})\\
  &= 2N^{8a-1}(N^{-5a}+1)\\
  &\le 4N^{8a-1},
 \end{aligned}\\[0.7ex]
 \begin{aligned}
  \frac RN+\frac R{N^2}+\frac{R+MR^2}{N} &= \frac{2R}{N}+\frac R{N^2}+\frac{MR^2}{N}\\
  &\le \frac{2N^{4a}}{N}+\frac{N^{4a}}{N^2}
                     +\frac{N^a(N^{4a})^2}{N}\\
  &= N^{9a-1}\bigl(2N^{-5a}+N^{-5a-1}+1\bigr)\\
  &\le 4N^{9a-1}.
 \end{aligned}
\end{gathered}
\end{equation}
Since \(8a-1<9a-1<10a-1<0\) by \eqref{eq:choose},
inserting \eqref{st:powers} into \eqref{st:before-powers} gives
\begin{equation}\label{st:residual-bound}
\begin{aligned}
 \|E\|_X &\le T\delta+C\Bigl(2N^{-a}+2N^{7a-1}+4N^{8a-1}+4N^{9a-1}\Bigr)\\
 &= T\delta+CN^{-a}
        \Bigl(2+2N^{8a-1}+4N^{9a-1}+4N^{10a-1}\Bigr)\\
 &\le T\delta+CN^{-a}\Bigl(2+10N^{10a-1}\Bigr)\\
 &\le T\delta+CN^{-a}.
\end{aligned}
\end{equation}
\end{proof}

The tensors \(J_i\) in \eqref{st:leading} can have large spatial
supremum. Each annihilates the envelope direction \(b_i\) by
\eqref{pr:matrices}. This permits
a divergence-free majorant whose integrated trace depends on the
first moment of \(\phi_i\).

\begin{lemma}\label{lem:positive}
Take the profiles of Lemma \ref{lem:profiles}, the corrected fields
of Lemma \ref{lem:mass}, and the principal tensors in \eqref{st:leading},
with the decomposition fixed. For every sufficiently large \(N\)
and every periodic symmetric \(C^2\) tensor \(E\) satisfying
\(\F(r',m')=\Div(E+\sum_i J_i)\), there exists a periodic symmetric
\(C^2\) tensor \(S'\), strictly positive definite on the closed cylinder,
such that
\[
 \F(r',m')=-\Div S',\qquad \mathcal M(S')\le 2d\|E\|_X+C N^{-a}.
\]
The constant is independent of \(E\) and \(N\).
In particular, the tensor \(E\) of Lemma \ref{lem:residual} gives
\(\mathcal M(S')\le2dT\delta+C N^{-a}\).
\end{lemma}
\begin{proof}
With \(\Pi_i=I-b_i\otimes b_i/|b_i|^2\), use \eqref{pr:fixed-matrices},
\eqref{pr:matrices}, and the orthogonality in Lemma \ref{lem:rank} to obtain
\begin{equation}\label{st:plane-matrices}
\begin{gathered}
 \Pi_i^{\mathsf T}= I-\frac{(b_i\otimes b_i)^{\mathsf T}}{|b_i|^2}= \Pi_i,\\
 \Pi_i b_i= b_i-\frac{b_i\cdot b_i}{|b_i|^2}b_i= 0,\\
 \Pi_i^2= \Pi_i-\frac{(\Pi_i b_i)\otimes b_i}{|b_i|^2}= \Pi_i,\\
 L_i\Pi_i= L_i-\frac{(L_i b_i)\otimes b_i}{|b_i|^2}= L_i,\\
 \Pi_i L_i= (L_i\Pi_i)^{\mathsf T}= L_i,\\
 \tr L_i= \frac{k_i\cdot e_i+e_i\cdot k_i}{|e_i|^2}= 0,\\
 \tr\Pi_i= d-\frac{b_i\cdot b_i}{|b_i|^2}= d-1.
\end{gathered}
\end{equation}
Substituting \eqref{st:leading} into the projected tensor and its trace gives
\begin{gather*}
 \Pi_i J_i\Pi_i= \phi_iF_i a_i\biggl(\frac{g_i'}{N}
        +\frac{\mu N|e_i|^2g_i}{r'}\biggr)\Pi_i L_i\Pi_i= J_i= J_i^{\mathsf T},\\
 \tr J_i= \phi_iF_i a_i\biggl(\frac{g_i'}{N}
        +\frac{\mu N|e_i|^2g_i}{r'}\biggr)\tr L_i= 0.
\end{gather*}
Using \(\phi_i\ge0\) and \(|F_i|\le\sqrt2\) from \eqref{pr:bump}
and \eqref{pr:fixed-space}, then \eqref{pr:density} and \eqref{pr:slow}
with \(l=0\), we obtain
\begin{equation}\label{eq:plane}
\begin{aligned}
 \|J_i(t,x)\|_{\op} &= \phi_i|F_i|\,|a_i|\,\|L_i\|_{\op}
       \biggl|\frac{g_i'}{N}+\frac{\mu N|e_i|^2g_i}{r'}\biggr|\\
 &\le \phi_i|F_i|\,|a_i|\,\|L_i\|_{\op}
       \biggl(\frac{|g_i'|}{N}+\frac{\mu |e_i|^2}{r'}N|g_i|\biggr)\\
 &\le \sqrt2\,\phi_i(x)\|a_i\|_{\ct\cx^0}\|L_i\|_{\op}
       \biggl(\frac{|g_i'(t)|}{N}+\frac{2\mu |e_i|^2}{\min r}N|g_i(t)|\biggr)\\
 &\le C\phi_i(x)\biggl(\frac{|g_i'(t)|}{N}+N|g_i(t)|\biggr).
\end{aligned}
\end{equation}
With the smooth pulses of Lemma \ref{lem:profiles} and \(C>0\)
in \eqref{eq:plane} fixed independently of \(i,E,N\), set
\begin{equation}\label{st:majorant}
\begin{gathered}
 \begin{aligned}
  q_i(t) &= C\left(\sqrt{\biggl(\frac{g_i'(t)}{N}\biggr)^2+N^{-2}}
            +\sqrt{\bigl(Ng_i(t)\bigr)^2+N^{-2}}\right)\\
  &\ge C\bigl(\sqrt{N^{-2}}+\sqrt{N^{-2}}\bigr)\\
  &= \frac{2C}{N}\\
  &> 0,
 \end{aligned}\\[0.7ex]
 q_i\in C^\infty([0,T]).
\end{gathered}
\end{equation}
Using \(y^2\le y^2+N^{-2}\le(|y|+N^{-1})^2\) and
\eqref{eq:pulses} at \(q=1\), we find
\begin{equation}\label{st:cover-int}
\begin{aligned}
 \int_0^T q_i(t)\,dt &= C\int_0^T\left(\sqrt{\biggl(\frac{g_i'(t)}{N}\biggr)^2+N^{-2}}
             +\sqrt{\bigl(Ng_i(t)\bigr)^2+N^{-2}}\right)\,dt\\
 &\le \frac{C}{N}\int_0^T|g_i'(t)|\,dt
        +CN\int_0^T|g_i(t)|\,dt+\frac{2CT}{N}\\
 &= C\left(\frac{MA}{N}\int_{\R}|h'(y)|\,dy
        +\frac{NT}{A}\int_{\R}|h(y)|\,dy+\frac{2T}{N}\right)\\
 &\le C\biggl(\frac{MA}{N}+\frac{N}{A}+N^{-1}\biggr).
\end{aligned}
\end{equation}
For \(\xi\in\R^d\), using \eqref{eq:plane}, \eqref{st:majorant},
\eqref{st:plane-matrices}, and \eqref{pr:fixed-space}, we have
\begin{equation}\label{st:cover}
\begin{gathered}
 \|J_i\|_{\op}\le C\phi_i\biggl(\frac{|g_i'|}{N}+N|g_i|\biggr)\le q_i\phi_i,\\[0.7ex]
 \begin{aligned}
  \xi\cdot J_i\xi &= (\Pi_i\xi)\cdot J_i(\Pi_i\xi)\\
  &\le |\Pi_i\xi|\,|J_i(\Pi_i\xi)|\\
  &\le \|J_i\|_{\op}|\Pi_i\xi|^2\\
  &\le q_i\phi_i|\Pi_i\xi|^2\\
  &= \xi\cdot(q_i\phi_i\Pi_i)\xi,
 \end{aligned}\\[0.7ex]
 \begin{aligned}
  \Div(q_i\phi_i\Pi_i) &= \Pi_i\Bigl(\phi_i\nabla q_i(t)+q_i(t)\nabla\phi_i\Bigr)\\
  &= q_i(t)\Pi_i\nabla\phi_i\\
  &= q_i(t)M\phi_R'(Mb_i\cdot x)\Pi_i b_i\\
  &= 0.
 \end{aligned}
\end{gathered}
\end{equation}

For \(0\le s\le t\le T\), the reverse triangle inequality gives
\begin{align*}
 \biggl|\max_x\|E(t,x)\|_{\op}-\max_x\|E(s,x)\|_{\op}\biggr| &\le \max_x\biggl|\|E(t,x)\|_{\op}-\|E(s,x)\|_{\op}\biggr|\\
 &\le \max_x\|E(t,x)-E(s,x)\|_{\op}\\
 &= \max_x\left\|\int_s^t\partial_t E(t',x)\,dt'\right\|_{\op}\\
 &\le (t-s)\|\partial_t E\|_{\ct\cx^0}.
\end{align*}
By the Weierstrass approximation theorem on \([0,T]\), choose a polynomial
\(\eta\) such that, for every \(0\le t\le T\),
\begin{equation}\label{st:strict-majorant}
\begin{gathered}
 \max_{0\le s\le T}
  \left|\eta(s)-\biggl(\max_x\|E(s,x)\|_{\op}+\frac{1}{2TN}\biggr)\right|< \frac{1}{4TN},\\[0.7ex]
 \begin{aligned}
  0 &< \frac{1}{4TN}\\
  &= \frac{1}{2TN}-\frac{1}{4TN}\\
  &< \eta(t)-\max_x\|E(t,x)\|_{\op}\\
  &< \frac{1}{2TN}+\frac{1}{4TN}\\
  &= \frac{3}{4TN}.
 \end{aligned}
\end{gathered}
\end{equation}
Using Lemmas \ref{lem:profiles} and \ref{lem:mass},
\eqref{st:leading}, and \eqref{st:majorant}, define
\begin{equation}\label{eq:newstress}
\begin{gathered}
 S'= \sum_i(q_i\phi_i\Pi_i-J_i)+\eta I-E,\\
 (S')^{\mathsf T}= \sum_i(q_i\phi_i\Pi_i^{\mathsf T}-J_i^{\mathsf T})+\eta I-E^{\mathsf T}= S',\\
 S'+E= \sum_i(q_i\phi_i\Pi_i-J_i)+\eta I\in C^\infty([0,T]\times\T^d),\\
 S'= (S'+E)-E\in C^2([0,T]\times\T^d).
\end{gathered}
\end{equation}
For \((t,x)\in[0,T]\times\T^d\) and \(0\ne\xi\in\R^d\),
\eqref{st:cover}, \eqref{st:strict-majorant}, and the hypothesis on \(E\) give
\begin{equation}\label{st:positive-identity}
\begin{gathered}
 \begin{aligned}
  \xi\cdot S'\xi &= \sum_i\bigl(q_i\phi_i|\Pi_i\xi|^2-(\Pi_i\xi)\cdot J_i(\Pi_i\xi)\bigr)
         +\eta(t)|\xi|^2-\xi\cdot E(t,x)\xi\\
  &\ge \sum_i(q_i\phi_i-\|J_i\|_{\op})|\Pi_i\xi|^2
         +\eta(t)|\xi|^2-|\xi|\,|E(t,x)\xi|\\
  &\ge \Bigl(\eta(t)-\|E(t,x)\|_{\op}\Bigr)|\xi|^2\\
  &\ge \Bigl(\eta(t)-\max_x\|E(t,x)\|_{\op}\Bigr)|\xi|^2\\
  &> \frac{|\xi|^2}{4TN}\\
  &> 0,
 \end{aligned}\\[0.7ex]
 \begin{aligned}
  \Div S' &= \sum_i\Bigl(\Div(q_i\phi_i\Pi_i)-\Div J_i\Bigr)+\nabla\eta(t)-\Div E\\
  &= -\sum_i\Div J_i-\Div E\\
  &= -\Div\left(E+\sum_i J_i\right)\\
  &= -\F(r',m').
 \end{aligned}
\end{gathered}
\end{equation}

Using \eqref{st:strict-majorant}, \eqref{in:stress-norms},
and the normalization of \(dx\), we obtain
\begin{equation}\label{st:trace-remainder}
\begin{gathered}
 \begin{aligned}
  \int_0^T\eta(t)\,dt &\le \int_0^T\biggl(\max_x\|E(t,x)\|_{\op}+\frac{3}{4TN}\biggr)\,dt\\
  &= \|E\|_X+\frac{3}{4N}\\
  &\le \|E\|_X+N^{-1},
 \end{aligned}\\[0.7ex]
 \begin{aligned}
  -\int_0^T\av{\tr E}\,dt &= -\int_0^T\!\int_{\T^d}\sum_{j=1}^d
          \mathbf e_j\cdot E(t,x)\mathbf e_j\,dx\,dt\\
  &\le \int_0^T\!\int_{\T^d}\sum_{j=1}^d
          |\mathbf e_j|\,|E(t,x)\mathbf e_j|\,dx\,dt\\
  &\le \int_0^T\!\int_{\T^d}\|E(t,x)\|_{\op}
          \sum_{j=1}^d|\mathbf e_j|^2\,dx\,dt\\
  &\le d\int_0^T\max_x\|E(t,x)\|_{\op}
             \left(\int_{\T^d}1\,dx\right)\,dt\\
  &= d\|E\|_X.
 \end{aligned}
\end{gathered}
\end{equation}
For \(N^{4a}\ge2\), \eqref{eq:scales} gives
\begin{gather*}
 R= \lfloor N^{4a}\rfloor\ge N^{4a}-1\ge \tfrac12N^{4a},\\
 R^{-1/2}\le \sqrt2\,N^{-2a},\\
 M= \lfloor N^a\rfloor\le N^a,\\
 A= N^{1-a}.
\end{gather*}
Using \eqref{st:plane-matrices} for the trace,
\eqref{pr:pulled-means} and \eqref{eq:profile} for the spatial integral,
and \eqref{st:cover-int} for the time integral, we obtain
\begin{equation}\label{st:trace-cover}
\begin{aligned}
 \int_0^T\av{\tr(q_i\phi_i\Pi_i)}\,dt &= \int_0^T\!\int_{\T^d}q_i(t)\phi_i(x)\tr\Pi_i\,dx\,dt\\
 &= (d-1)\av{\phi_i}\int_0^Tq_i(t)\,dt\\
 &= (d-1)\av{\phi_R}\int_0^Tq_i(t)\,dt\\
 &\le \frac{d-1}{\sqrt{\pi R}}\int_0^Tq_i(t)\,dt\\
 &\le C R^{-1/2}\biggl(\frac{MA}{N}+\frac{N}{A}+N^{-1}\biggr)\\
 &\le C N^{-2a}\biggl(\frac{N^aN^{1-a}}{N}
                     +\frac{N}{N^{1-a}}+N^{-1}\biggr)\\
 &= C\Bigl(N^{-2a}+N^{-a}+N^{-1-2a}\Bigr)\\
 &= C N^{-a}\Bigl(N^{-a}+1+N^{-1-a}\Bigr)\\
 &\le C N^{-a}.
\end{aligned}
\end{equation}
Taking the trace in \eqref{eq:newstress}, summing \eqref{st:trace-cover}
over the fixed finite family, and using \eqref{st:trace-remainder}
and \(0<a<1\) from \eqref{eq:choose}, we obtain
\begin{equation}\label{st:positive-general}
\begin{aligned}
 \mathcal M(S') &= \int_0^T\!\int_{\T^d}\tr S'\,dx\,dt\\
 &= \int_0^T\!\int_{\T^d}
      \left[\sum_i(q_i\phi_i\tr\Pi_i-\tr J_i)+d\eta(t)-\tr E\right]\,dx\,dt\\
 &= (d-1)\sum_i\av{\phi_i}\int_0^Tq_i(t)\,dt
        +d\int_0^T\eta(t)\,dt-\int_0^T\av{\tr E}\,dt\\
 &\le C\sum_i N^{-a}+d\Bigl(\|E\|_X+N^{-1}\Bigr)+d\|E\|_X\\
 &= 2d\|E\|_X+N^{-a}\left(C\sum_i1+dN^{a-1}\right)\\
 &\le 2d\|E\|_X+C N^{-a}.
\end{aligned}
\end{equation}
For the tensor \(E\) in \eqref{eq:residual} of Lemma \ref{lem:residual},
substituting \eqref{st:residual-bound} into \eqref{st:positive-general} yields
\begin{equation}\label{eq:trace-cost}
\begin{aligned}
 \mathcal M(S') &\le 2d\|E\|_X+C N^{-a}\\
 &\le 2d\Bigl(T\delta+C N^{-a}\Bigr)+C N^{-a}\\
 &\le 2dT\delta+C N^{-a}.
\end{aligned}
\end{equation}
\end{proof}

The trace bound in Lemma \ref{lem:positive} and the energy estimate of
Lemma \ref{lem:energy} now determine the order in which to choose
the tolerance and the frequency in Proposition \ref{prop:step}.

\begin{proof}[Proof of Proposition \ref{prop:step}]\hypertarget{proof:step}{}
Fix the input triple and \(\epsilon>0\) as in Proposition \ref{prop:step}.
For every \(\delta>0\), apply Lemma \ref{lem:rank} and keep the
decomposition fixed. Lemmas \ref{lem:profiles} and \ref{lem:mass}
give \(r',m'\) for all sufficiently large \(N\).
Lemmas \ref{lem:residual} and \ref{lem:positive} supply \(S'\)
with trace estimate \eqref{eq:trace-cost}. At finite \(N\),
apply \eqref{pr:energy-correction} to the momentum increment,
insert \eqref{pr:average} for the squared principal norm, and bound
the integral of \(r\tr B\) by \eqref{eq:energy}. To separate the
errors under the square root, use \(\sqrt{y+y'}\le\sqrt y+\sqrt{y'}\)
for \(y,y'\ge0\). For \(N^a\ge2\), \eqref{eq:choose} and
\eqref{eq:scales} imply \(M^{-1}+N^{-1}\le2N^{-a}+N^{-a}\)
and \(N^{-a}\le N^{-a/2}\). Hence
\begin{equation}\label{st:finite-energy}
\begin{aligned}
 \|m'-m\|_{L^2(Q_T)} &\le \left\|\sum_i v_i\right\|_{L^2(Q_T)}+C(M^{-1}+N^{-1})\\
 &\le \left[\int_0^T\av{r\tr B}\,dt+C(M^{-1}+N^{-1})\right]^{1/2}
                                   +C(M^{-1}+N^{-1})\\
 &\le \bigl[\|r\|_\infty\mathcal M(S)+\|r\|_\infty dT\delta\bigr]^{1/2}
                         +C(M^{-1}+N^{-1})^{1/2}+C(M^{-1}+N^{-1})\\
 &\le \bigl[\|r\|_\infty\mathcal M(S)\bigr]^{1/2}
                +(\|r\|_\infty dT\delta)^{1/2}+C N^{-a/2}.
\end{aligned}
\end{equation}
In \eqref{eq:trace-cost} and \eqref{st:finite-energy} the terms
containing \(\delta\) depend only on \(\delta,d,T,\|r\|_\infty\).
Choose
\begin{equation}\label{st:tolerance}
 0<\delta<\min\biggl\{\frac{\epsilon}{4dT},
                       \frac{\epsilon^2}{16dT\|r\|_\infty}\biggr\}
 \quad\Longrightarrow\quad
 2dT\delta<\epsilon/2,\qquad
 (\|r\|_\infty dT\delta)^{1/2}<\epsilon/4.
\end{equation}
Fix the decomposition of Lemma \ref{lem:rank} for the \(\delta\)
in \eqref{st:tolerance}.
Enlarge a single constant \(C\ge1\) to bound the coefficients of
the frequency-dependent terms in \eqref{eq:trace-cost} of
Lemma \ref{lem:positive}, the energy bound \eqref{st:finite-energy},
and \eqref{pr:increments} of Lemma \ref{lem:increments}.
With \(C\) fixed, take \(N\) larger than the thresholds of
Lemmas \ref{lem:profiles}, \ref{lem:mass}, \ref{lem:increments},
\ref{lem:energy}, \ref{lem:residual} and \ref{lem:positive}, and require
\begin{equation}\label{st:frequency}
 N>\max\biggl\{1,(4C/\epsilon)^{2/a},
    (4C/\epsilon)^{1/[(1-a)(2/p-1)-s-2a]}\biggr\}.
\end{equation}
The two exponents in \eqref{st:frequency} are positive by
\eqref{eq:choose}. Thus \(C N^{-a}\le C N^{-a/2}<\epsilon/4\)
and \(C N^{s+2a-(1-a)(2/p-1)}<\epsilon/4\).
Insert the bounds from \eqref{st:frequency} and \eqref{st:tolerance} into
\eqref{eq:trace-cost}, \eqref{st:finite-energy} and
\eqref{pr:increments}, respectively, to obtain
\begin{gather*}
 \mathcal M(S')\le 2dT\delta+C N^{-a}< \epsilon/2+\epsilon/4< \epsilon,\\[0.7ex]
 \begin{aligned}
  \|m'-m\|_{L^2(Q_T)} &\le [\|r\|_\infty\mathcal M(S)]^{1/2}
                 +(\|r\|_\infty dT\delta)^{1/2}+C N^{-a/2}\\
  &< [\|r\|_\infty\mathcal M(S)]^{1/2}+\epsilon/4+\epsilon/4\\
  &< [\|r\|_\infty\mathcal M(S)]^{1/2}+\epsilon,
 \end{aligned}\\[0.7ex]
 \begin{aligned}
  \|r'-r\|_{\ct\cx^1}+\|m'-m\|_{\ct H_x^{-1}}
                           +\|m'-m\|_{\lt^p\cx^s} &\le C N^{-a}+C N^{s+2a-(1-a)(2/p-1)}\\
  &< \epsilon/4+\epsilon/4\\
  &< \epsilon.
 \end{aligned}
\end{gather*}
This proves the bounds \eqref{eq:small-stress}, \eqref{eq:l2-inc}
and \eqref{eq:small-inc}. Lemma \ref{lem:mass} gives the smooth positive
density and the smooth momentum, with the mass equation and initial
values in \eqref{pr:mass}. For the remainder \(E\) in
\eqref{eq:residual}, Lemma \ref{lem:positive} gives \(S'\in C^2\).
Identity \eqref{st:positive-identity} verifies its strict positivity and the
momentum equation in \eqref{eq:relaxed}.
\end{proof}

\subsection{Iteration and passage to the limit}

Proposition \ref{prop:step} preserves the initial data and controls the
change in \(C_tH_x^{-1}\) by \eqref{eq:small-inc}. We choose shears
whose mutual distance in this norm persists on a fixed time interval.

\begin{lemma}\label{lem:seed-separation}
Fix \(d\ge3\), \(0<T<\infty\), and coefficients satisfying
\eqref{eq:coefficients}. For each positive integer \(j\), take the level-zero fields
\begin{equation}\label{eq:seed}
 r^{(0)}_j(t,x)=1,\qquad
 m^{(0)}_j(t,x)=j\,\frac{t}{T}\sin x_2\,\mathbf e_1.
\end{equation}
There exists a smooth symmetric stress \(S^{(0)}_j\) such that
\((r^{(0)}_j,m^{(0)}_j,S^{(0)}_j)\) is a relaxed triple with initial
data \((1,0)\), \(S^{(0)}_j-I\succeq0\), and
\(\mathcal M(S^{(0)}_j)=dT[1+j(T^{-1}+\mu)]\).
For distinct positive integers \(j,k\), suppose that
\(m_j,m_k\in C_tH_x^{-1}\cap L^2(Q_T;\R^d)\) satisfy
\begin{equation}\label{lim:seed-neighborhood}
 \|m_j-m_j^{(0)}\|_{C_tH_x^{-1}}\le \tfrac1{12},
 \qquad
 \|m_k-m_k^{(0)}\|_{C_tH_x^{-1}}\le \tfrac1{12}.
\end{equation}
Then \(\|m_j-m_k\|_{L^2(Q_T)}^2\ge T/288\).
\end{lemma}
\begin{proof}
Using \eqref{eq:seed}, row divergence, and
\(\Lc=\mu\Delta+(\mu+\lambda)\nabla\Div\), we obtain
\begin{equation}\label{lim:seed-derivatives}
\begin{gathered}
 (r_j^{(0)},m_j^{(0)})(0,x)= \biggl(1,\frac{j\cdot0}{T}\sin x_2\,\mathbf e_1\biggr)= (1,0),\\
 \Div m_j^{(0)}= \frac{jt}{T}\,\mathbf e_1\cdot\nabla\sin x_2= \frac{jt}{T}\cos x_2\,(\mathbf e_1\cdot\mathbf e_2)= 0,\\
 \partial_t r_j^{(0)}+\Div m_j^{(0)}= \partial_t1+0= 0,\\[0.7ex]
 \begin{aligned}
  \Div(m_j^{(0)}\otimes m_j^{(0)}) &= \frac{j^2t^2}{T^2}\Div\Bigl(\sin^2 x_2\,\mathbf e_1\otimes\mathbf e_1\Bigr)\\
  &= \frac{j^2t^2}{T^2}\partial_{x_1}(\sin^2 x_2)\,\mathbf e_1\\
  &= \frac{2j^2t^2}{T^2}\sin x_2\cos x_2\,
          (\mathbf e_1\cdot\mathbf e_2)\mathbf e_1\\
  &= 0,
 \end{aligned}\\[0.7ex]
 \begin{aligned}
  \Lc m_j^{(0)} &= \mu\Div(\nabla m_j^{(0)})+(\mu+\lambda)\nabla\Div m_j^{(0)}\\
  &= \mu\frac{jt}{T}\Div\Bigl(\cos x_2\,\mathbf e_1\otimes\mathbf e_2\Bigr)
         +(\mu+\lambda)\nabla0\\
  &= \mu\frac{jt}{T}\partial_{x_2}(\cos x_2)\,\mathbf e_1\\
  &= -\mu\frac{jt}{T}\sin x_2\,\mathbf e_1.
 \end{aligned}
\end{gathered}
\end{equation}
Substituting \(r_j^{(0)}=1\) and \eqref{lim:seed-derivatives}
into \eqref{eq:operator} gives
\begin{equation}\label{eq:seed-residual}
\begin{aligned}
 \F(1,m_j^{(0)}) &= \partial_t m_j^{(0)}+\Div(m_j^{(0)}\otimes m_j^{(0)})
       +\nabla P(1)-\Lc m_j^{(0)}\\
 &= \partial_t\biggl(\frac{jt}{T}\sin x_2\,\mathbf e_1\biggr)
       +0+P'(1)\nabla1+\mu\frac{jt}{T}\sin x_2\,\mathbf e_1\\
 &= \biggl(\frac{j}{T}+\mu\frac{jt}{T}\biggr)\sin x_2\,\mathbf e_1\\
 &= \frac{j}{T}(1+\mu t)\sin x_2\,\mathbf e_1\\
 &= -\frac{j}{T}(1+\mu t)
     \left[\underbrace{\partial_{x_2}\cos x_2}_{-\sin x_2}\,\mathbf e_1
          +\underbrace{\partial_{x_1}\cos x_2}_{0}\,\mathbf e_2\right]\\
 &= -\Div\biggl[\frac{j}{T}(1+\mu t)\cos x_2
        (\mathbf e_1\otimes\mathbf e_2+\mathbf e_2\otimes\mathbf e_1)\biggr].
\end{aligned}
\end{equation}
For the stress in \eqref{eq:relaxed}, add \([1+j(T^{-1}+\mu)]I\)
to the tensor in \eqref{eq:seed-residual}.
\begin{gather*}
 S_j^{(0)}(t,x)= [1+j(T^{-1}+\mu)]I+\frac{j}{T}(1+\mu t)\cos x_2
        (\mathbf e_1\otimes\mathbf e_2+\mathbf e_2\otimes\mathbf e_1),\\[0.7ex]
 \begin{aligned}
  (S_j^{(0)})^{\mathsf T} &= [1+j(T^{-1}+\mu)]I+\frac{j}{T}(1+\mu t)\cos x_2
         (\mathbf e_2\otimes\mathbf e_1+\mathbf e_1\otimes\mathbf e_2)\\
  &= S_j^{(0)}\in C^\infty([0,T]\times\T^d),
 \end{aligned}\\[0.7ex]
 -\Div S_j^{(0)}= -\underbrace{\nabla[1+j(T^{-1}+\mu)]}_{0}+\F(1,m_j^{(0)})= \F(r_j^{(0)},m_j^{(0)}).
\end{gather*}
For \(\xi\in\R^d\) and \(0\le t\le T\), Young's inequality,
\(|\cos x_2|\le1\), and \(\mu>0\) from \eqref{eq:coefficients} give
\begin{equation}\label{lim:seed-positive}
\begin{gathered}
 \begin{aligned}
  \xi\cdot(S_j^{(0)}-I)\xi &= j(T^{-1}+\mu)|\xi|^2
      +\frac{2j}{T}(1+\mu t)\cos x_2\,
          (\xi\cdot\mathbf e_1)(\xi\cdot\mathbf e_2)\\
  &\ge j(T^{-1}+\mu)|\xi|^2
      -\frac{j}{T}(1+\mu t)\,2|\xi\cdot\mathbf e_1|\,|\xi\cdot\mathbf e_2|\\
  &\ge j(T^{-1}+\mu)|\xi|^2
      -\frac{j}{T}(1+\mu t)
         \Bigl[(\xi\cdot\mathbf e_1)^2+(\xi\cdot\mathbf e_2)^2\Bigr]\\
  &\ge j(T^{-1}+\mu)|\xi|^2
      -\frac{j}{T}(1+\mu t)\sum_{l=1}^d(\xi\cdot\mathbf e_l)^2\\
  &= \biggl[j(T^{-1}+\mu)-\frac{j}{T}(1+\mu t)\biggr]|\xi|^2\\
  &= j\mu\biggl(1-\frac{t}{T}\biggr)|\xi|^2\\
  &\ge 0,
 \end{aligned}\\[0.7ex]
 \xi\cdot S_j^{(0)}\xi= |\xi|^2+\xi\cdot(S_j^{(0)}-I)\xi\ge |\xi|^2> 0\\
 (\xi\ne0).
\end{gathered}
\end{equation}
Substituting \(S_j^{(0)}\) into \eqref{in:stress-norms} and using
\(\int_{\T^d}1\,dx=1\), we obtain
\begin{equation}\label{lim:seed-cost}
\begin{aligned}
 \mathcal M(S_j^{(0)}) &= \int_0^T\!\int_{\T^d}\tr S_j^{(0)}(t,x)\,dx\,dt\\
 &= [1+j(T^{-1}+\mu)]\tr I\int_0^T\!\int_{\T^d}1\,dx\,dt\\
 &\quad+\frac{j}{T}(\mathbf e_1\cdot\mathbf e_2+\mathbf e_2\cdot\mathbf e_1)
            \int_0^T\!\int_{\T^d}(1+\mu t)\cos x_2\,dx\,dt\\
 &= d[1+j(T^{-1}+\mu)]\int_0^T1\,dt+0\\
 &= dT[1+j(T^{-1}+\mu)].
\end{aligned}
\end{equation}

On \(\T^d=(\R/2\pi\Z)^d\), the normalized averages are
\begin{gather*}
 \begin{aligned}
  \av{\sin^2 x_2} &= \int_{\T^d}\sin^2 x_2\,dx\\
  &= \frac{1}{(2\pi)^d}\int_{[-\pi,\pi]^d}\sin^2 x_2\,dx_1\cdots dx_d\\
  &= \frac{1}{(2\pi)^d}
        \biggl(\prod_{\substack{1\le l\le d\\l\ne2}}\int_{-\pi}^{\pi}1\,dx_l\biggr)
        \int_{-\pi}^{\pi}\sin^2 x_2\,dx_2\\
  &= \frac{(2\pi)^{d-1}}{(2\pi)^d}
          \int_{-\pi}^{\pi}\frac{1-\cos(2x_2)}{2}\,dx_2\\
  &= \frac{1}{4\pi}\biggl[x_2-\frac{\sin(2x_2)}{2}\biggr]_{-\pi}^{\pi}\\
  &= \frac{\pi-(-\pi)}{4\pi}\\
  &= \frac12,
 \end{aligned}\\[0.7ex]
 \av{\cos^2 x_2}= \int_{\T^d}(1-\sin^2 x_2)\,dx= 1-\frac12= \frac12.
\end{gather*}
Using the inhomogeneous \(H_x^1\) norm and testing its dual norm with
\(\zeta=\sin x_2\,\mathbf e_1\), we obtain
\begin{equation}\label{lim:shear-norm}
\begin{gathered}
 \begin{aligned}
  \|\sin x_2\,\mathbf e_1\|_{H_x^1}^2 &= \int_{\T^d}\Bigl(|\sin x_2\,\mathbf e_1|^2
                 +|\nabla(\sin x_2\,\mathbf e_1)|^2\Bigr)\,dx\\
  &= \int_{\T^d}\Bigl(\sin^2 x_2
                 +|\cos x_2\,\mathbf e_1\otimes\mathbf e_2|^2\Bigr)\,dx\\
  &= \av{\sin^2 x_2}+\av{\cos^2 x_2}\\
  &= \frac12+\frac12\\
  &= 1,
 \end{aligned}\\[0.7ex]
 \begin{aligned}
  \|\sin x_2\,\mathbf e_1\|_{H_x^{-1}} &= \sup_{\|\zeta\|_{H_x^1}\le1}
        \left|\int_{\T^d}(\sin x_2\,\mathbf e_1)\cdot\zeta\,dx\right|\\
  &\ge \int_{\T^d}(\sin x_2\,\mathbf e_1)\cdot(\sin x_2\,\mathbf e_1)\,dx\\
  &= \av{\sin^2 x_2}\\
  &= \frac12.
 \end{aligned}
\end{gathered}
\end{equation}
For distinct positive integers \(j,k\), the triangle inequality,
\eqref{eq:seed}, \eqref{lim:seed-neighborhood}, and \eqref{lim:shear-norm} give
\begin{equation}\label{lim:point-separation}
\begin{aligned}
 \MoveEqLeft[2] \|m_j(t)-m_k(t)\|_{H_x^{-1}}\\
 &= \Bigl\|m_j^{(0)}(t)-m_k^{(0)}(t)
     +\bigl(m_j(t)-m_j^{(0)}(t)\bigr)
     -\bigl(m_k(t)-m_k^{(0)}(t)\bigr)\Bigr\|_{H_x^{-1}}\\
 &\ge \|m_j^{(0)}(t)-m_k^{(0)}(t)\|_{H_x^{-1}}
        -\|m_j(t)-m_j^{(0)}(t)\|_{H_x^{-1}}
        -\|m_k(t)-m_k^{(0)}(t)\|_{H_x^{-1}}\\
 &\ge \biggl\|(j-k)\frac{t}{T}\sin x_2\,\mathbf e_1\biggr\|_{H_x^{-1}}
        -\|m_j-m_j^{(0)}\|_{C_tH_x^{-1}}
        -\|m_k-m_k^{(0)}\|_{C_tH_x^{-1}}\\
 &\ge |j-k|\frac{t}{T}\|\sin x_2\,\mathbf e_1\|_{H_x^{-1}}
          -\frac1{12}-\frac1{12}\\
 &\ge 1\cdot\frac{T/2}{T}\cdot\frac12-\frac16\\
 &= \frac14-\frac16\\
 &= \frac1{12}
        \qquad(T/2\le t\le T).
\end{aligned}
\end{equation}
For \(v\in L_x^2\), the Cauchy--Schwarz inequality gives
\begin{equation}\label{lim:dual-embedding}
\begin{aligned}
 \|v\|_{H_x^{-1}} &= \sup_{\|\zeta\|_{H_x^1}\le1}
        \left|\int_{\T^d}v\cdot\zeta\,dx\right|\\
 &\le \sup_{\|\zeta\|_{H_x^1}\le1}\int_{\T^d}|v|\,|\zeta|\,dx\\
 &\le \left(\int_{\T^d}|v|^2\,dx\right)^{1/2}
        \sup_{\|\zeta\|_{H_x^1}\le1}
          \left(\int_{\T^d}|\zeta|^2\,dx\right)^{1/2}\\
 &\le \|v\|_{L_x^2}\sup_{\|\zeta\|_{H_x^1}\le1}
          \left(\int_{\T^d}(|\zeta|^2+|\nabla\zeta|^2)\,dx\right)^{1/2}\\
 &\le \|v\|_{L_x^2}.
\end{aligned}
\end{equation}
For almost every \(t\), use the \(L_x^2\) representative of
\(m_j(t)-m_k(t)\) in \eqref{lim:dual-embedding}. Integrating
\eqref{lim:point-separation} then gives
\begin{equation}\label{lim:global-separation}
\begin{aligned}
 \|m_j-m_k\|_{L^2(Q_T)}^2 &= \int_0^T\!\int_{\T^d}|m_j(t,x)-m_k(t,x)|^2\,dx\,dt\\
 &= \underbrace{\int_0^{T/2}\|m_j(t)-m_k(t)\|_{L_x^2}^2\,dt}_{\ge0}
    +\int_{T/2}^T\|m_j(t)-m_k(t)\|_{L_x^2}^2\,dt\\
 &\ge \int_{T/2}^T\|m_j(t)-m_k(t)\|_{L_x^2}^2\,dt\\
 &\ge \int_{T/2}^T\|m_j(t)-m_k(t)\|_{H_x^{-1}}^2\,dt\\
 &\ge \int_{T/2}^T\biggl(\frac1{12}\biggr)^2\,dt\\
 &= \frac{T-T/2}{144}\\
 &= \frac{T}{288}\\
 &> 0.
\end{aligned}
\end{equation}
\end{proof}

The small increments in \eqref{eq:small-inc} control the initial traces.
To obtain strong \(L^2\) convergence as well, we choose the tolerances
in \eqref{eq:small-stress} with summable square roots, as required by
\eqref{eq:l2-inc}.

\begin{lemma}\label{lem:iteration}
Fix \(d\ge3\), \(0<T<\infty\) and parameters satisfying
\eqref{eq:coefficients} and \eqref{eq:indices}. Let
\((r^{(0)},m^{(0)},S^{(0)})\) be a relaxed triple satisfying
\eqref{eq:relaxed}, with \(r^{(0)}\equiv1\) and \(m^{(0)}(0)=0\).
There are relaxed triples \((r^{(n)},m^{(n)},S^{(n)})\), indexed by
the positive integers \(n\), with initial data \((1,0)\), satisfying
\[
 3/4\le r^{(n)}\le5/4,\qquad \mathcal M(S^{(n)})<4^{-n-1}.
\]
The densities converge strongly in \(C_tC_x^1\) to \(\rho\), and the
momenta converge strongly to a common \(m\) in \(C_tH_x^{-1}\),
\(L_t^p C_x^s\), and \(L^2(Q_T;\R^d)\). The limits satisfy
\[
 3/4\le\rho\le5/4,\qquad
 \rho(0)=1\ \text{in }C_x^1,\qquad m(0)=0\ \text{in }H_x^{-1},
 \qquad\|m-m^{(0)}\|_{C_tH_x^{-1}}\le1/12.
\]
\end{lemma}
\begin{proof}
Under \eqref{eq:coefficients} and \eqref{eq:indices}, apply
Proposition \ref{prop:step} recursively from level \(n-1\) to level \(n\)
with \(\epsilon_n=4^{-n-1}\), \(n\ge1\). For the resulting relaxed triples,
the initial-data identity and \eqref{eq:small-stress} give
\begin{equation}\label{lim:iter-data}
\begin{gathered}
 (r^{(n)},m^{(n)})(0)= (r^{(0)},m^{(0)})(0)
    +\sum_{\nu=1}^n
        \underbrace{(r^{(\nu)}-r^{(\nu-1)},m^{(\nu)}-m^{(\nu-1)})(0)}_{=(0,0)}= (1,0),\\
 \mathcal M(S^{(n)})< \epsilon_n= 4^{-n-1},\\
 \epsilon_1= 4^{-2}= \frac1{16}.
\end{gathered}
\end{equation}
For \(0\le n_0<n\), telescoping the increments and using \eqref{eq:small-inc},
we obtain
\begin{equation}\label{eq:tail}
\begin{aligned}
 \MoveEqLeft[2] \|r^{(n)}-r^{(n_0)}\|_{C_tC_x^1}
        +\|m^{(n)}-m^{(n_0)}\|_{C_tH_x^{-1}}
        +\|m^{(n)}-m^{(n_0)}\|_{L_t^pC_x^s}\\
 &= \left\|\sum_{\nu=n_0+1}^n(r^{(\nu)}-r^{(\nu-1)})\right\|_{C_tC_x^1}
    +\left\|\sum_{\nu=n_0+1}^n(m^{(\nu)}-m^{(\nu-1)})\right\|_{C_tH_x^{-1}}\\
 &\quad+\left\|\sum_{\nu=n_0+1}^n(m^{(\nu)}-m^{(\nu-1)})\right\|_{L_t^pC_x^s}\\
 &\le \sum_{\nu=n_0+1}^n
     \biggl(\|r^{(\nu)}-r^{(\nu-1)}\|_{C_tC_x^1}
         +\|m^{(\nu)}-m^{(\nu-1)}\|_{C_tH_x^{-1}}
         +\|m^{(\nu)}-m^{(\nu-1)}\|_{L_t^pC_x^s}\biggr)\\
 &\le \sum_{\nu=n_0+1}^n\epsilon_\nu\\
 &= \sum_{\nu=n_0+1}^n4^{-\nu-1}\\
 &= 4^{-n_0-2}\frac{1-4^{-(n-n_0)}}{1-1/4}\\
 &= \frac{4^{-n_0}-4^{-n}}{12}\\
 &\le \frac{4^{-n_0}}{12}\xrightarrow[n_0\to\infty]{}0.
\end{aligned}
\end{equation}
Taking \(n_0=0\) in \eqref{eq:tail} and using \(r^{(0)}\equiv1\), we get,
for \((t,x)\in[0,T]\times\T^d\),
\begin{equation}\label{lim:iter-density}
\begin{gathered}
 |r^{(n)}(t,x)-1|\le \|r^{(n)}-r^{(0)}\|_\infty\le \|r^{(n)}-r^{(0)}\|_{C_tC_x^1}\le \frac{1-4^{-n}}{12}\le \frac1{12},\\
 \frac34\le \frac{11}{12}= 1-\frac1{12}\le r^{(n)}(t,x)\le 1+\frac1{12}= \frac{13}{12}\le \frac54.
\end{gathered}
\end{equation}
For the first \(L^2\) increment, use \(S^{(0)}\in C^2([0,T]\times\T^d)\)
from Definition \ref{def:relaxed}, together with \eqref{in:stress-norms},
\eqref{eq:l2-inc}, and \eqref{lim:iter-data}.
\begin{gather*}
 \begin{aligned}
  0 &\le \mathcal M(S^{(0)})\\
  &= \int_0^T\!\int_{\T^d}\tr S^{(0)}(t,x)\,dx\,dt\\
  &\le \biggl(\max_{[0,T]\times\T^d}\tr S^{(0)}\biggr)
           \int_0^T\!\int_{\T^d}1\,dx\,dt\\
  &= T\max_{[0,T]\times\T^d}\tr S^{(0)}\\
  &< \infty,
 \end{aligned}\\[0.7ex]
 \|m^{(1)}-m^{(0)}\|_{L^2(Q_T)}\le \bigl(\|r^{(0)}\|_\infty\mathcal M(S^{(0)})\bigr)^{1/2}+\epsilon_1= \mathcal M(S^{(0)})^{1/2}+\frac1{16}< \infty.
\end{gather*}
For \(1\le n_0<n\), use the \(L^2(Q_T)\) triangle inequality and
\eqref{eq:l2-inc}, with \eqref{lim:iter-data} and \eqref{lim:iter-density}
at levels \(\nu-1\ge n_0\).
\begin{equation}\label{eq:strong-momentum}
\begin{aligned}
 \|m^{(n)}-m^{(n_0)}\|_{L^2(Q_T)} &= \left(\int_0^T\!\int_{\T^d}
        \left|\sum_{\nu=n_0+1}^n(m^{(\nu)}-m^{(\nu-1)})\right|^2\,dx\,dt\right)^{1/2}\\
 &\le \sum_{\nu=n_0+1}^n\|m^{(\nu)}-m^{(\nu-1)}\|_{L^2(Q_T)}\\
 &\le \sum_{\nu=n_0+1}^n
     \left[\biggl(\|r^{(\nu-1)}\|_\infty\mathcal M(S^{(\nu-1)})\biggr)^{1/2}
                 +\epsilon_\nu\right]\\
 &\le \sum_{\nu=n_0+1}^n
     \left[\biggl(\frac54\,4^{-(\nu-1)-1}\biggr)^{1/2}+4^{-\nu-1}\right]\\
 &= \sqrt{\frac54}\sum_{\nu=n_0+1}^n2^{-\nu}
        +\sum_{\nu=n_0+1}^n4^{-\nu-1}\\
 &= \sqrt{\frac54}\,2^{-n_0-1}\frac{1-2^{-(n-n_0)}}{1-1/2}
        +\frac{4^{-n_0}-4^{-n}}{12}\\
 &= \sqrt{\frac54}\,(2^{-n_0}-2^{-n})+\frac{4^{-n_0}-4^{-n}}{12}\\
 &\le \sqrt{\frac54}\,2^{-n_0}+\frac{4^{-n_0}}{12}
       \xrightarrow[n_0\to\infty]{}0.
\end{aligned}
\end{equation}

For each finite right-hand side below, use \eqref{lim:dual-embedding},
normalized \(dx\), and H\"older's inequality on \((0,T)\).
\begin{equation}\label{lim:identification}
\begin{gathered}
 \int_0^T\|v(t)\|_{H_x^{-1}}\,dt\le \int_0^T\max_{0\le t'\le T}\|v(t')\|_{H_x^{-1}}\,dt= T\|v\|_{C_tH_x^{-1}},\\[0.7ex]
 \begin{aligned}
  \int_0^T\|v(t)\|_{H_x^{-1}}\,dt &\le \int_0^T\left(\int_{\T^d}|v(t,x)|^2\,dx\right)^{1/2}\,dt\\
  &\le \int_0^T\|v(t)\|_{C_x^0}\left(\int_{\T^d}1\,dx\right)^{1/2}\,dt\\
  &\le \int_0^T\|v(t)\|_{C_x^s}\,dt\\
  &\le \left(\int_0^T1\,dt\right)^{1-1/p}
          \left(\int_0^T\|v(t)\|_{C_x^s}^p\,dt\right)^{1/p}\\
  &= T^{1-1/p}\|v\|_{L_t^p C_x^s}\qquad(p>1),
 \end{aligned}\\[0.7ex]
 \int_0^T\|v(t)\|_{H_x^{-1}}\,dt\le \int_0^T\|v(t)\|_{C_x^s}\,dt= \|v\|_{L_t^1 C_x^s}= T^{1-1/p}\|v\|_{L_t^p C_x^s}\qquad(p=1),\\[0.7ex]
 \begin{aligned}
  \int_0^T\|v(t)\|_{H_x^{-1}}\,dt &\le \int_0^T1\cdot\|v(t)\|_{L_x^2}\,dt\\
  &\le \left(\int_0^T1^2\,dt\right)^{1/2}
          \left(\int_0^T\!\int_{\T^d}|v(t,x)|^2\,dx\,dt\right)^{1/2}\\
  &= \sqrt{T}\,\|v\|_{L^2(Q_T)}.
 \end{aligned}
\end{gathered}
\end{equation}
By completeness, \eqref{eq:tail} gives \(r^{(n)}\to\rho\) in \(C_tC_x^1\)
and \(m^{(n)}\to m\) in \(C_tH_x^{-1}\).
For either strong limit \(v\) given by \eqref{eq:tail} in \(L_t^pC_x^s\)
or by \eqref{eq:strong-momentum} in \(L^2(Q_T)\), \eqref{lim:identification} gives
\begin{align*}
 \int_0^T\|v(t)-m(t)\|_{H_x^{-1}}\,dt
 &\le\int_0^T\|v(t)-m^{(n)}(t)\|_{H_x^{-1}}\,dt
      +\int_0^T\|m^{(n)}(t)-m(t)\|_{H_x^{-1}}\,dt\\
 &\le T\|m^{(n)}-m\|_{C_tH_x^{-1}}\\
 &\quad+
 \begin{cases}
 T^{1-1/p}\|m^{(n)}-v\|_{L_t^pC_x^s},
      &m^{(n)}\to v\ \text{in }L_t^pC_x^s,\\
 \sqrt{T}\,\|m^{(n)}-v\|_{L^2(Q_T)},
      &m^{(n)}\to v\ \text{in }L^2(Q_T)
 \end{cases}
 \ \longrightarrow 0,\\
 v(t)&=m(t)\quad\text{in }H_x^{-1}\text{ for almost every }t,\\
 m&\in C_tH_x^{-1}\cap L_t^pC_x^s\cap L^2(Q_T;\R^d).
\end{align*}
Letting \(n\to\infty\) with \(n_0\) fixed in \eqref{eq:tail} and
\eqref{eq:strong-momentum}, we obtain
\begin{gather*}
 \begin{aligned}
  \MoveEqLeft[2] \|\rho-r^{(n_0)}\|_{C_tC_x^1}
      +\|m-m^{(n_0)}\|_{C_tH_x^{-1}}+\|m-m^{(n_0)}\|_{L_t^pC_x^s}\\
  &= \lim_{n\to\infty}
      \Bigl(\|r^{(n)}-r^{(n_0)}\|_{C_tC_x^1}
           +\|m^{(n)}-m^{(n_0)}\|_{C_tH_x^{-1}}
           +\|m^{(n)}-m^{(n_0)}\|_{L_t^pC_x^s}\Bigr)\\
  &\le \lim_{n\to\infty}\frac{4^{-n_0}-4^{-n}}{12}\\
  &= \frac{4^{-n_0}}{12}\qquad(n_0\ge0),
 \end{aligned}\\[0.7ex]
 \begin{aligned}
  \MoveEqLeft[2] \|m-m^{(n_0)}\|_{L^2(Q_T)}\\
  &= \lim_{n\to\infty}\|m^{(n)}-m^{(n_0)}\|_{L^2(Q_T)}\\
  &\le \sqrt{\frac54}\,2^{-n_0}+\frac{4^{-n_0}}{12}\qquad(n_0\ge1).
 \end{aligned}
\end{gather*}
Evaluating at \(t=0\) using \eqref{lim:iter-data}, and then taking
\(n_0=0\) for \((t,x)\in[0,T]\times\T^d\), gives
\begin{gather*}
 \begin{aligned}
  \|\rho(0)-1\|_{C_x^1}+\|m(0)\|_{H_x^{-1}} &= \|\rho(0)-r^{(n)}(0)\|_{C_x^1}
        +\|m(0)-m^{(n)}(0)\|_{H_x^{-1}}\\
  &\le \|\rho-r^{(n)}\|_{C_tC_x^1}+\|m-m^{(n)}\|_{C_tH_x^{-1}}\\
  &\le \frac{4^{-n}}{12}\\
  &\longrightarrow 0,
 \end{aligned}\\[0.7ex]
 \rho(0)= 1\quad\text{in }C_x^1,\\
 m(0)= 0\quad\text{in }H_x^{-1},\\
 |\rho(t,x)-1|+\|m-m^{(0)}\|_{C_tH_x^{-1}}\le \|\rho-r^{(0)}\|_{C_tC_x^1}+\|m-m^{(0)}\|_{C_tH_x^{-1}}\le \frac1{12},\\
 \frac34\le 1-\frac1{12}\le \rho(t,x)\le 1+\frac1{12}\le \frac54,\\
 \|m-m^{(0)}\|_{C_tH_x^{-1}}\le \frac1{12}.
\end{gather*}
\end{proof}

The remaining limit concerns the balance laws. Uniform control of the
reciprocal density permits passage to the velocity and the momentum
square, and positivity controls the action of the stress on vector tests.

\begin{lemma}\label{lem:weak-closure}
Fix \(d\ge3\), \(0<T<\infty\) and coefficients satisfying
\eqref{eq:coefficients}. Let \((r^{(n)},m^{(n)},S^{(n)})\), \(n\ge1\),
be relaxed triples satisfying \eqref{eq:relaxed} with initial data
\((1,0)\) and \(3/4\le r^{(n)}\le5/4\). Suppose that, for a density
\(\rho\in C([0,T]\times\T^d)\) and a momentum \(m\in L^2(Q_T;\R^d)\),
\begin{equation}\label{lim:closure-input}
 \|r^{(n)}-\rho\|_\infty+
 \|m^{(n)}-m\|_{L^2(Q_T)}+\mathcal M(S^{(n)})\longrightarrow0.
\end{equation}
Then \((\rho,m)\) satisfies \eqref{eq:mass-test} and \eqref{eq:mom-test}.
\end{lemma}
\begin{proof}
Take integral norms on \(Q_T\), with the operator norm for matrices.
By \eqref{lim:closure-input} and the bounds on \(r^{(n)}\), for
\((t,x)\in[0,T]\times\T^d\),
\begin{equation}\label{lim:reciprocal}
\begin{gathered}
 |r^{(n)}(t,x)-\rho(t,x)|\le \|r^{(n)}-\rho\|_\infty\longrightarrow 0,\\
 \frac34\le \lim_{n\to\infty}r^{(n)}(t,x)= \rho(t,x)\le \frac54,\\
 \biggl\|\frac1{r^{(n)}}-\frac1\rho\biggr\|_\infty= \biggl\|\frac{\rho-r^{(n)}}{r^{(n)}\rho}\biggr\|_\infty\le \frac{1}{(3/4)^2}\|r^{(n)}-\rho\|_\infty= \frac{16}{9}\|r^{(n)}-\rho\|_\infty\longrightarrow 0.
\end{gathered}
\end{equation}
Adding and subtracting \(m/r^{(n)}\) and using \eqref{lim:reciprocal}, we obtain
\begin{equation}\label{eq:velocity-limit}
\begin{aligned}
 \biggl\|\frac{m^{(n)}}{r^{(n)}}-\frac m\rho\biggr\|_2 &= \left(\int_{Q_T}\left|\frac{m^{(n)}-m}{r^{(n)}}
             +m\biggl(\frac1{r^{(n)}}-\frac1\rho\biggr)\right|^2\,dx\,dt\right)^{1/2}\\
 &\le \left(\int_{Q_T}\frac{|m^{(n)}-m|^2}{(r^{(n)})^2}\,dx\,dt\right)^{1/2}
     +\left(\int_{Q_T}|m|^2\biggl|\frac1{r^{(n)}}-\frac1\rho\biggr|^2\,dx\,dt\right)^{1/2}\\
 &\le \frac43\|m^{(n)}-m\|_2
        +\|m\|_2\biggl\|\frac1{r^{(n)}}-\frac1\rho\biggr\|_\infty\\
 &\le \frac43\|m^{(n)}-m\|_2
        +\frac{16}{9}\|m\|_2\|r^{(n)}-\rho\|_\infty\\
 &\longrightarrow 0.
\end{aligned}
\end{equation}
For \(0\le\theta\le1\), the fundamental theorem of calculus and
\eqref{eq:coefficients} give
\begin{equation}\label{eq:pressure-limit}
\begin{gathered}
 \frac34\le (1-\theta)\rho+\theta r^{(n)}\le \frac54,\\[0.7ex]
 \begin{aligned}
  \|P(r^{(n)})-P(\rho)\|_\infty &= \biggl\|\bigl[P\bigl(\rho+\theta(r^{(n)}-\rho)\bigr)
                           \bigr]_{\theta=0}^{\theta=1}\biggr\|_\infty\\
  &= \left\|\int_0^1\frac{d}{d\theta}P\bigl(\rho+\theta(r^{(n)}-\rho)\bigr)
                   \,d\theta\right\|_\infty\\
  &= \left\|\int_0^1 P'\Bigl((1-\theta)\rho+\theta r^{(n)}\Bigr)
                        (r^{(n)}-\rho)\,d\theta\right\|_\infty\\
  &\le \|r^{(n)}-\rho\|_\infty
         \int_0^1\max_{3/4\le y\le5/4}|P'(y)|\,d\theta\\
  &= \max_{3/4\le y\le5/4}|P'(y)|\,\|r^{(n)}-\rho\|_\infty\\
  &\longrightarrow 0.
 \end{aligned}
\end{gathered}
\end{equation}
Using \(\|v\otimes w\|_{\op}=|v|\,|w|\), Cauchy--Schwarz,
\eqref{lim:reciprocal}, and \eqref{lim:closure-input}, we find
\begin{equation}\label{eq:flux-limit}
\begin{aligned}
 \MoveEqLeft[2] \biggl\|\frac{m^{(n)}\otimes m^{(n)}}{r^{(n)}}
                    -\frac{m\otimes m}{\rho}\biggr\|_1\\
 &= \int_{Q_T}\left\|\frac{m^{(n)}\otimes m^{(n)}-m\otimes m}{r^{(n)}}
          +\biggl(\frac1{r^{(n)}}-\frac1\rho\biggr)m\otimes m\right\|_{\op}\,dx\,dt\\
 &= \int_{Q_T}\left\|
        \frac{(m^{(n)}-m)\otimes m^{(n)}+m\otimes(m^{(n)}-m)}{r^{(n)}}
        +\biggl(\frac1{r^{(n)}}-\frac1\rho\biggr)m\otimes m\right\|_{\op}\,dx\,dt\\
 &\le \frac43\int_{Q_T}|m^{(n)}-m|\,|m^{(n)}|\,dx\,dt
       +\frac43\int_{Q_T}|m|\,|m^{(n)}-m|\,dx\,dt\\
 &\quad+\biggl\|\frac1{r^{(n)}}-\frac1\rho\biggr\|_\infty
           \int_{Q_T}|m|^2\,dx\,dt\\
 &\le \frac43\|m^{(n)}-m\|_2\Bigl(\|m^{(n)}\|_2+\|m\|_2\Bigr)
       +\biggl\|\frac1{r^{(n)}}-\frac1\rho\biggr\|_\infty\|m\|_2^2\\
 &\le \frac43\|m^{(n)}-m\|_2\Bigl(\|m^{(n)}-m\|_2+2\|m\|_2\Bigr)
       +\frac{16}{9}\|r^{(n)}-\rho\|_\infty\|m\|_2^2\\
 &\longrightarrow 0.
\end{aligned}
\end{equation}

Fix the tests \(\varphi,\zeta\) of Definition \ref{def:solution}.
At each point, use an orthonormal eigenbasis \(\xi_1,\ldots,\xi_d\)
of \(S^{(n)}\). Positivity in Definition \ref{def:relaxed},
\eqref{in:stress-norms}, and \eqref{lim:closure-input} give
\begin{equation}\label{eq:defect-limit}
\begin{gathered}
 \begin{aligned}
  |S^{(n)}:\nabla\zeta| &= \left|\left(\sum_{i=1}^d(\xi_i\cdot S^{(n)}\xi_i)\,
                              \xi_i\otimes\xi_i\right):\nabla\zeta\right|\\
  &= \left|\sum_{i=1}^d(\xi_i\cdot S^{(n)}\xi_i)
                         (\xi_i\cdot(\nabla\zeta)\xi_i)\right|\\
  &\le \sum_{i=1}^d(\xi_i\cdot S^{(n)}\xi_i)\,|\xi_i|\,|(\nabla\zeta)\xi_i|\\
  &\le \|\nabla\zeta\|_{\op}\sum_{i=1}^d(\xi_i\cdot S^{(n)}\xi_i)\\
  &= \|\nabla\zeta\|_{\op}\tr S^{(n)},
 \end{aligned}\\[0.7ex]
 \begin{aligned}
  \left|\int_{Q_T}S^{(n)}:\nabla\zeta\,dx\,dt\right| &\le \int_{Q_T}|S^{(n)}:\nabla\zeta|\,dx\,dt\\
  &\le \|\nabla\zeta\|_\infty\int_0^T\!\int_{\T^d}\tr S^{(n)}\,dx\,dt\\
  &= \|\nabla\zeta\|_\infty\mathcal M(S^{(n)})\\
  &\longrightarrow 0.
 \end{aligned}
\end{gathered}
\end{equation}
For a periodic \(C^1\) tensor \(D\), integration in \(x_j\) at fixed \(t\) gives
\begin{gather*}
 \begin{aligned}
  \av{\partial_{x_j}(D_{ij}\zeta_i)} &= \frac{1}{(2\pi)^d}\int_{[-\pi,\pi]^{d-1}}
        \left(\int_{-\pi}^{\pi}\partial_{x_j}(D_{ij}\zeta_i)\,dx_j\right)
        \prod_{l\ne j}dx_l\\
  &= \frac{1}{(2\pi)^d}\int_{[-\pi,\pi]^{d-1}}
        \underbrace{[D_{ij}\zeta_i]_{x_j=-\pi}^{x_j=\pi}}_{=0}
        \prod_{l\ne j}dx_l\\
  &= 0,
 \end{aligned}\\[0.7ex]
 \av{(\Div D)\cdot\zeta}= \sum_{i,j=1}^d
       (\av{\partial_{x_j}(D_{ij}\zeta_i)}
              -\av{D_{ij}\partial_{x_j}\zeta_i})= -\av{D:\nabla\zeta}.
\end{gather*}
For smooth periodic \(v\), integrating twice in space yields
\begin{equation}\label{lim:adjoint}
\begin{aligned}
 \av{\Lc v\cdot\zeta} &= \mu\sum_{i,j=1}^d\av{(\partial_{x_j}^2v_i)\zeta_i}
    +(\mu+\lambda)\sum_{i,j=1}^d\av{(\partial_{x_i}\partial_{x_j}v_j)\zeta_i}\\
 &= -\mu\sum_{i,j=1}^d\av{(\partial_{x_j}v_i)(\partial_{x_j}\zeta_i)}
    -(\mu+\lambda)\sum_{i,j=1}^d\av{(\partial_{x_j}v_j)(\partial_{x_i}\zeta_i)}\\
 &= -\mu\av{\nabla v:\nabla\zeta}
    -(\mu+\lambda)\av{(\Div v)(\Div\zeta)}\\
 &= \mu\sum_{i,j=1}^d\av{v_i\partial_{x_j}^2\zeta_i}
    +(\mu+\lambda)\sum_{i,j=1}^d\av{v_j\partial_{x_j}\partial_{x_i}\zeta_i}\\
 &= \mu\av{v\cdot\Delta\zeta}
    +(\mu+\lambda)\av{v\cdot\nabla\Div\zeta}\\
 &= \av{v\cdot\Lc\zeta}.
\end{aligned}
\end{equation}
Since the tests vanish near \(T\), the initial data \((1,0)\) give
\begin{gather*}
 -[\av{r^{(n)}\varphi}]_{t=0}^{t=T}= \av{r^{(n)}(0)\varphi(0)}-\av{r^{(n)}(T)\varphi(T)}= \av{1\cdot\varphi(0)}-0= \av{\varphi(0)},\\
 -[\av{m^{(n)}\cdot\zeta}]_{t=0}^{t=T}= \av{m^{(n)}(0)\cdot\zeta(0)}-\av{m^{(n)}(T)\cdot\zeta(T)}= 0-0= 0.
\end{gather*}
Testing the mass equation in \eqref{eq:relaxed} gives
\begin{equation}\label{lim:test-r}
\begin{aligned}
 0 &= -\int_{Q_T}(\partial_t r^{(n)}+\Div m^{(n)})\varphi\,dx\,dt\\
 &= -[\av{r^{(n)}\varphi}]_{t=0}^{t=T}
     -\int_0^T\underbrace{\av{\Div(\varphi m^{(n)})}}_{=0}\,dt
     +\int_{Q_T}(r^{(n)}\partial_t\varphi+m^{(n)}\cdot\nabla\varphi)\,dx\,dt\\
 &= \int_{Q_T}(r^{(n)}\partial_t\varphi+m^{(n)}\cdot\nabla\varphi)\,dx\,dt
      +\av{\varphi(0)}.
\end{aligned}
\end{equation}
In the momentum equation of \eqref{eq:relaxed}, use \eqref{eq:operator},
\(\Div(P(r^{(n)})I)=\nabla P(r^{(n)})\),
\(I:\nabla\zeta=\sum_{i=1}^d\partial_{x_i}\zeta_i=\Div\zeta\), and
\eqref{lim:adjoint} with \(v=m^{(n)}/r^{(n)}\).
\begin{equation}\label{lim:test-m}
\begin{aligned}
 0 &= -\int_{Q_T}\Bigl(\F(r^{(n)},m^{(n)})+\Div S^{(n)}\Bigr)\cdot\zeta\,dx\,dt\\
 &= -\int_{Q_T}\left[\partial_t m^{(n)}
       +\Div\biggl(\frac{m^{(n)}\otimes m^{(n)}}{r^{(n)}}
                      +P(r^{(n)})I+S^{(n)}\biggr)
       -\Lc\biggl(\frac{m^{(n)}}{r^{(n)}}\biggr)\right]\cdot\zeta\,dx\,dt\\
 &= -[\av{m^{(n)}\cdot\zeta}]_{t=0}^{t=T}
     +\int_{Q_T}m^{(n)}\cdot\partial_t\zeta\,dx\,dt\\
 &\quad+\int_{Q_T}\biggl(\frac{m^{(n)}\otimes m^{(n)}}{r^{(n)}}
                    +P(r^{(n)})I+S^{(n)}\biggr):\nabla\zeta\,dx\,dt
     +\int_0^T\av{\Lc\biggl(\frac{m^{(n)}}{r^{(n)}}\biggr)\cdot\zeta}\,dt\\
 &= \int_{Q_T}\biggl(m^{(n)}\cdot\partial_t\zeta
         +\frac{m^{(n)}\otimes m^{(n)}}{r^{(n)}}:\nabla\zeta
         +P(r^{(n)})\Div\zeta\biggr)\,dx\,dt\\
 &\quad+\int_{Q_T}\biggl(\frac{m^{(n)}}{r^{(n)}}\cdot\Lc\zeta
                               +S^{(n)}:\nabla\zeta\biggr)\,dx\,dt.
\end{aligned}
\end{equation}

Subtracting \eqref{lim:test-r} from the pairing in \eqref{eq:mass-test}
and using \eqref{lim:closure-input}, we obtain
\begin{equation}\label{lim:mass-pairing}
\begin{gathered}
 \begin{aligned}
  \left|\int_{Q_T}(\rho\,\partial_t\varphi+m\cdot\nabla\varphi)\,dx\,dt
                    +\av{\varphi(0)}\right| &= \left|\int_{Q_T}\bigl((\rho-r^{(n)})\partial_t\varphi
                     +(m-m^{(n)})\cdot\nabla\varphi\bigr)\,dx\,dt\right|\\
  &\le \int_{Q_T}|\rho-r^{(n)}|\,|\partial_t\varphi|\,dx\,dt
       +\int_{Q_T}|m-m^{(n)}|\,|\nabla\varphi|\,dx\,dt\\
  &\le \|\rho-r^{(n)}\|_\infty\|\partial_t\varphi\|_1
         +\|m-m^{(n)}\|_2\|\nabla\varphi\|_2\\
  &\longrightarrow 0,
 \end{aligned}\\[0.7ex]
 \int_{Q_T}(\rho\,\partial_t\varphi+m\cdot\nabla\varphi)\,dx\,dt
               +\av{\varphi(0)}= 0.
\end{gathered}
\end{equation}
For a symmetric \(D\), use an orthonormal eigenbasis \(\xi_1,\ldots,\xi_d\) of \(D\).
\begin{equation}\label{lim:symmetric-contraction}
\begin{aligned}
 |D:\nabla\zeta| &= \left|\sum_{i=1}^d(\xi_i\cdot D\xi_i)
                        (\xi_i\cdot(\nabla\zeta)\xi_i)\right|\\
 &\le \sum_{i=1}^d|\xi_i\cdot D\xi_i|\,|\xi_i\cdot(\nabla\zeta)\xi_i|\\
 &\le \sum_{i=1}^d\|D\|_{\op}\|\nabla\zeta\|_{\op}|\xi_i|^4\\
 &= d\,\|D\|_{\op}\|\nabla\zeta\|_{\op}.
\end{aligned}
\end{equation}
Subtract \eqref{lim:test-m} from the pairing in \eqref{eq:mom-test}.
Since \((v\otimes v)^{\mathsf T}=v\otimes v\), apply
\eqref{lim:symmetric-contraction} to the flux difference. By
\eqref{lim:closure-input}, \eqref{eq:flux-limit}, \eqref{eq:pressure-limit},
\eqref{eq:velocity-limit}, and \eqref{eq:defect-limit},
\begin{equation}\label{lim:mom-pairing}
\begin{gathered}
 \begin{aligned}
  \MoveEqLeft[2] \left|\int_{Q_T}\biggl(m\cdot\partial_t\zeta
        +\frac{m\otimes m}{\rho}:\nabla\zeta+P(\rho)\Div\zeta
        +\frac m\rho\cdot\Lc\zeta\biggr)\,dx\,dt\right|\\
  &= \biggl|\int_{Q_T}\biggl[(m-m^{(n)})\cdot\partial_t\zeta
        +\biggl(\frac{m\otimes m}{\rho}
                   -\frac{m^{(n)}\otimes m^{(n)}}{r^{(n)}}\biggr):\nabla\zeta\\
  &\quad+\bigl(P(\rho)-P(r^{(n)})\bigr)\Div\zeta
           +\biggl(\frac m\rho-\frac{m^{(n)}}{r^{(n)}}\biggr)\cdot\Lc\zeta
        \biggr]\,dx\,dt-\int_{Q_T}S^{(n)}:\nabla\zeta\,dx\,dt\biggr|\\
  &\le \int_{Q_T}|m-m^{(n)}|\,|\partial_t\zeta|\,dx\,dt
      +d\int_{Q_T}\biggl\|\frac{m\otimes m}{\rho}
          -\frac{m^{(n)}\otimes m^{(n)}}{r^{(n)}}\biggr\|_{\op}
                     \|\nabla\zeta\|_{\op}\,dx\,dt\\
  &\quad+\int_{Q_T}|P(\rho)-P(r^{(n)})|\,|\Div\zeta|\,dx\,dt
      +\int_{Q_T}\biggl|\frac m\rho-\frac{m^{(n)}}{r^{(n)}}\biggr|
                       |\Lc\zeta|\,dx\,dt\\
  &\quad+\left|\int_{Q_T}S^{(n)}:\nabla\zeta\,dx\,dt\right|\\
  &\le \|m-m^{(n)}\|_2\|\partial_t\zeta\|_2
      +d\biggl\|\frac{m\otimes m}{\rho}
           -\frac{m^{(n)}\otimes m^{(n)}}{r^{(n)}}\biggr\|_1\|\nabla\zeta\|_\infty\\
  &\quad+\|P(\rho)-P(r^{(n)})\|_\infty\|\Div\zeta\|_1
      +\biggl\|\frac m\rho-\frac{m^{(n)}}{r^{(n)}}\biggr\|_2\|\Lc\zeta\|_2\\
  &\quad+\|\nabla\zeta\|_\infty\mathcal M(S^{(n)})\longrightarrow0,
 \end{aligned}\\[0.7ex]
 \int_{Q_T}\biggl(m\cdot\partial_t\zeta
       +\frac{m\otimes m}{\rho}:\nabla\zeta+P(\rho)\Div\zeta
       +\frac m\rho\cdot\Lc\zeta\biggr)\,dx\,dt= 0.
\end{gathered}
\end{equation}
\end{proof}

\section{Proof of the main theorem}\label{sec:limit}
\begin{proof}[Proof of Theorem \ref{thm:main}]
Fix an integer \(d\ge3\), \(0<T<\infty\), and parameters satisfying
\eqref{eq:coefficients} and \eqref{eq:indices}. For each positive integer
\(j\), take the relaxed triple of Lemma \ref{lem:seed-separation}.
By \eqref{eq:seed} and \eqref{lim:seed-positive},
\begin{gather*}
 r_j^{(0)}(t,x)= 1,\\
 m_j^{(0)}(t,x)= \frac{jt}{T}\sin x_2\,\mathbf e_1,\\
 (r_j^{(0)},m_j^{(0)})(0,x)= \biggl(1,\frac{j\cdot0}{T}\sin x_2\,\mathbf e_1\biggr)= (1,0),\\
 \xi\cdot S_j^{(0)}\xi= |\xi|^2+\xi\cdot(S_j^{(0)}-I)\xi\ge |\xi|^2> 0\\
 (\xi\ne0).
\end{gather*}
Apply Lemma \ref{lem:iteration} to this triple. For its iterates
\((r_j^{(n)},m_j^{(n)},S_j^{(n)})\), \eqref{eq:l2-inc},
\eqref{lim:seed-cost}, \eqref{lim:iter-data}, and \eqref{lim:iter-density} give
\begin{gather*}
 \begin{aligned}
  \|m_j^{(1)}-m_j^{(0)}\|_{L^2(Q_T)} &\le \bigl(\|r_j^{(0)}\|_\infty\,\mathcal M(S_j^{(0)})\bigr)^{1/2}
          +\epsilon_1\\
  &= \left(d[1+j(T^{-1}+\mu)]\int_0^T1\,dt\right)^{1/2}+4^{-2}\\
  &= \bigl(dT[1+j(T^{-1}+\mu)]\bigr)^{1/2}+\frac1{16}\\
  &< \infty,
 \end{aligned}\\[0.7ex]
 (r_j^{(n)},m_j^{(n)})(0)= (r_j^{(0)},m_j^{(0)})(0)= (1,0),\\
 0\le \mathcal M(S_j^{(n)})< 4^{-n-1}\qquad(n\ge1),\\
 \frac34\le 1-\frac1{12}\le r_j^{(n)}(t,x)\le 1+\frac1{12}\le \frac54
  \qquad((t,x)\in[0,T]\times\T^d).
\end{gather*}

Let \(\rho_j\in C_tC_x^1\) and
\(m_j\in C_tH_x^{-1}\cap L_t^pC_x^s\cap L^2(Q_T;\R^d)\) be the strong
limits from Lemma \ref{lem:iteration}. Fix the lower index \(n\) and
let the upper index \(\nu\) tend to infinity in \eqref{eq:tail} and
\eqref{eq:strong-momentum}. Then
\begin{gather*}
 \begin{aligned}
  \MoveEqLeft[2] \|\rho_j-r_j^{(n)}\|_{C_tC_x^1}
       +\|m_j-m_j^{(n)}\|_{C_tH_x^{-1}}
       +\|m_j-m_j^{(n)}\|_{L_t^pC_x^s}\\
  &= \lim_{\nu\to\infty}\biggl(
         \|r_j^{(\nu)}-r_j^{(n)}\|_{C_tC_x^1}
        +\|m_j^{(\nu)}-m_j^{(n)}\|_{C_tH_x^{-1}}
        +\|m_j^{(\nu)}-m_j^{(n)}\|_{L_t^pC_x^s}\biggr)\\
  &\le \lim_{\nu\to\infty}\frac{4^{-n}-4^{-\nu}}{12}\\
  &= \frac{4^{-n}}{12}\qquad(n\ge0),
 \end{aligned}\\[0.7ex]
 \begin{aligned}
  \MoveEqLeft[2] \|m_j-m_j^{(n)}\|_{L^2(Q_T)}\\
  &= \lim_{\nu\to\infty}\|m_j^{(\nu)}-m_j^{(n)}\|_{L^2(Q_T)}\\
  &\le \lim_{\nu\to\infty}
      \biggl[\sqrt{\frac54}\,(2^{-n}-2^{-\nu})
           +\frac{4^{-n}-4^{-\nu}}{12}\biggr]\\
  &= \sqrt{\frac54}\,2^{-n}+\frac{4^{-n}}{12}\qquad(n\ge1).
 \end{aligned}
\end{gather*}
Substituting these bounds and \eqref{lim:iter-data} into the three terms
of \eqref{lim:closure-input}, for \(n\ge1\) we obtain
\begin{equation}\label{lim:branch-closure}
\begin{aligned}
 0 &\le \|r_j^{(n)}-\rho_j\|_\infty
       +\|m_j^{(n)}-m_j\|_{L^2(Q_T)}+\mathcal M(S_j^{(n)})\\
 &\le \|r_j^{(n)}-\rho_j\|_{C_tC_x^1}
       +\|m_j^{(n)}-m_j\|_{L^2(Q_T)}+4^{-n-1}\\
 &\le \frac{4^{-n}}{12}
       +\sqrt{\frac54}\,2^{-n}+\frac{4^{-n}}{12}+4^{-n-1}\\
 &= \sqrt{\frac54}\,2^{-n}
      +\biggl(\frac1{12}+\frac1{12}+\frac14\biggr)4^{-n}\\
 &= \sqrt{\frac54}\,2^{-n}+\frac5{12}\,4^{-n}\\
 &\longrightarrow 0.
\end{aligned}
\end{equation}
Evaluating the uniform bounds at \(t=0\) using \eqref{lim:iter-data},
and taking \(n=0\) in the first tail bound, gives
\begin{gather*}
 \begin{aligned}
  \|\rho_j(0)-1\|_{C_x^1}+\|m_j(0)\|_{H_x^{-1}} &= \|\rho_j(0)-r_j^{(n)}(0)\|_{C_x^1}
      +\|m_j(0)-m_j^{(n)}(0)\|_{H_x^{-1}}\\
  &\le \|\rho_j-r_j^{(n)}\|_{C_tC_x^1}
      +\|m_j-m_j^{(n)}\|_{C_tH_x^{-1}}\\
  &\le \frac{4^{-n}}{12}\\
  &\longrightarrow 0,
 \end{aligned}\\[0.7ex]
 \rho_j(0)= 1\quad\text{in }C_x^1,\\
 m_j(0)= 0\quad\text{in }H_x^{-1},\\
 |\rho_j(t,x)-1|+\|m_j-m_j^{(0)}\|_{C_tH_x^{-1}}\le \|\rho_j-r_j^{(0)}\|_{C_tC_x^1}
        +\|m_j-m_j^{(0)}\|_{C_tH_x^{-1}}\le \frac1{12},\\
 \frac34\le \frac{11}{12}\le \rho_j(t,x)\le \frac{13}{12}\le \frac54
  \qquad((t,x)\in[0,T]\times\T^d).
\end{gather*}

For the smooth periodic tests \(\varphi,\zeta\) vanishing near \(T\) in
Definition \ref{def:solution}, apply Lemma \ref{lem:weak-closure} using
\eqref{lim:branch-closure}. For \eqref{eq:mass-test},
\eqref{lim:test-r} and \eqref{lim:mass-pairing} give
\begin{align*}
 \int_{Q_T}(\rho_j\partial_t\varphi+m_j\cdot\nabla\varphi)\,dx\,dt
        +\av{\varphi(0)} &= \lim_{n\to\infty}
    \left[\int_{Q_T}(r_j^{(n)}\partial_t\varphi
                +m_j^{(n)}\cdot\nabla\varphi)\,dx\,dt+\av{\varphi(0)}\right]\\
 &= 0.
\end{align*}
For \eqref{eq:mom-test}, use \eqref{eq:defect-limit},
\eqref{lim:test-m}, and \eqref{lim:mom-pairing} to obtain
\begin{gather*}
 \begin{aligned}
  \MoveEqLeft[2] \left|\int_{Q_T}S_j^{(n)}:\nabla\zeta\,dx\,dt\right|\\
  &\le \|\nabla\zeta\|_\infty\int_0^T\av{\tr S_j^{(n)}}\,dt\\
  &= \|\nabla\zeta\|_\infty\mathcal M(S_j^{(n)})\\
  &\le 4^{-n-1}\|\nabla\zeta\|_\infty\\
  &\longrightarrow 0,
 \end{aligned}\\[0.7ex]
 \begin{aligned}
  \MoveEqLeft[2] \int_{Q_T}\biggl(m_j\cdot\partial_t\zeta
         +\frac{m_j\otimes m_j}{\rho_j}:\nabla\zeta
         +P(\rho_j)\Div\zeta+\frac{m_j}{\rho_j}\cdot\Lc\zeta\biggr)\,dx\,dt\\
  &= \lim_{n\to\infty}\int_{Q_T}\biggl(m_j^{(n)}\cdot\partial_t\zeta
         +\frac{m_j^{(n)}\otimes m_j^{(n)}}{r_j^{(n)}}:\nabla\zeta
         +P(r_j^{(n)})\Div\zeta+\frac{m_j^{(n)}}{r_j^{(n)}}\cdot\Lc\zeta
         \biggr)\,dx\,dt\\
  &= -\lim_{n\to\infty}\int_{Q_T}S_j^{(n)}:\nabla\zeta\,dx\,dt\\
  &= 0.
 \end{aligned}
\end{gather*}

For distinct positive integers \(j,k\), the \(n=0\) bound on each branch
gives \eqref{lim:seed-neighborhood}. Using \eqref{eq:seed} and
\eqref{lim:shear-norm} in \eqref{lim:point-separation}, for \(T/2\le t\le T\)
we have
\begin{align*}
 \|m_j(t)-m_k(t)\|_{H_x^{-1}} &\ge \|m_j^{(0)}(t)-m_k^{(0)}(t)\|_{H_x^{-1}}
       -\|m_j-m_j^{(0)}\|_{C_tH_x^{-1}}
       -\|m_k-m_k^{(0)}\|_{C_tH_x^{-1}}\\
 &\ge \biggl\|(j-k)\frac{t}{T}\sin x_2\,\mathbf e_1\biggr\|_{H_x^{-1}}
         -\frac1{12}-\frac1{12}\\
 &= |j-k|\frac{t}{T}\|\sin x_2\,\mathbf e_1\|_{H_x^{-1}}-\frac16\\
 &\ge 1\cdot\frac{T/2}{T}\cdot\frac12-\frac16\\
 &= \frac14-\frac16\\
 &= \frac1{12}.
\end{align*}
Applying \eqref{lim:dual-embedding} for almost every \(t\) in
\eqref{lim:global-separation}, we conclude that
\begin{gather*}
 \begin{aligned}
  \|m_j-m_k\|_{L^2(Q_T)}^2 &= \int_0^T\!\int_{\T^d}|m_j(t,x)-m_k(t,x)|^2\,dx\,dt\\
  &= \underbrace{\int_0^{T/2}\|m_j(t)-m_k(t)\|_{L_x^2}^2\,dt}_{\ge0}
     +\int_{T/2}^T\|m_j(t)-m_k(t)\|_{L_x^2}^2\,dt\\
  &\ge \int_{T/2}^T\|m_j(t)-m_k(t)\|_{L_x^2}^2\,dt\\
  &\ge \int_{T/2}^T\|m_j(t)-m_k(t)\|_{H_x^{-1}}^2\,dt\\
  &\ge \int_{T/2}^T\frac{dt}{12^2}\\
  &= \frac{T-T/2}{144}\\
  &= \frac{T}{288},
 \end{aligned}\\[0.7ex]
 \|m_j-m_k\|_{L^2(Q_T)}\ge \sqrt{\frac{T}{288}}> 0.
\end{gather*}
The solutions \((\rho_j,m_j)\), \(j=1,2,\ldots\), form a countably infinite family.
\end{proof}

\appendix
\section{Auxiliary results}\label{sec:tools}

\subsection{Rank-one approximation and symmetric primitives}

Daneri and Sz\'ekelyhidi give an exact decomposition on compact subsets
of the cone of positive definite matrices in dimension three
\cite[Lemma 2.4]{DS}. In \eqref{eq:cancel} the approximation error enters
under a divergence. A uniform approximation by fixed directions suffices
in every dimension considered here.

\begin{lemma}\label{lem:rank}
Let \(S\) be a continuous, symmetric, positive definite matrix field on
\([0,T]\times\T^d\), with \(d\ge3\). For every \(\delta>0\) there are
finitely many smooth real amplitudes \(d_i\) and fixed unit vectors \(k_i\)
parallel to integer vectors such that
\begin{equation}\label{pr:rank}
 B_i=d_i^2 k_i\otimes k_i,\qquad B=\sum_i B_i,\qquad
 \sup_{[0,T]\times\T^d}\|B-S\|_{\op}<\delta.
\end{equation}
For each \(i\) there exist nonzero integer vectors \(e_i,b_i\) such that
\(k_i,e_i,b_i\) are pairwise orthogonal.
\end{lemma}
\begin{proof}
By compactness of \(S([0,T]\times\T^d)\), cover its image by finitely many
open operator-norm balls of radius \(\delta/4\) centered at values \(S_\iota\).
Take a smooth nonnegative partition of unity \((\theta_\iota)_\iota\) on
\([0,T]\times\T^d\) subordinate to their inverse images. Then
\begin{equation}\label{ap:local-oscillation}
\begin{gathered}
 [0,T]\times\T^d= \bigcup_\iota
    \biggl\{(t,x)\in[0,T]\times\T^d:
           \|S(t,x)-S_\iota\|_{\op}<\frac{\delta}{4}\biggr\},\\
 \theta_\iota(t,x)>0\ \Longrightarrow\ (t,x)\in\supp \theta_\iota
  \ \Longrightarrow\ \|S(t,x)-S_\iota\|_{\op}<\frac{\delta}{4}.
\end{gathered}
\end{equation}
For an orthonormal eigenbasis \((\vartheta_{\iota j})_{j=1}^d\) of
\(S_\iota\), the spectral theorem and positive definiteness give
\begin{gather*}
 S_\iota= \sum_{j=1}^d(S_\iota\vartheta_{\iota j})\otimes\vartheta_{\iota j}= \sum_{j=1}^d\omega_{\iota j}\vartheta_{\iota j}\otimes\vartheta_{\iota j},\\
 \omega_{\iota j}= \vartheta_{\iota j}\cdot S_\iota\vartheta_{\iota j}> 0,\\
 \tr S_\iota= \sum_{j=1}^d\omega_{\iota j}|\vartheta_{\iota j}|^2= \sum_{j=1}^d\omega_{\iota j}> 0.
\end{gather*}

For each fixed \((\iota,j)\), choose a positive integer
\(n>\max\{\sqrt d/2,\,4\sqrt d\,\tr S_\iota/\delta\}\).
Rounding the coordinates of \(n\vartheta_{\iota j}\) gives
\(\kappa\in\Z^d\) with
\begin{gather*}
 \kappa_l= \Bigl\lfloor n(\vartheta_{\iota j})_l+\tfrac12\Bigr\rfloor,\\
 -\tfrac12< \kappa_l-n(\vartheta_{\iota j})_l\le \tfrac12
  \quad(1\le l\le d),\\
 |\kappa-n\vartheta_{\iota j}|^2= \sum_{l=1}^d\Bigl(\kappa_l-n(\vartheta_{\iota j})_l\Bigr)^2\le \sum_{l=1}^d\tfrac14= \frac d4,\\
 |\kappa|\ge n|\vartheta_{\iota j}|-|\kappa-n\vartheta_{\iota j}|\ge n-\frac{\sqrt d}{2}> 0.
\end{gather*}
Take \(k_{\iota j}=\kappa/|\kappa|\). Since \(|n\vartheta_{\iota j}|=n\),
the reverse triangle inequality gives
\begin{equation}\label{ap:direction-accuracy}
\begin{aligned}
 |k_{\iota j}-\vartheta_{\iota j}| &= \biggl|\frac{\kappa}{|\kappa|}-\vartheta_{\iota j}\biggr|\\
 &\le \biggl|\frac{\kappa}{|\kappa|}-\frac{\kappa}{n}\biggr|
       +\biggl|\frac{\kappa}{n}-\vartheta_{\iota j}\biggr|\\
 &= \frac{|\,|\kappa|-n\,|+|\kappa-n\vartheta_{\iota j}|}{n}\\
 &\le \frac{2|\kappa-n\vartheta_{\iota j}|}{n}\\
 &\le \frac{\sqrt d}{n}\\
 &< \frac{\delta}{4\tr S_\iota}.
\end{aligned}
\end{equation}
Using the definition of the operator norm and the Cauchy--Schwarz inequality,
we obtain
\begin{equation}\label{ap:projection-difference}
\begin{aligned}
 \|k_{\iota j}\otimes k_{\iota j}
        -\vartheta_{\iota j}\otimes\vartheta_{\iota j}\|_{\op} &= \|(k_{\iota j}-\vartheta_{\iota j})\otimes k_{\iota j}
        +\vartheta_{\iota j}\otimes(k_{\iota j}-\vartheta_{\iota j})\|_{\op}\\
 &= \sup_{|\xi|=1}
    \biggl|(k_{\iota j}\cdot\xi)(k_{\iota j}-\vartheta_{\iota j})
           +((k_{\iota j}-\vartheta_{\iota j})\cdot\xi)\vartheta_{\iota j}\biggr|\\
 &\le \sup_{|\xi|=1}
    \bigl(|k_{\iota j}\cdot\xi|\,|k_{\iota j}-\vartheta_{\iota j}|
         +|(k_{\iota j}-\vartheta_{\iota j})\cdot\xi|\,|\vartheta_{\iota j}|\bigr)\\
 &\le \bigl(|k_{\iota j}|+|\vartheta_{\iota j}|\bigr)
             |k_{\iota j}-\vartheta_{\iota j}|\\
 &= 2|k_{\iota j}-\vartheta_{\iota j}|.
\end{aligned}
\end{equation}
Inserting the spectral decomposition and applying
\eqref{ap:projection-difference} and \eqref{ap:direction-accuracy}, we find
\begin{equation}\label{ap:frozen}
\begin{aligned}
 \left\|S_\iota-\sum_{j=1}^d\omega_{\iota j}
                          k_{\iota j}\otimes k_{\iota j}\right\|_{\op} &= \left\|\sum_{j=1}^d\omega_{\iota j}
        \Bigl(\vartheta_{\iota j}\otimes\vartheta_{\iota j}
                          -k_{\iota j}\otimes k_{\iota j}\Bigr)\right\|_{\op}\\
 &\le \sum_{j=1}^d\omega_{\iota j}
        \|\vartheta_{\iota j}\otimes\vartheta_{\iota j}
                          -k_{\iota j}\otimes k_{\iota j}\|_{\op}\\
 &\le 2\sum_{j=1}^d\omega_{\iota j}|\vartheta_{\iota j}-k_{\iota j}|\\
 &< \frac{\delta}{2\tr S_\iota}\sum_{j=1}^d\omega_{\iota j}\\
 &= \frac{\delta}{2}.
\end{aligned}
\end{equation}

By the Cauchy--Schwarz inequality and \(\sum_\iota\theta_\iota=1\),
\begin{gather*}
 \sum_\iota\theta_\iota^2\ge \frac{\left(\sum_\iota 1\cdot\theta_\iota\right)^2}{\sum_\iota 1^2}= \frac{1}{\sum_\iota 1}> 0,\\
 \sum_{\iota:\,\theta_\iota>0}
        \frac{\theta_\iota^2}{\sum_{\iota'}\theta_{\iota'}^2}= \frac{\sum_\iota\theta_\iota^2}{\sum_{\iota'}\theta_{\iota'}^2}= 1.
\end{gather*}
Relabel the finitely many pairs \((\iota,j)\) by \(i\) and set
\begin{equation}\label{ap:weights}
\begin{gathered}
 k_i= k_{\iota j},\\
 |k_i|= 1,\\
 d_i= \frac{\theta_\iota\sqrt{\omega_{\iota j}}}
            {\left(\sum_{\iota'}\theta_{\iota'}^2\right)^{1/2}}
        \in C^\infty([0,T]\times\T^d;\R),\\
 B_i= d_i^2 k_i\otimes k_i= \frac{\theta_\iota^2}{\sum_{\iota'}\theta_{\iota'}^2}\,
        \omega_{\iota j}k_{\iota j}\otimes k_{\iota j}.
\end{gathered}
\end{equation}
For \(B=\sum_i B_i\), inserting \eqref{ap:weights} and using
\eqref{ap:local-oscillation} and \eqref{ap:frozen} at each \((t,x)\) gives
\begin{equation}\label{ap:pointwise-approximation}
\begin{aligned}
 \|S-B\|_{\op} &= \left\|S-\sum_i d_i^2 k_i\otimes k_i\right\|_{\op}\\
 &= \left\|\frac{\sum_\iota\theta_\iota^2}{\sum_{\iota'}\theta_{\iota'}^2}S
       -\sum_\iota\frac{\theta_\iota^2}{\sum_{\iota'}\theta_{\iota'}^2}
          \sum_{j=1}^d\omega_{\iota j}k_{\iota j}\otimes k_{\iota j}
    \right\|_{\op}\\
 &= \left\|\sum_{\iota:\,\theta_\iota>0}
        \frac{\theta_\iota^2}{\sum_{\iota'}\theta_{\iota'}^2}
        \left(S-S_\iota+S_\iota
           -\sum_{j=1}^d\omega_{\iota j}k_{\iota j}\otimes k_{\iota j}\right)
    \right\|_{\op}\\
 &\le \sum_{\iota:\,\theta_\iota>0}
        \frac{\theta_\iota^2}{\sum_{\iota'}\theta_{\iota'}^2}
        \left(\|S-S_\iota\|_{\op}
            +\left\|S_\iota-\sum_{j=1}^d\omega_{\iota j}
                      k_{\iota j}\otimes k_{\iota j}\right\|_{\op}\right)\\
 &< \biggl(\frac{\delta}{4}+\frac{\delta}{2}\biggr)
        \frac{\sum_{\iota:\,\theta_\iota>0}\theta_\iota^2}
             {\sum_{\iota'}\theta_{\iota'}^2}\\
 &= \frac{3\delta}{4}.
\end{aligned}
\end{equation}
Taking the supremum in \eqref{ap:pointwise-approximation} gives the bound
in \eqref{pr:rank},
\begin{align*}
 \sup_{[0,T]\times\T^d}\|B-S\|_{\op}
 &=\sup_{[0,T]\times\T^d}\|S-B\|_{\op}
   \le\frac{3\delta}{4}<\delta.
\end{align*}

Fix \(i\) and take the integer vector \(\kappa\) used in
\(k_i=\kappa/|\kappa|\). Since \(\kappa\ne0\) and \(d\ge3\), choose
distinct \(j_0,j_1,j_2\) with \(\kappa_{j_0}\ne0\). With the coordinate
unit vectors \(\mathbf e_j\), set
\begin{equation}\label{ap:integer-directions}
\begin{gathered}
 e_i= \kappa_{j_0}\mathbf e_{j_1}-\kappa_{j_1}\mathbf e_{j_0}\in\Z^d,\\
 b_i= |\kappa|^2\mathbf e_{j_2}-\kappa_{j_2}\kappa= \left(\sum_{l=1}^d\kappa_l^2\right)\mathbf e_{j_2}
            -\kappa_{j_2}\kappa\in\Z^d.
\end{gathered}
\end{equation}
Taking components and scalar products in \eqref{ap:integer-directions}, we obtain
\begin{gather*}
 (e_i)_{j_1}= \kappa_{j_0}\ne0,\\
 (e_i)_{j_2}= 0,\\
 (b_i)_{j_2}= |\kappa|^2-\kappa_{j_2}^2= \sum_{\substack{1\le l\le d\\l\ne j_2}}\kappa_l^2\ge \kappa_{j_0}^2> 0,\\
 k_i\cdot e_i= \frac{\kappa\cdot e_i}{|\kappa|}= \frac{\kappa_{j_0}\kappa_{j_1}-\kappa_{j_1}\kappa_{j_0}}{|\kappa|}= 0,\\
 k_i\cdot b_i= \frac{\kappa\cdot b_i}{|\kappa|}= \frac{|\kappa|^2\kappa_{j_2}-\kappa_{j_2}|\kappa|^2}{|\kappa|}= 0,\\
 e_i\cdot b_i= |\kappa|^2(e_i)_{j_2}-\kappa_{j_2}(\kappa\cdot e_i)= |\kappa|^2\cdot0-\kappa_{j_2}\cdot0= 0. \qedhere
\end{gather*}
\end{proof}

The momentum equation requires a symmetric tensor whose row divergence
recovers a vector field after subtraction of its mean. When the vector
field contains a rapidly oscillating scalar factor, one can gain the
inverse of its frequency in the supremum norm.

\begin{lemma}\label{lem:primitive}
For every smooth periodic vector field \(f\) on \(\T^d\), the operator
in \eqref{eq:symmetric-maps} gives a smooth symmetric tensor \(\A f\)
satisfying
\[
 \Div\A f=f-\av{f},\qquad \|\A f\|_\infty\le C_d\|f\|_\infty.
\]
Let \(\gamma\) be a smooth periodic vector field, \(L\) a positive integer,
and \(e\in\Z^d\setminus\{0\}\). Let \(U\) be a smooth scalar function of
mean zero on \(\T^1\), and let \(V_0\) be any periodic primitive of \(U\).
If \(f(x)=\gamma(x)U(Le\cdot x)\), there is a smooth symmetric tensor
with row divergence \(f-\av f\) and supremum norm at most
\(C_{d,e}L^{-1}\|V_0\|_\infty\|\gamma\|_{C^1}\).
The constants \(C_d\) and \(C_{d,e}\) depend only on their subscripts.
Both constructions preserve smooth dependence on time.
\end{lemma}
\begin{proof}
Use distributional Fourier series with normalized \(dx\). The unit point
mass \(\delta_0\) has Fourier coefficient
\(\av{\delta_0 e^{-\mathrm i\kappa\cdot x}}=e^{-\mathrm i\kappa\cdot0}=1\).
Omitting the zero mode in \(G\) gives
\begin{equation}\label{ap:green}
\begin{gathered}
 G(x)= -\sum_{\kappa\in\Z^d\setminus\{0\}}
            \frac{e^{\mathrm i\kappa\cdot x}}{|\kappa|^2},\\
 \av G= 0,\\
 \Delta G= -\sum_{\kappa\ne0}\frac{-|\kappa|^2e^{\mathrm i\kappa\cdot x}}{|\kappa|^2}= \sum_{\kappa\in\Z^d}e^{\mathrm i\kappa\cdot x}-1= \delta_0-1.
\end{gathered}
\end{equation}
In the local coordinate ball \(B_r=\{x:|x|<r\}\), write
\(dx_{\mathrm{Leb}}\) for Lebesgue measure, so that
\(dx=(2\pi)^{-d}dx_{\mathrm{Leb}}\). Set
\(\omega_d=\int_{B_1}dx_{\mathrm{Leb}}\) and
\(v_d=\int_{B_1}dx=\omega_d/(2\pi)^d\).
On \(\partial B_r\) use \(d\sigma=(2\pi)^{-d}d\sigma_{\mathrm{Leb}}\).
For \(0<r<1\),
\[
 \int_{B_r}dx=v_d r^d,\qquad
 \int_{\partial B_r}d\sigma=d v_d r^{d-1}.
\]
For \(d\ge3\), the radial function
\[
 \Gamma(x)=-\frac{|x|^{2-d}}{d(d-2)v_d}
           =-\frac{(2\pi)^d |x|^{2-d}}{d(d-2)\omega_d},
 \qquad
 \nabla\Gamma(x)=\frac{|x|^{-d}x}{d v_d}
 \quad(0<|x|<1)
\]
is harmonic away from the origin. Its normalized outward flux and
boundary integral are
\begin{align*}
 \int_{\partial B_r}\partial_r\Gamma\,d\sigma
   &=\frac{r^{1-d}}{d v_d}\,d v_d r^{d-1}=1,\\
 \int_{\partial B_r}|\Gamma|\,d\sigma
   &=\frac{r^{2-d}}{d(d-2)v_d}\,d v_d r^{d-1}
     =\frac{r}{d-2}\longrightarrow 0 \qquad(r\downarrow0).
\end{align*}
For \(\varphi\in C_c^\infty(B_1)\), Green's identity on the punctured
ball gives
\[
 \int_{B_1}\Gamma\,\Delta\varphi\,dx
 =\lim_{r\downarrow0}\int_{\partial B_r}
       (\varphi\,\partial_r\Gamma-\Gamma\,\partial_r\varphi)\,d\sigma
 =\varphi(0).
\]
Thus \(\Delta\Gamma=\delta_0\) in \(B_1\) with the same normalized
pairing as in \eqref{ap:green}.
Fix, for each \(d\), a smooth radial cutoff \(\chi_0\) supported in
\(\{|x|<1\}\) and equal to one on \(\{|x|\le1/2\}\).
By \eqref{ap:green} and the distributional product rule,
\begin{equation}\label{ap:green-remainder}
\begin{gathered}
 \begin{aligned}
  \Delta(G-\chi_0\Gamma) &= \Delta G-\chi_0\Delta\Gamma
         -2\nabla\chi_0\cdot\nabla\Gamma-\Gamma\Delta\chi_0\\
  &= \delta_0-1-\chi_0(0)\delta_0
         -2\nabla\chi_0\cdot\nabla\Gamma-\Gamma\Delta\chi_0\\
  &= -1-2\nabla\chi_0\cdot\nabla\Gamma-\Gamma\Delta\chi_0
     \in C^\infty(\T^d),
 \end{aligned}\\[0.7ex]
 \av{\Delta(G-\chi_0\Gamma)}= \av{(G-\chi_0\Gamma)\Delta 1}= 0.
\end{gathered}
\end{equation}
For each spatial multi-index \(\beta\), take an integer \(n\ge0\) with
\(2n+2>d+|\beta|\). At \(\kappa\ne0\), periodic integration by parts in
\eqref{ap:green-remainder} gives
\begin{gather*}
 \begin{aligned}
  |\av{(G-\chi_0\Gamma)e^{-\mathrm i\kappa\cdot x}}| &= \frac{|\av{(-\Delta)^{n+1}(G-\chi_0\Gamma)
                             e^{-\mathrm i\kappa\cdot x}}|}{|\kappa|^{2n+2}}\\
  &\le \frac{\|(-\Delta)^{n+1}(G-\chi_0\Gamma)\|_{L^1}}{|\kappa|^{2n+2}},
 \end{aligned}\\[0.7ex]
 \sum_{\kappa\ne0}|\kappa|^{|\beta|}
        |\av{(G-\chi_0\Gamma)e^{-\mathrm i\kappa\cdot x}}|\le \|(-\Delta)^{n+1}(G-\chi_0\Gamma)\|_{L^1}
            \sum_{\kappa\ne0}|\kappa|^{|\beta|-2n-2}< \infty.
\end{gather*}
Thus \(G-\chi_0\Gamma\in C^\infty(\T^d)\) by Fourier inversion.
With the same normalized measure, radial integration gives
\begin{align*}
 \int_{B_{1/2}}\bigl(|\Gamma|+|\nabla\Gamma|\bigr)\,dx
 &=\int_0^{1/2}\left(\frac{r^{2-d}}{d(d-2)v_d}
                     +\frac{r^{1-d}}{d v_d}\right)d v_d r^{d-1}\,dr\\
 &=\int_0^{1/2}\left(\frac{r}{d-2}+1\right)\,dr
 =\frac{1}{8(d-2)}+\frac12 .
\end{align*}
Splitting at the two cutoff radii yields
\begin{equation}\label{ap:kernel}
\begin{aligned}
 \MoveEqLeft[2] \|G\|_{L^1(\T^d)}+\|\nabla G\|_{L^1(\T^d)}\\
 &\le \int_{\T^d}\bigl(|G-\chi_0\Gamma|+|\nabla(G-\chi_0\Gamma)|\bigr)\,dx\\
 &\quad+\int_{1/2\le|x|<1}
        \bigl(|\chi_0\Gamma|+|\Gamma\nabla\chi_0+\chi_0\nabla\Gamma|\bigr)\,dx
        +\frac{1}{8(d-2)}+\frac12
  \le C_d.
\end{aligned}
\end{equation}

For \(z=x-y\), \(dz_l=-dy_l\) at fixed \(x\) and \(dz_l=dx_l\) at fixed
\(y\). Periodicity on the translated cubes gives
\begin{gather*}
 \begin{aligned}
  v(x) &= \int_{\T^d}G(x-y)f(y)\,dy\\
  &= \frac{1}{(2\pi)^d}\int_{x+[-\pi,\pi]^d}
         G(z)f(x-z)\,dz_1\cdots dz_d\\
  &= \int_{\T^d}G(z)f(x-z)\,dz,
 \end{aligned}\\[0.7ex]
 \int_{\T^d}G(x-y)\,dx= \frac{1}{(2\pi)^d}\int_{[-\pi,\pi]^d-y}G(z)\,dz_1\cdots dz_d= \int_{\T^d}G(z)\,dz= 0.
\end{gather*}
Fubini's theorem and \eqref{ap:green} give
\begin{equation}\label{ap:poisson-solution}
\begin{gathered}
 \av v= \int_{\T^d}f(y)\left(\int_{\T^d}G(x-y)\,dx\right)\,dy= 0,\\[0.7ex]
 \begin{aligned}
  \Delta v(x) &= \int_{\T^d}(\Delta G)(x-y)f(y)\,dy\\
  &= \int_{\T^d}\bigl(\delta_0(x-y)-1\bigr)f(y)\,dy\\
  &= f(x)-\int_{\T^d}f(y)\,dy\\
  &= f(x)-\av f.
 \end{aligned}
\end{gathered}
\end{equation}
By \eqref{ap:kernel}, we may differentiate on \(f\) under the integral.
For smooth data, every spatial multi-index \(\beta\) and every integer \(n\ge0\),
\begin{gather*}
 \partial_t^n\partial_x^\beta v(t,x)= \int_{\T^d}G(z)(\partial_t^n\partial_x^\beta f)(t,x-z)\,dz,\\
 |\partial_t^n\partial_x^\beta v(t,x)|\le \int_{\T^d}|G(z)|\,|(\partial_t^n\partial_x^\beta f)(t,x-z)|\,dz\le \|G\|_{L^1}\|\partial_t^n\partial_x^\beta f(t,\cdot)\|_\infty.
\end{gather*}
Taking the row divergence in \eqref{eq:symmetric-maps} and using
\eqref{ap:poisson-solution}, we obtain
\begin{equation}\label{ap:ordinary}
\begin{gathered}
 (\A f)_{jl}= \partial_{x_l}v_j+\partial_{x_j}v_l-(\Div v)I_{jl}= (\A f)_{lj},\\[0.7ex]
 \begin{aligned}
  (\Div\A f)_j &= \sum_{l=1}^d\partial_{x_l}
         \Bigl(\partial_{x_l}v_j+\partial_{x_j}v_l-(\Div v)I_{jl}\Bigr)\\
  &= \Delta v_j+\partial_{x_j}\sum_{l=1}^d\partial_{x_l}v_l
                  -\partial_{x_j}\Div v\\
  &= \Delta v_j\\
  &= f_j-\av{f_j}.
 \end{aligned}
\end{gathered}
\end{equation}
Using \eqref{eq:symmetric-maps}, periodic integration by parts and
\eqref{ap:kernel}, we find
\begin{equation}\label{ap:ordinary-bound}
\begin{aligned}
 \|\A f\|_\infty &\le 2\|\nabla v\|_\infty
        +\sup_x\left|\sum_{l=1}^d\mathbf e_l\cdot(\nabla v(x))\mathbf e_l\right|\\
 &\le (2+d)\sup_{x,\,|\xi|=1}|(\nabla v(x))\xi|\\
 &= (2+d)\sup_{x,\,|\xi|=1}
       \left|-\sum_{l=1}^d\xi_l\int_{\T^d}G(z)\partial_{z_l}[f(x-z)]\,dz\right|\\
 &= (2+d)\sup_{x,\,|\xi|=1}
       \left|\int_{\T^d}f(x-z)\bigl(\nabla G(z)\cdot\xi\bigr)\,dz\right|\\
 &\le (2+d)\|f\|_\infty\int_{\T^d}|\nabla G(z)|\,dz\\
 &= (2+d)\|\nabla G\|_{L^1}\|f\|_\infty\\
 &\le C_d\|f\|_\infty.
\end{aligned}
\end{equation}

For \(f(x)=\gamma(x)U(Le\cdot x)\), the second formula in
\eqref{eq:symmetric-maps} gives
\begin{equation}\label{ap:De}
\begin{gathered}
 D_e(\gamma)= \frac{\gamma\otimes e+e\otimes\gamma}{|e|^2}
     -\frac{(\gamma\cdot e)e\otimes e}{|e|^4},\\
 (D_e(\gamma))_{jl}= \frac{\gamma_j e_l+e_j\gamma_l}{|e|^2}
     -\frac{(\gamma\cdot e)e_je_l}{|e|^4}= (D_e(\gamma))_{lj},\\
 D_e(\gamma)\xi= \frac{(e\cdot\xi)\gamma+(\gamma\cdot\xi)e}{|e|^2}
    -\frac{(\gamma\cdot e)(e\cdot\xi)e}{|e|^4}.
\end{gathered}
\end{equation}
Contracting \eqref{ap:De} with \(e\) and using \(V_0'=U\), we obtain
\begin{equation}\label{ap:osc-div}
\begin{gathered}
 D_e(\gamma)e= \frac{|e|^2\gamma+(\gamma\cdot e)e}{|e|^2}
       -\frac{(\gamma\cdot e)|e|^2e}{|e|^4}= \gamma,\\
 \partial_{x_l}\biggl(\frac{V_0(Le\cdot x)}{L}\biggr)= \frac{V_0'(Le\cdot x)}{L}\,Le_l= U(Le\cdot x)e_l,\\[0.7ex]
 \begin{aligned}
  \Div\biggl[\frac{V_0(Le\cdot x)}{L}D_e(\gamma)\biggr] &= D_e(\gamma)\nabla\biggl(\frac{V_0(Le\cdot x)}{L}\biggr)
        +\frac{V_0(Le\cdot x)}{L}\Div D_e(\gamma)\\
  &= U(Le\cdot x)D_e(\gamma)e+\frac{V_0(Le\cdot x)}{L}\Div D_e(\gamma)\\
  &= f+\frac{V_0(Le\cdot x)}{L}\Div D_e(\gamma).
 \end{aligned}
\end{gathered}
\end{equation}
Since \(Le_l\in\Z\), the boundary values in direction \(l\) agree by
periodicity of \(\gamma\) and
\(V_0(Le\cdot(x+2\pi\mathbf e_l))=V_0(Le\cdot x+2\pi Le_l)=V_0(Le\cdot x)\).
Taking the mean in \eqref{ap:osc-div} gives
\begin{equation}\label{ap:osc-mean}
\begin{aligned}
 \av{\frac{V_0(Le\cdot x)}{L}\Div D_e(\gamma)} &= -\av f+\sum_{l=1}^d\int_{\T^d}\partial_{x_l}
        \biggl[\frac{V_0(Le\cdot x)}{L}D_e(\gamma)\mathbf e_l\biggr]\,dx\\
 &= -\av f+\frac{1}{(2\pi)^d}\sum_{l=1}^d\int_{[-\pi,\pi]^{d-1}}
        \underbrace{\biggl[\frac{V_0(Le\cdot x)}{L}D_e(\gamma)\mathbf e_l
                     \biggr]_{x_l=-\pi}^{x_l=\pi}}_{=0}
        \prod_{j\ne l}dx_j\\
 &= -\av f.
\end{aligned}
\end{equation}
Applying \eqref{ap:ordinary}, \eqref{ap:osc-div} and \eqref{ap:osc-mean}
to the difference of the two symmetric tensors gives
\begin{equation}\label{ap:osc-inverse}
\begin{aligned}
 \MoveEqLeft[2] \Div\left[\frac{V_0(Le\cdot x)}{L}D_e(\gamma)
        -\A\biggl(\frac{V_0(Le\cdot x)}{L}\Div D_e(\gamma)\biggr)\right]\\
 &= f+\frac{V_0(Le\cdot x)}{L}\Div D_e(\gamma)
       -\biggl(\frac{V_0(Le\cdot x)}{L}\Div D_e(\gamma)
           -\av{\frac{V_0(Le\cdot x)}{L}\Div D_e(\gamma)}\biggr)\\
 &= f+\av{\frac{V_0(Le\cdot x)}{L}\Div D_e(\gamma)}\\
 &= f-\av f.
\end{aligned}
\end{equation}
Differentiating \eqref{ap:De} componentwise and taking the trace of
\(\nabla\gamma\), we find
\begin{gather*}
 \begin{aligned}
  (\Div D_e(\gamma))_j &= \sum_{l=1}^d\partial_{x_l}
     \biggl(\frac{\gamma_j e_l+e_j\gamma_l}{|e|^2}
         -\frac{(\gamma\cdot e)e_je_l}{|e|^4}\biggr)\\
  &= \frac{\sum_l e_l\partial_{x_l}\gamma_j
              +e_j\sum_l\partial_{x_l}\gamma_l}{|e|^2}
     -\frac{e_j}{|e|^4}\sum_l e_l\bigl(e\cdot\partial_{x_l}\gamma\bigr),
 \end{aligned}\\[0.7ex]
 |\Div\gamma|= \left|\sum_{l=1}^d\mathbf e_l\cdot(\nabla\gamma)\mathbf e_l\right|\le d\|\nabla\gamma\|_{\op},\\
 \|\nabla\gamma\|_\infty= \sup_{x,\,|\xi|=1}\left|\sum_{l=1}^d\xi_l\partial_{x_l}\gamma(x)\right|\le \sum_{l=1}^d\|\partial_{x_l}\gamma\|_\infty.
\end{gather*}
Using \eqref{ap:De} and the Cauchy--Schwarz inequality yields
\begin{equation}\label{ap:directional-bounds}
\begin{gathered}
 \begin{aligned}
  \|D_e(\gamma)\|_\infty &= \sup_{x,\,|\xi|=1}|D_e(\gamma)\xi|\\
  &\le \sup_x\biggl(\frac{2|\gamma|\,|e|}{|e|^2}
          +\frac{|\gamma\cdot e|\,|e|^2}{|e|^4}\biggr)\\
  &\le \frac{3}{|e|}\|\gamma\|_\infty,
 \end{aligned}\\[0.7ex]
 \Div D_e(\gamma)= \frac{(\nabla\gamma)e+e\,\Div\gamma}{|e|^2}
        -\frac{e\,(e\cdot\nabla)(\gamma\cdot e)}{|e|^4},\\
 |(e\cdot\nabla)(\gamma\cdot e)|= |e\cdot((\nabla\gamma)e)|\le |e|^2\|\nabla\gamma\|_{\op},\\
 \|\Div D_e(\gamma)\|_\infty\le \biggl(\frac{|e|+d|e|}{|e|^2}+\frac{|e|^3}{|e|^4}\biggr)
         \|\nabla\gamma\|_\infty= \frac{d+2}{|e|}\|\nabla\gamma\|_\infty.
\end{gathered}
\end{equation}
Using \eqref{ap:ordinary-bound} and \eqref{ap:directional-bounds} in
\eqref{ap:osc-inverse}, we obtain
\begin{gather*}
 \begin{aligned}
  \MoveEqLeft[2] \left\|\frac{V_0(Le\cdot x)}{L}D_e(\gamma)
         -\A\biggl(\frac{V_0(Le\cdot x)}{L}\Div D_e(\gamma)\biggr)\right\|_\infty\\
  &\le \frac{\|V_0\|_\infty}{L}\|D_e(\gamma)\|_\infty
         +C_d\biggl\|\frac{V_0(Le\cdot x)}{L}\Div D_e(\gamma)\biggr\|_\infty\\
  &\le \frac{\|V_0\|_\infty}{L|e|}
         (3\|\gamma\|_\infty+C_d(d+2)\|\nabla\gamma\|_\infty)\\
  &\le \frac{\max\{3,C_d(d+2)\}}{|e|}\,\frac{\|V_0\|_\infty}{L}
         \left(\|\gamma\|_\infty+\sum_{l=1}^d\|\partial_{x_l}\gamma\|_\infty\right)\\
  &\le C_{d,e}L^{-1}\|V_0\|_\infty\|\gamma\|_{C^1},
 \end{aligned}\\[0.7ex]
 C_{d,e}= \frac{2\max\{3,C_d(d+2)\}}{|e|}.
\end{gather*}

For smooth time-dependent data, differentiate \eqref{eq:symmetric-maps}
on \(f\). If \(U\) depends smoothly on \(t\), one may choose its periodic
primitive to vanish at \(y=0\). Indeed,
\begin{gather*}
 \partial_t^n\A f= \nabla\partial_t^n v+(\nabla\partial_t^n v)^{\mathsf T}
        -(\Div\partial_t^n v)I= \A(\partial_t^n f),\\
 V_0(t,2\pi)-V_0(t,0)= \int_0^{2\pi}U(t,y)\,dy= 2\pi\av{U(t,\cdot)}= 0,\\
 \sup_y\left|\int_0^y U(t,z)\,dz\right|= \sup_y|V_0(t,y)-V_0(t,0)|\le 2\|V_0(t,\cdot)\|_\infty,\\
 \partial_t^n\bigl[V_0(t,y)-V_0(t,0)\bigr]= \partial_t^n\int_0^y U(t,z)\,dz= \int_0^y\partial_t^n U(t,z)\,dz.
\end{gather*}
For a smoothly chosen \(V_0\), the product rule in \eqref{ap:osc-inverse}
gives, for every \(n\ge0\),
\begin{gather*}
 \begin{aligned}
  \MoveEqLeft[2] \partial_t^n\left[\frac{V_0(t,Le\cdot x)}{L}D_e(\gamma)
         -\A\biggl(\frac{V_0(t,Le\cdot x)}{L}\Div D_e(\gamma)\biggr)\right]\\
  &= \frac1L\sum_{j=0}^n\binom nj
     \biggl[(\partial_t^j V_0)(t,Le\cdot x)D_e(\partial_t^{n-j}\gamma)
 \end{aligned}\\[0.7ex]
 -\A((\partial_t^j V_0)(t,Le\cdot x)
                      \Div D_e(\partial_t^{n-j}\gamma))\biggr]. \qedhere
\end{gather*}
\end{proof}

\subsection{The distributional formulation}

We first check that the density and momentum bounds in
Definition \ref{def:solution} suffice to test both balance laws
for every pressure law satisfying \eqref{eq:coefficients}.

\begin{lemma}\label{lem:integrability}
If \(P\) satisfies \eqref{eq:coefficients},
\(\rho\in L^\infty(Q_T)\) has positive essential infimum, and
\(m\in L^2(Q_T;\R^d)\), then \(P(\rho)\in L^\infty(Q_T)\),
\(m/\rho\in L^2(Q_T;\R^d)\) and \(m\otimes m/\rho\in L^1(Q_T)\).
In particular, all terms in \eqref{eq:mass-test}--\eqref{eq:mom-test} are finite.
\end{lemma}
\begin{proof}
Take the space-time norms over \(Q_T\). The density bounds and the
Cauchy--Schwarz inequality give
\begin{gather*}
 0< \operatorname*{ess\,inf}_{Q_T}\rho\le \rho(t,x)\le \|\rho\|_\infty< \infty
  \qquad\text{for a.e. }(t,x)\in Q_T,\\
 \|\rho^{-1}\|_\infty= \operatorname*{ess\,sup}_{(t,x)\in Q_T}\frac{1}{\rho(t,x)}\le \frac{1}{\operatorname*{ess\,inf}_{Q_T}\rho}< \infty,\\
 \sup_{|\xi|=1}|m\cdot\xi|\le |m|= \biggl|m\cdot\frac{m}{|m|}\biggr|\le \sup_{|\xi|=1}|m\cdot\xi|\\
 (m\ne0),\\
 \sup_{|\xi|=1}|0\cdot\xi|= 0.
\end{gather*}
By \eqref{eq:coefficients}, \(P\) is continuous on the compact interval
\([\operatorname*{ess\,inf}_{Q_T}\rho,\|\rho\|_\infty]\).
Using \((m\otimes m)\xi=(m\cdot\xi)m\), we obtain
\begin{equation}\label{in:integrability}
\begin{gathered}
 \|P(\rho)\|_\infty= \operatorname*{ess\,sup}_{(t,x)\in Q_T}|P(\rho(t,x))|\le \max_{\operatorname*{ess\,inf}_{Q_T}\rho\,\le y\le\|\rho\|_\infty}
        |P(y)|< \infty,\\
 \biggl\|\frac{m}{\rho}\biggr\|_2^2= \int_{Q_T}\frac{|m|^2}{\rho^2}\,dx\,dt\le \|\rho^{-1}\|_\infty^2\int_{Q_T}|m|^2\,dx\,dt= \|\rho^{-1}\|_\infty^2\|m\|_2^2< \infty,\\[0.7ex]
 \begin{aligned}
  \|m\otimes m\|_1 &= \int_{Q_T}\|m\otimes m\|_{\op}\,dx\,dt\\
  &= \int_{Q_T}|m|\sup_{|\xi|=1}|m\cdot\xi|\,dx\,dt\\
  &= \int_{Q_T}|m|^2\,dx\,dt\\
  &= \|m\|_2^2,
 \end{aligned}\\[0.7ex]
 \begin{aligned}
  \biggl\|\frac{m\otimes m}{\rho}\biggr\|_1 &= \int_{Q_T}\frac{\|m\otimes m\|_{\op}}{\rho}\,dx\,dt\\
  &= \int_{Q_T}\frac{|m|^2}{\rho}\,dx\,dt\\
  &\le \|\rho^{-1}\|_\infty\|m\otimes m\|_1\\
  &= \|\rho^{-1}\|_\infty\|m\|_2^2\\
  &< \infty.
 \end{aligned}
\end{gathered}
\end{equation}

The smooth tests \(\varphi,\zeta\) of Definition \ref{def:solution} have
bounded derivatives on \([0,T]\times\T^d\). By normalization of \(dx\),
\begin{gather*}
 \int_{\T^d}1\,dx= \frac{1}{(2\pi)^d}\prod_{j=1}^d\int_{-\pi}^{\pi}1\,dx_j= \frac{(2\pi)^d}{(2\pi)^d}= 1,\\
 \int_{Q_T}1\,dx\,dt= \int_0^T\left(\int_{\T^d}1\,dx\right)\,dt= \int_0^T1\,dt= T.
\end{gather*}
For \eqref{eq:mass-test}, we have
\begin{gather*}
 \int_{Q_T}|\rho\,\partial_t\varphi|\,dx\,dt\le \|\rho\|_\infty\int_{Q_T}|\partial_t\varphi|\,dx\,dt\le T\|\rho\|_\infty\|\partial_t\varphi\|_\infty< \infty,\\[0.7ex]
 \begin{aligned}
  \int_{Q_T}|m\cdot\nabla\varphi|\,dx\,dt &\le \int_{Q_T}|m|\,|\nabla\varphi|\,dx\,dt\\
  &\le \left(\int_{Q_T}|m|^2\,dx\,dt\right)^{1/2}
        \left(\int_{Q_T}|\nabla\varphi|^2\,dx\,dt\right)^{1/2}\\
  &\le \|m\|_2\|\nabla\varphi\|_\infty
        \left(\int_{Q_T}1\,dx\,dt\right)^{1/2}\\
  &= T^{1/2}\|m\|_2\|\nabla\varphi\|_\infty\\
  &< \infty,
 \end{aligned}\\[0.7ex]
 \begin{aligned}
  |\av{\varphi(0)}| &= \left|\int_{\T^d}\varphi(0,x)\,dx\right|\\
  &\le \int_{\T^d}|\varphi(0,x)|\,dx\\
  &\le \|\varphi(0,\cdot)\|_{L^\infty(\T^d)}\int_{\T^d}1\,dx\\
  &= \|\varphi(0,\cdot)\|_{L^\infty(\T^d)}\\
  &< \infty.
 \end{aligned}
\end{gather*}
For \eqref{eq:mom-test}, Cauchy--Schwarz and \eqref{in:integrability} give
\begin{gather*}
 \begin{aligned}
  \int_{Q_T}|m\cdot\partial_t\zeta|\,dx\,dt &\le \int_{Q_T}|m|\,|\partial_t\zeta|\,dx\,dt\\
  &\le \|m\|_2\left(\int_{Q_T}|\partial_t\zeta|^2\,dx\,dt\right)^{1/2}\\
  &\le T^{1/2}\|m\|_2\|\partial_t\zeta\|_\infty\\
  &< \infty,
 \end{aligned}\\[0.7ex]
 \begin{aligned}
  \int_{Q_T}\biggl|\frac{m\otimes m}{\rho}:\nabla\zeta\biggr|\,dx\,dt &= \int_{Q_T}\frac{1}{\rho}
        \left|\sum_{j,l=1}^d m_j(\partial_{x_l}\zeta_j)m_l\right|\,dx\,dt\\
  &= \int_{Q_T}\frac{|m\cdot((\nabla\zeta)m)|}{\rho}\,dx\,dt\\
  &\le \int_{Q_T}\frac{|m|\,|(\nabla\zeta)m|}{\rho}\,dx\,dt\\
  &\le \|\nabla\zeta\|_\infty\int_{Q_T}\frac{|m|^2}{\rho}\,dx\,dt\\
  &\le \|\nabla\zeta\|_\infty\|\rho^{-1}\|_\infty\|m\|_2^2\\
  &< \infty,
 \end{aligned}\\[0.7ex]
 \begin{aligned}
  \int_{Q_T}|P(\rho)\Div\zeta|\,dx\,dt &= \int_{Q_T}|P(\rho)|
        \left|\sum_{j=1}^d\partial_{x_j}\zeta_j\right|\,dx\,dt\\
  &\le \|P(\rho)\|_\infty\int_{Q_T}|\Div\zeta|\,dx\,dt\\
  &\le T\|\Div\zeta\|_\infty
       \max_{\operatorname*{ess\,inf}_{Q_T}\rho\,\le y\le\|\rho\|_\infty}
             |P(y)|\\
  &< \infty.
 \end{aligned}
\end{gather*}
Expanding \(\Lc\) on the test field and using \(\mu>0\) from
\eqref{eq:coefficients} and the velocity bound in \eqref{in:integrability},
we obtain
\begin{align*}
 \int_{Q_T}\biggl|\frac{m}{\rho}\cdot\Lc\zeta\biggr|\,dx\,dt &= \int_{Q_T}\frac{1}{\rho}
      \left|\sum_{j,l=1}^d m_j
        \Bigl(\mu\,\partial_{x_l}^2\zeta_j
           +(\mu+\lambda)\partial_{x_j}\partial_{x_l}\zeta_l\Bigr)\right|\,dx\,dt\\
 &\le \int_{Q_T}\frac{|m|}{\rho}
         |\mu\Delta\zeta+(\mu+\lambda)\nabla\Div\zeta|\,dx\,dt\\
 &\le \left(\int_{Q_T}\frac{|m|^2}{\rho^2}\,dx\,dt\right)^{1/2}
      \left(\int_{Q_T}|\mu\Delta\zeta
               +(\mu+\lambda)\nabla\Div\zeta|^2\,dx\,dt\right)^{1/2}\\
 &\le \biggl\|\frac{m}{\rho}\biggr\|_2
      \left(\int_{Q_T}1\,dx\,dt\right)^{1/2}
      \bigl(\mu\|\Delta\zeta\|_\infty
            +|\mu+\lambda|\|\nabla\Div\zeta\|_\infty\bigr)\\
 &\le T^{1/2}\|\rho^{-1}\|_\infty\|m\|_2
      \bigl(\mu\|\Delta\zeta\|_\infty
            +|\mu+\lambda|\|\nabla\Div\zeta\|_\infty\bigr)\\
 &< \infty. \qedhere
\end{align*}
\end{proof}

For unit density, the constant pressure in \eqref{eq:cns} yields an
additional constraint on the quadratic momentum flux.

\begin{lemma}\label{lem:constant-density}
Suppose that \((1,m)\) is a solution in the sense of
Definition \ref{def:solution}. Then
\(\Div m=0\) and \(\Div\Div(m\otimes m)=0\) in distributions on \(Q_T\).
\end{lemma}
\begin{proof}
Lemma \ref{lem:integrability} gives \(m\otimes m\in L^1(Q_T)\).
Testing \eqref{eq:mass-test} and \eqref{eq:mom-test} with test functions
supported in \(0<t<T\) gives the two interior balance laws in \eqref{eq:cns}, since their initial
pairings vanish on such tests. The mass equation with density one
gives \(\Div m=0\). Applying the spatial divergence to the momentum
equation is valid because distributional derivatives commute.
Since \(P(1)\) is spatially constant, the resulting identities are
\[
 \begin{aligned}
 \Div m&=-\partial_t 1=0,\\
 \Div\Div(m\otimes m)
  &=-\partial_t\Div m-\Delta P(1)
        +\mu\Div\Delta m+(\mu+\lambda)\Delta\Div m\\
  &=-\partial_t\Div m+(2\mu+\lambda)\Delta\Div m=0.
 \end{aligned}
 \qedhere
\]
\end{proof}
\section*{Acknowledgments}
	X. Huang is partially supported by Chinese Academy of Sciences Project for Young Scientists in Basic Research (Grant No. YSBR-031) and National Natural Science Foundation of China(No. 12494542). 
	
	\smallskip
	\noindent\textbf{AI assistance.} The authors acknowledge the use of AI to explore proof
	strategies, check calculations, and polish the manuscript. In particular, AI constructed the approximating
	sequence of relaxed triples \((r^{(n)},m^{(n)},S^{(n)})\) used in the convex integration
	proof of Theorem~\ref{thm:main}. Along this sequence, the densities converge in
	\(C_tC_x^1\), the momenta converge strongly in \(L^2(Q_T)\), and the integrated trace
	\(\mathcal M(S^{(n)})\) of the stress tends to zero (Lemma~\ref{lem:iteration}).
	Applying this construction to the shear paths in \eqref{eq:seed} yields a countably
	infinite family of distributional solutions from the same rest state \((1,0)\).
	Their momenta remain pairwise separated in \(H_x^{-1}\) throughout \([T/2,T]\).
	The authors take
	full responsibility for the mathematical arguments and the final manuscript.
	
	\smallskip
	\noindent\textbf{Data availability statement.} Data sharing is not applicable to this article.
	
	\smallskip
	\noindent\textbf{Conflict of interest.} The authors declare that they have no conflict of interest.

\end{document}